\documentclass{amsart}
\usepackage[utf8]{inputenc}
\usepackage{amsthm}
\usepackage{amssymb}
\usepackage{pdfsync}
\usepackage{amsmath}
\usepackage{mathtools}
\usepackage{aligned-overset}
\usepackage{graphicx}
\usepackage{comment}
\usepackage{enumitem}
\usepackage{fancyhdr}

\usepackage{geometry}
\usepackage{placeins}

\usepackage{xcolor}
\definecolor{darkblue}{rgb}{0,0,0.5}
\definecolor{cerisepink}{rgb}{0.93, 0.23, 0.51}
\definecolor{chocolate(traditional)}{rgb}{0.48, 0.25, 0.0}
\definecolor{chromeyellow}{rgb}{1.0, 0.65, 0.0}
\usepackage[unicode,
bookmarksopen=true,
bookmarksopenlevel=1,
colorlinks=true,
linkcolor=darkblue,
linktoc=page,
citecolor=darkblue,
hypertexnames=false,
]{hyperref}

\usepackage{tikz}
\usetikzlibrary{arrows.meta,calc,positioning,decorations.pathreplacing,shapes,fit}
\tikzset{
 fhfig/shore/.style={
   draw=black!60,dashed,rounded corners=3pt
 },
 fhfig/core/.style={
   draw=darkblue!50,fill=darkblue!5,rounded corners=2pt
 },
 fhfig/exception/.style={
   draw=cerisepink!85!black,fill=cerisepink!18,rounded corners=2pt
 },
 fhfig/vertex/.style={
   circle,fill=black,inner sep=0pt,minimum size=3.5pt
 },
 fhfig/internal/.style={
   draw=darkblue!45,line width=.45pt
 },
 fhfig/crossing/.style={
   draw=darkblue,line width=.9pt
 },
 fhfig/added/.style={
   draw=cerisepink,dashed,line width=.9pt
 },
 fhfig/arrow/.style={
   -{Stealth[length=1.8mm,width=1.2mm]},line width=.55pt,draw=darkblue
 },
 fhfig/box/.style={
   draw=darkblue!60,rounded corners=3pt,fill=darkblue!4,
   align=center,inner sep=5pt
 },
 fhfig/reservoir/.style={
   draw=cerisepink!85!black,fill=cerisepink!15
 },
 fhfig/cited/.style={
   draw=darkblue!85,fill=darkblue!15,line width=.8pt
 },
 fhfig/note/.style={
   font=\footnotesize,align=center
 }
}

\usepackage{verbatim}
\usepackage[capitalise]{cleveref}
\crefname{equation}{}{}
\crefname{theorem}{Theorem}{Theorems}
\crefname{claim}{Claim}{Claims}
\crefname{lemma}{Lemma}{Lemmas}

\usepackage[usestackEOL]{stackengine}

\def\Kang#1{}
\let\Kang=\KangOpt
\def\Choi#1{}
\let\Choi=\ChoiOpt
\def\Kim#1{}
\let\Kim=\KimOpt

\def\COMMENT#1{}

\usepackage{dsfont}
\usepackage{needspace}

\newtheorem{theorem}{Theorem}[section]

\newtheorem{lemma}[theorem]{Lemma}

\newtheorem{proposition}[theorem]{Proposition}
\newtheorem{corollary}[theorem]{Corollary}

\theoremstyle{definition}
\newtheorem{definition}[theorem]{Definition}

\theoremstyle{remark}

\theoremstyle{plain}
\newtheorem{claim}{Claim}

\newtheorem{case}{Case}
\makeatletter
\@addtoreset{case}{section}
\makeatother

\newtheorem{step}{Step}

\newcommand{\modu}[1]{\:({\rm mod}\,\,#1)}
\def\eps{{\varepsilon}}

\newcommand{\cQ}{\mathcal{Q}}

\def\eps{{\varepsilon}}

\def\lateproof#1{\removelastskip\penalty55\medskip\noindent{\bf Proof of #1. }}

\def\claimproof{\removelastskip\penalty55\medskip\noindent{\em Proof of claim. }}

\def\noproof{{\unskip\nobreak\hfill\penalty50\hskip2em\hbox{}\nobreak\hfill%
       $\square$\parfillskip=0pt\finalhyphendemerits=0\par}\goodbreak}
       
\def\endproof{\noproof\bigskip}

\def\noclaimproof{{\unskip\nobreak\hfill\penalty50\hskip2em\hbox{}\nobreak\hfill%
       $\blacksquare$\parfillskip=0pt\finalhyphendemerits=0\par}\goodbreak}

\def\endclaimproof{\noclaimproof\medskip}

\title{Optimal packings of Hamilton cycles in Dirac graphs}

\author{Jigang Choi}
\author{Dong Yeap Kang}
\author{Jaehoon Kim}
\thanks{The authors are supported by the National Research Foundation of Korea (NRF) grant funded by the Korea government (MSIT) No. RS-2023-00210430.}

\begin{document}

\begin{abstract}
A graph on $n$ vertices is called~\emph{Dirac} if its minimum degree is at least $n/2$. Let ${\rm reg}(G)$ denote the maximum degree of a spanning regular subgraph of $G$. We prove that every sufficiently large Dirac graph $G$ contains $\lfloor {\rm reg}(G)/2 \rfloor$ pairwise edge-disjoint Hamilton cycles and, if ${\rm reg}(G)$ is odd, a perfect matching edge-disjoint from all these cycles. The union of $k$ edge-disjoint Hamilton cycles is a spanning $2k$-regular subgraph, so this number is best possible for every such graph.
For large graphs, this resolves, in a stronger form, a conjecture of K\"uhn, Lapinskas and Osthus (2013) on optimal packings of Hamilton cycles.
For regular graphs of degree at least $n/2$, our result is the Hamilton decomposition theorem of Csaba, K\"uhn, Lo, Osthus and Treglown (2016). Our proof builds on theirs.

The main new part of the proof is a switching argument. When $r={\rm reg}(G)$ is close to $n/2$, we use it to find a spanning $r$-regular subgraph of $G$ with at least $r-1$ edges across every cut. We show that every such subgraph has a decomposition into Hamilton cycles and at most one perfect matching.
When $r=n/2-\Omega(n)$, we use Tutte's $r$-factor theorem to distinguish three cases. In two of them we find a spanning $r$-regular subgraph which is a robust expander. In the third we apply a theorem of Csaba, K\"uhn, Lo, Osthus and Treglown to an almost bipartite subgraph of $G$. If the minimum degree of $G$ is at least $(1+\varepsilon)n/2$ for a fixed $\varepsilon>0$, then every spanning $r$-regular subgraph of $G$ is a robust expander, which gives a short proof for such graphs.
\end{abstract}

\maketitle

\section{Introduction}

Dirac's theorem~\cite{dirac1952} states that every graph on $n\ge3$ vertices with minimum degree at least $n/2$ has a Hamilton cycle. A graph on $n$ vertices is called~\emph{Dirac} if its minimum degree is at least $n/2$. How many pairwise edge-disjoint Hamilton cycles does a Dirac graph have? Nash-Williams~\cite{NW1971} proved that every Dirac graph on $n$ vertices has at least $\lfloor 5n/224 \rfloor$ of them, and he asked for the best possible bound~\cite{NW1970, NW1971, NW1971_2}. For large $n$, the best possible bound in terms of $n$ is known~\cite{cklot2016}, as we recall below. In this paper, we determine the largest number of pairwise edge-disjoint Hamilton cycles in every sufficiently large Dirac graph.

Regular subgraphs give an upper bound. A spanning $r$-regular subgraph of a graph $G$ is called an~\emph{$r$-factor} of $G$. We write ${\rm reg}(G)$ for the largest integer $r\ge0$ such that $G$ has an $r$-factor. The union of $k$ pairwise edge-disjoint Hamilton cycles of $G$ is a $2k$-factor of $G$. Hence $G$ has at most $\lfloor{\rm reg}(G)/2\rfloor$ pairwise edge-disjoint Hamilton cycles.

Each Hamilton cycle has two edges at each vertex, and so $G$ has at most $\delta(G)/2$ pairwise edge-disjoint Hamilton cycles. The bound $\lfloor{\rm reg}(G)/2\rfloor$ can be much smaller. For example, let $n\equiv2\modu{4}$, and let $G$ consist of a complete bipartite graph with parts $V_1$ and $V_2$ of sizes $n/2-1$ and $n/2+1$, together with a perfect matching on $V_2$. Then $G$ is a Dirac graph. In an $r$-factor of $G$, the $r|V_1|$ edges from the vertices of $V_1$ all go to $V_2$, and so exactly $r(|V_2|-|V_1|)/2=r$ edges of the factor lie inside $V_2$. As $G$ has only $(n+2)/4$ edges inside $V_2$, it follows that ${\rm reg}(G)\le(n+2)/4$. Split $V_1$ and $V_2$ into halves and pair each half of $V_1$ with one of the two halves of $V_2$. Then the edges of $G$ between paired halves, together with the perfect matching on $V_2$, form a factor of $G$ of degree $|V_2|/2=|V_1|/2+1=(n+2)/4$, and so ${\rm reg}(G)=(n+2)/4$. Thus $G$ has at most $\lfloor(n+2)/8\rfloor$ pairwise edge-disjoint Hamilton cycles, which is about half of $\delta(G)/2$. This example is based on a construction of Babai (see~\cite{NW1970}).

K\"uhn, Lapinskas and Osthus~\cite{KLO2013} conjectured that for Dirac graphs regular subgraphs are the only obstruction: every Dirac graph which has a $2k$-factor has $k$ pairwise edge-disjoint Hamilton cycles. This conjecture was also highlighted by Csaba, K\"uhn, Lo, Osthus and Treglown~\cite{cklot2016} and by K\"uhn and Osthus in their ICM survey~\cite{KO2014_survey}. We prove it for all sufficiently large graphs, in the following stronger form.

\begin{theorem}\label{thm:packing_ham}
For every sufficiently large $n$, every graph $G$ on $n$ vertices with $\delta(G)\ge n/2$ has $\lfloor r/2\rfloor$ pairwise edge-disjoint Hamilton cycles, where $r:={\rm reg}(G)$. If $r$ is odd, then $G$ also has a perfect matching that is edge-disjoint from these cycles.
\end{theorem}

If $G$ has a $2k$-factor, then ${\rm reg}(G)\ge 2k$, and so Theorem~\ref{thm:packing_ham} implies the conjecture for large graphs. Together with the upper bound above, it shows that the largest number of pairwise edge-disjoint Hamilton cycles in a sufficiently large Dirac graph $G$ is exactly $\lfloor{\rm reg}(G)/2\rfloor$.

Note that Theorem~\ref{thm:packing_ham} implies that every sufficiently large Dirac graph $G$ has a factor of even degree at least ${\rm reg}(G)-1$. For non-Dirac graphs, this is not true in general. For example, let $r\ge3$ be odd, and take $r$ disjoint copies of $K_{r+2}$ with a vertex $x_i$ in the $i$-th copy. In each copy, delete two edges at $x_i$ and a perfect matching on the $r-1$ vertices not incident with these two edges. Then add a new vertex $y$ adjacent to $x_1,\dots,x_r$. The resulting graph is $r$-regular, but it has no $k$-factor with even $k\ge2$. Indeed, such a factor contains an edge $yx_i$, the only edge leaving the $i$-th copy, and so the degrees of its subgraph inside this copy sum to $k(r+2)-1$, which is odd.

\smallskip
\paragraph{\textbf{Earlier results}}
Nash-Williams initially expected about $n/4$ pairwise edge-disjoint Hamilton cycles in every Dirac graph on $n$ vertices (see~\cite{KLO2013}). K\"uhn, Lapinskas and Osthus~\cite{KLO2013} proved the following for every fixed $\varepsilon>0$ and all sufficiently large $n$. Let $G$ be a graph on $n$ vertices with $\delta(G)\ge(1/2+\varepsilon)n$, and suppose that every graph on $n$ vertices with the same minimum degree has a $2k$-factor. Then $G$ has $k$ pairwise edge-disjoint Hamilton cycles. In terms of $n$ and $\delta(G)$, no larger number of Hamilton cycles can be guaranteed. Csaba, K\"uhn, Lo, Osthus and Treglown~\cite{cklot2016} extended this result to all sufficiently large graphs $G$ with $\delta(G)\ge n/2$. As a corollary, every sufficiently large Dirac graph on $n$ vertices has at least $(n-2)/8$ pairwise edge-disjoint Hamilton cycles. This answers the question of Nash-Williams, as the example with parts $V_1$ and $V_2$ has at most $(n-2)/8$ of them when $n\equiv2\modu{8}$.

The conjecture of K\"uhn, Lapinskas and Osthus asks for more, namely for the best possible number of Hamilton cycles for every Dirac graph and not only for the worst graph of a given minimum degree. For large $n$, the conjecture was known in two cases. The first is that of regular graphs. Nash-Williams~\cite{NW1970,NW1971_2} and, independently, Jackson~\cite{J1979} conjectured that every $D$-regular graph on $n$ vertices with $D \geq \lfloor n/2 \rfloor$ has $\lfloor D/2 \rfloor$ pairwise edge-disjoint Hamilton cycles. Christofides, K\"uhn and Osthus~\cite{CKO2012} proved an approximate version for $D\ge(1/2+\varepsilon)n$, and the conjecture itself is now known for large graphs.

\begin{theorem}[Csaba, K\"uhn, Lo, Osthus and Treglown~{\cite{cklot2016}}]\label{thm:ham_decomp}
For every sufficiently large $n$, every $D$-regular graph on $n$ vertices with $D \geq \lfloor n /2 \rfloor$ has an edge-decomposition into Hamilton cycles and at most one perfect matching.
\end{theorem}

Since ${\rm reg}(G)=D$ for a $D$-regular graph $G$, Theorem~\ref{thm:packing_ham} for regular graphs is Theorem~\ref{thm:ham_decomp} with $D\ge n/2$. Our proof uses results and methods of~\cite{cklot2016}, so it does not give a new proof of Theorem~\ref{thm:ham_decomp}.

The second case is that of large minimum degree. K\"uhn and Osthus~\cite{KO2014} proved the conjecture for all sufficiently large graphs $G$ on $n$ vertices with $\delta(G)\ge(2-\sqrt{2}+\varepsilon)n$, for every fixed $\varepsilon>0$. Answering a question from~\cite{KLO2013}, Ferber, Krivelevich and Sudakov~\cite{FKS2017} proved an approximate version under a weaker condition. For every fixed $\varepsilon>0$ and all sufficiently large $n$, every graph $G$ on $n$ vertices with $\delta(G)\ge(1+\varepsilon)n/2$ which has a $2k$-factor has at least $(1-\varepsilon)k$ pairwise edge-disjoint Hamilton cycles. For sufficiently large $n$, Theorem~\ref{thm:packing_ham} implies the results of~\cite{KLO2013,KO2014,FKS2017} quoted above and the extension of~\cite{KLO2013} in~\cite{cklot2016}. Packings of Hamilton cycles have also been studied in hypergraphs~\cite{JKS2023} and in pseudorandom graphs~\cite{DKLMPS2025}.

Our argument also shows that if $\delta(G)\ge(1+\varepsilon)n/2$ for a fixed $\varepsilon>0$, then every ${\rm reg}(G)$-factor of $G$ is a robust expander (Definition~\ref{def:robust_expander} and Theorem~\ref{thm:large_degree}). Together with a theorem of K\"uhn and Osthus~\cite{KO2014} (Lemma~\ref{lem:odd_reduction}), this gives a short proof of Theorem~\ref{thm:packing_ham} for such graphs. K\"uhn, Lapinskas and Osthus~\cite{KLO2013} considered decomposing a factor of the largest even degree in these graphs. They observed that its degree may be at most $n/2$ when $\varepsilon$ is small, so that the degree alone does not guarantee that it is a robust expander. Theorem~\ref{thm:large_degree} shows that the maximality among even degrees guarantees that it is a robust expander, and so it has a Hamilton decomposition.

\smallskip
\paragraph{\textbf{Organization}}
Section~\ref{sec:proof-overview} outlines the proof, and Section~\ref{sec:preliminaries} collects definitions and preliminary results.
Section~\ref{sec:small-factor} considers the case where $r\le(1/2-\eta)n$ for a small constant $\eta>0$. 
For $r>(1/2-\eta)n$, we prove Theorem~\ref{thm:selection} in Section~\ref{sec:edge_connected_factor} and Lemma~\ref{lem:nearhalf-regular-decomposition} in Section~\ref{sec:framework}.
In Section~\ref{sec:proof_mainthm}, we prove Theorem~\ref{thm:packing_ham} by combining the ingredients developed in Sections~\ref{sec:small-factor}--\ref{sec:framework}. Finally, in Section~\ref{subsec:large_degree}, we give a short proof of Theorem~\ref{thm:packing_ham} for $n$-vertex graphs $G$ with $\delta(G)\ge(1+\varepsilon)n/2$.
Appendix~\ref{app:bipartite_degrees} proves Lemma~\ref{lem:bipartite} by a routine flow argument, while Appendices~\ref{app:cleaning},~\ref{sec:critical-allocation} and~\ref{sec:reservoir-proof} contain the proofs of Lemma~\ref{lem:fh-cleaning}, of the critical case of Lemma~\ref{lem:nearhalf-allocation} and of Lemma~\ref{lem:fh-reservoir-from-pool}, which are technical ingredients for the decomposition argument in Section~\ref{sec:framework}.

\section{Proof outline}\label{sec:proof-overview}
Let $G$ be a sufficiently large Dirac graph on $n$ vertices, and let $r:={\rm reg}(G)$. 
A natural first approach would be to decompose an arbitrary $r$-factor $F$ of $G$ into $\lfloor r/2\rfloor$ Hamilton cycles and, if $r$ is odd, one perfect matching. 
Two known results give such a decomposition.
The first, Theorem~\ref{thm:ham_decomp}, applies when $F$ has degree at least $\lfloor n/2\rfloor$.
The second, a theorem of K\"uhn and Osthus~\cite{KO2014} (Lemma~\ref{lem:odd_reduction}), applies when $F$ has degree at least $n/5$ and is a robust expander.
Roughly speaking, a graph is a robust expander if for every set $X$ of vertices which is neither too small nor too large, the set of vertices with many neighbors in $X$ is somewhat larger than $X$ (Definition~\ref{def:robust_expander}).

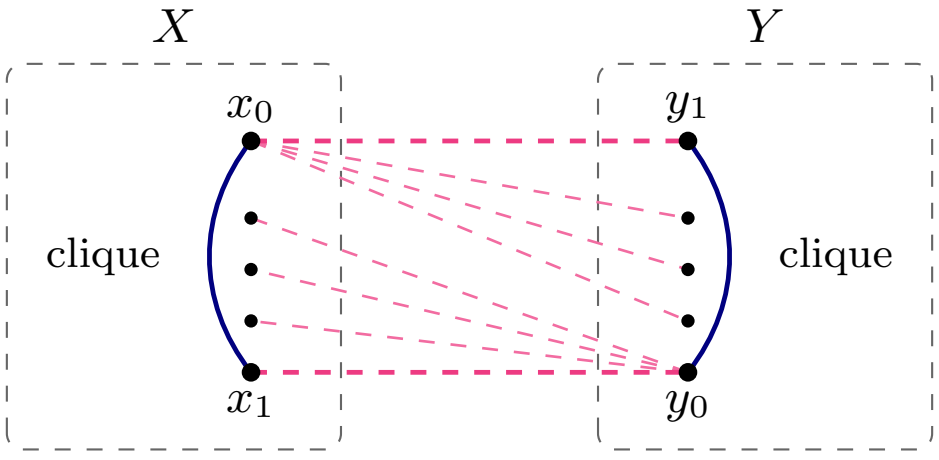
\begin{figure}[htbp]
\centering
\begin{tikzpicture}[x=0.85cm,y=0.85cm,font=\small]
\tikzset{
  ex/F/.style={draw=darkblue,line width=.9pt},
  ex/free/.style={draw=cerisepink,dashed,line width=.9pt},
  ex/fan/.style={draw=cerisepink!75,dashed,line width=.5pt}
}
  \draw[fhfig/shore] (0,0) rectangle (2.6,3.0);
  \draw[fhfig/shore] (4.6,0) rectangle (7.2,3.0);
  \node at (1.3,3.3) {$X$};
  \node at (5.9,3.3) {$Y$};
  \node[font=\footnotesize] at (0.75,1.5) {clique};
  \node[font=\footnotesize] at (6.45,1.5) {clique};
  \coordinate (x0) at (1.9,2.4);
  \coordinate (a) at (1.9,0.6);
  \coordinate (b) at (5.3,2.4);
  \coordinate (y0) at (5.3,0.6);
  \foreach \y in {1.8,1.4,1.0} {
    \draw[ex/fan] (x0)--(5.3,\y);
    \draw[ex/fan] (y0)--(1.9,\y);
    \node[fhfig/vertex,minimum size=2.5pt] at (5.3,\y) {};
    \node[fhfig/vertex,minimum size=2.5pt] at (1.9,\y) {};
  }
  \draw[ex/F] (x0) to[bend right=38] (a);
  \draw[ex/F] (b) to[bend left=38] (y0);
  \draw[ex/free] (x0)--(b);
  \draw[ex/free] (a)--(y0);
  \foreach \p in {x0,a,b,y0} {\node[fhfig/vertex] at (\p) {};}
  \node[anchor=south] at (x0) {$x_0$};
  \node[anchor=north] at (a) {$x_1$};
  \node[anchor=south] at (b) {$y_1$};
  \node[anchor=north] at (y0) {$y_0$};
\end{tikzpicture}
\caption{A Dirac graph $G$ with ${\rm reg}(G)=n/2-1$ and its disconnected $r$-factor $G[X]\cup G[Y]$. Replacing the solid edges $x_0x_1$ and $y_0y_1$ by the thick dashed edges gives an $r$-factor with two edges between $X$ and $Y$.}
\label{fig:example}
\end{figure}

However, $r$ can be as small as about $n/4$, as in the example with parts $V_1$ and $V_2$ above. A regular graph of degree less than $n/2$ is not necessarily a robust expander. Even when $r$ is just below $n/2$, an $r$-factor may have no such decomposition. Let $n\ge6$ be even, and let $X$ and $Y$ be disjoint sets of $n/2$ vertices each. Let $G$ consist of a clique on $X$, a clique on $Y$ and all edges from a vertex $x_0\in X$ to $Y$ and from a vertex $y_0\in Y$ to $X$ (Figure~\ref{fig:example}). The two cliques form an $(n/2-1)$-factor of $G$ which is not even connected. All vertices other than $x_0$ and $y_0$ have degree $n/2$, so $r\le n/2$. An $(n/2)$-factor would have to contain all edges at these vertices, including the $n-2>n/2$ edges joining $y_0$ to them. Thus $r=n/2-1$.

In general, every Hamilton cycle has at least two edges across each cut, so a factor with the required decomposition has at least $2\lfloor r/2\rfloor\ge r-1$ edges across each cut. In the example, the exchange of two edges shown in Figure~\ref{fig:example} gives an $r$-factor with two edges between $X$ and $Y$, and further such exchanges give more. Thus we have to choose an appropriate $r$-factor, and for this we can only use that $\delta(G)\ge n/2$ and that $G$ has no regular spanning subgraph of degree larger than $r$.

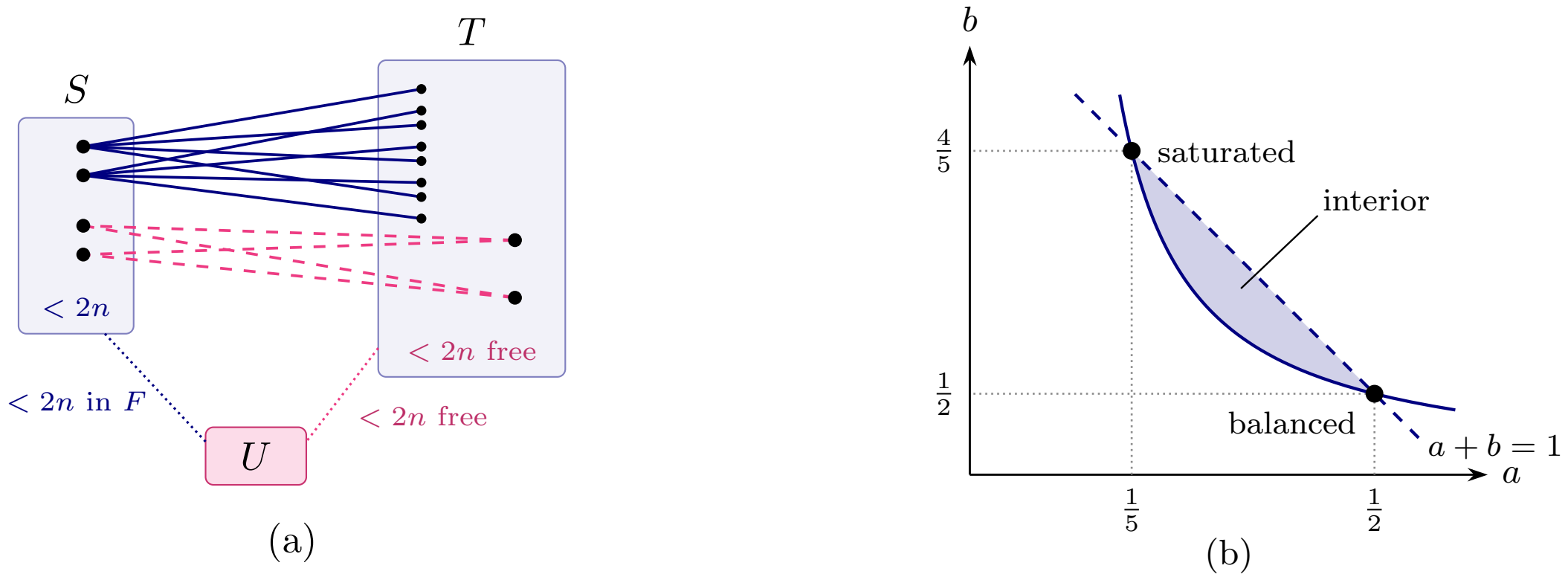
\begin{figure}[htbp]
\centering
\begin{minipage}[c]{0.46\textwidth}
\centering
\begin{tikzpicture}[scale=0.64]
\tikzset{
  tp/F/.style={draw=darkblue,line width=.7pt},
  tp/free/.style={draw=cerisepink,dashed,line width=.7pt},
  tp/few/.style={font=\scriptsize,inner sep=1pt}
}
\draw[fhfig/core] (0,0.6) rectangle (1.6,3.6);
\node at (0.8,4.0) {$S$};
\draw[fhfig/core] (5.0,0) rectangle (7.6,4.4);
\node at (6.3,4.8) {$T$};
\draw[fhfig/exception] (2.6,-1.5) rectangle (4.0,-0.7);
\node at (3.3,-1.1) {$U$};
\coordinate (s1) at (0.9,3.2);
\coordinate (s2) at (0.9,2.8);
\coordinate (s3) at (0.9,2.1);
\coordinate (s4) at (0.9,1.7);
\foreach \y in {4.0,3.5,3.0,2.5} {\draw[tp/F] (s1)--(5.6,\y);}
\foreach \y in {3.7,3.2,2.7,2.2} {\draw[tp/F] (s2)--(5.6,\y);}
\coordinate (t1) at (6.9,1.9);
\coordinate (t2) at (6.9,1.1);
\draw[tp/free] (t1)--(s3);
\draw[tp/free] (t1)--(s4);
\draw[tp/free] (t2)--(s3);
\draw[tp/free] (t2)--(s4);
\foreach \p in {s1,s2,s3,s4,t1,t2} {\node[fhfig/vertex] at (\p) {};}
\foreach \y in {4.0,3.5,3.0,2.5,3.7,3.2,2.7,2.2} {\node[fhfig/vertex,minimum size=2.5pt] at (5.6,\y) {};}
\node[tp/few,darkblue] at (0.8,0.95) {$<2n$};
\draw[darkblue,densely dotted,line width=.6pt] (1.2,0.6)--(2.6,-0.9);
\node[tp/few,darkblue,anchor=east] at (1.85,-0.35) {$<2n$ in $F$};
\node[tp/few,cerisepink!80!black] at (6.3,0.35) {$<2n$ free};
\draw[cerisepink,densely dotted,line width=.6pt] (5.0,0.4)--(4.0,-0.9);
\node[tp/few,cerisepink!80!black,anchor=west] at (4.65,-0.55) {$<2n$ free};
\node at (3.8,-2.3) {(a)};
\end{tikzpicture}
\end{minipage}\hfill
\begin{minipage}[c]{0.50\textwidth}
\centering
\begin{tikzpicture}[x=7.2cm,y=7.2cm,font=\small]
\tikzset{
  fg/guide/.style={draw=black!45,densely dotted,line width=.5pt},
  fg/bound/.style={draw=darkblue,line width=.8pt},
  fg/axis/.style={-{Stealth[length=1.8mm,width=1.2mm]},line width=.55pt}
}
  \draw[fg/axis] (0,0.4)--(0.64,0.4) node[right] {$a$};
  \draw[fg/axis] (0,0.4)--(0,0.93) node[above] {$b$};
  \draw[fg/guide] (0.2,0.4)--(0.2,0.8)--(0,0.8);
  \draw[fg/guide] (0.5,0.4)--(0.5,0.5)--(0,0.5);
  \node[below] at (0.2,0.4) {$\tfrac15$};
  \node[below] at (0.5,0.4) {$\tfrac12$};
  \node[left] at (0,0.8) {$\tfrac45$};
  \node[left] at (0,0.5) {$\tfrac12$};
  \fill[darkblue!18]
    plot[domain=0.5:0.8,samples=60,variable=\t] ({0.1*\t/(\t-0.4)},{\t})
    -- (0.5,0.5) -- cycle;
  \draw[fg/bound]
    plot[domain=0.48:0.87,samples=80,variable=\t] ({0.1*\t/(\t-0.4)},{\t});
  \draw[fg/bound,dashed] (0.13,0.87)--(0.555,0.445);
  \node[anchor=west,font=\footnotesize,inner sep=1pt] at (0.56,0.435) {$a+b=1$};
  \node[fhfig/vertex,minimum size=4.5pt] at (0.2,0.8) {};
  \node[fhfig/vertex,minimum size=4.5pt] at (0.5,0.5) {};
  \node[anchor=west,font=\footnotesize] at (0.215,0.8) {saturated};
  \node[anchor=north east,font=\footnotesize] at (0.495,0.495) {balanced};
  \draw[line width=.45pt] (0.335,0.63)--(0.43,0.72) node[anchor=south west,inner sep=1pt,font=\footnotesize] {interior};
  \node at (0.32,0.30) {(b)};
\end{tikzpicture}
\end{minipage}
\caption{(a) An $r$-Tutte pair $(S,T)$ and $U:=V(G)\setminus(S\cup T)$. Edges of $F$ from $S$ (solid) go to $T$ and free edges from $T$ (dashed) go to $S$, except for fewer than $2n$ of each kind (dotted). (b) For $r\approx2n/5$, the point $(a,b):=(|S|/n,|T|/n)$ lies approximately in the shaded region, between the case of equality in~\eqref{eqn:overview_size} and the line $a+b=1$.}
\label{fig:three-cases}
\end{figure}

As $G$ has an $r$-factor but no $(r+2)$-factor, Tutte's $r$-factor theorem~\cite{tutte1952,tutte1954} (Theorem~\ref{thm:tutte}) gives disjoint sets $S$ and $T$ of vertices for which its condition holds for $r$ and fails for $r+2$.
We fix one such pair $(S,T)$, independently of any choice of an $r$-factor, and call it an~\emph{$r$-Tutte pair}.
Let $F$ be an arbitrary $r$-factor of $G$. We call the edges of $G-F$~\emph{free}. In terms of $F$, the failure for $r+2$ says that
\begin{equation}\label{eqn:overview_exceptions}
    e_F(S,V(G)\setminus T)+e_{G-F}(T,V(G)\setminus S)<2n,
\end{equation}
where edges of $F$ inside $S$ and free edges inside $T$ are counted twice.
In particular, all but fewer than $2n$ edges of $F$ from $S$ go to $T$, and all but fewer than $2n$ free edges from $T$ go to $S$ (Figure~\ref{fig:three-cases}(a)). In the example with parts $V_1$ and $V_2$, we can take $S=V_1$ and $T=V_2$. There every edge from $V_1$ goes to $V_2$, and every edge from $V_2$ that is not in the perfect matching goes to $V_1$. As each vertex has at least $n/2-r$ free edges, counting the edges of $F$ and the free edges between $S$ and $T$ gives
\begin{equation}\label{eqn:overview_size}
    r|S|+(n/2-r)|T|\le|S||T|+O(n).
\end{equation}
Moreover, we have $|S|<|T|$, and $|S|+|T|\ge n/4$ if $n/2-r\ge5$ (Definition~\ref{def:tutte_pair} and Corollary~\ref{cor:tutte_certificate}).

For simplicity, in the rest of this overview we describe the case where $r$ is even. If $r$ is odd, we find and remove a perfect matching of the $r$-factor at the stage where an even-regular graph is required so that the arguments for even $r$ still apply. We take a small constant $\eta>0$ to distinguish two cases.

\smallskip
\paragraph{\textbf{Case 1. $r\le(1/2-\eta)n$.}}
Then~\eqref{eqn:overview_size}, together with $|S|<|T|$ and $n/4\le|S|+|T|\le n$, implies that the point $(|S|/n,|T|/n)$ lies approximately in a region with two corners, shown in Figure~\ref{fig:three-cases}(b) for $r\approx2n/5$. At the \emph{balanced} corner we have $|S|\approx|T|\approx n/2$, and at the \emph{saturated} corner we have $|S|\approx n-2r$ and $|T|\approx2r$. If $4r-n=o(n)$, the two corners coincide, and we count this as the balanced case. At both corners the two sides of~\eqref{eqn:overview_size} are almost equal, and so $G[S,T]$ has only $o(n^2)$ missing edges. All other positions of this point form the \emph{interior case}, and there we have $|S|\ge n-2r+\Omega(n)$. Lemma~\ref{lem:R1R2R3} makes this division precise.

\noindent\emph{Interior case.} In this case, every $r$-factor $F$ is a robust expander (Lemma~\ref{lem:interior}), and so it has the required decomposition by a theorem of K\"uhn and Osthus. Roughly speaking, a regular graph which is not a robust expander has a sparse cut with two large parts, or it is almost bipartite with two parts of almost equal size (Lemma~\ref{lem:four_sets}). By~\eqref{eqn:overview_exceptions}, almost every vertex of $S$ has almost all of its $r$ neighbors in $F$ inside $T$. If a sparse cut of $F$ had many vertices of $S$ in each part, then each part would contain about $r$ vertices of $T$, and so $|T|\gtrsim2r$. As $|S|\ge n-2r+\Omega(n)$, this contradicts $|S|+|T|\le n$. Similar counts rule out the other possibilities.

\smallskip
\noindent\emph{Saturated case.} As this is not the balanced case, we also have $4r-n=\Omega(n)$. In this case, an $r$-factor $F$ is not necessarily a robust expander, and it may even be disconnected. However, at almost every vertex $F$ contains only about half of the edges of $G$ between $S$ and $T$. As $G[S,T]$ is almost complete, we can therefore replace most of these edges of $F$ by a subgraph of $G$ between $S$ and $T$. Every vertex has the same degree in this subgraph as in the edges of $F$ it replaces, and the subgraph contains a random bipartite graph (Lemma~\ref{lem:replacement}). The random edges rule out a sparse cut with two large parts in the new $r$-factor. It is not almost bipartite either, as then its two parts would be close to $S$ and $T$, while $|T|-|S|\approx4r-n=\Omega(n)$. Hence the new $r$-factor is a robust expander.

\smallskip
\noindent\emph{Balanced case.} Almost all edges of $F$ from $S$ go to $T$ and $G$ has only a few edges inside $T$. Hence every $r$-factor $F$ is almost bipartite between $S$ and $T$, and so no $r$-factor is a robust expander. The degree $r$ of $F$ may be too small for the known results on almost bipartite graphs to apply to $F$ itself. Instead, we use a theorem of Csaba, K\"uhn, Lo, Osthus and Treglown (Theorem~\ref{thm:almost_bipartite}). It gives $r/2$ edge-disjoint Hamilton cycles in an almost bipartite graph of minimum degree close to $n/2$ that contains an $r$-factor, where $r$ is even and $n/100\le r\le(1/2-\eta)n$. We apply it to the almost bipartite graph obtained from $G$ by deleting the free edges inside $S$ whose ends both have many neighbors in $T$ (Lemma~\ref{lem:balanced}). This is the only case in which the $r$-factor formed by the resulting Hamilton cycles (and a perfect matching when $r$ is odd) is not fixed in advance.

\smallskip
\paragraph{\textbf{Case 2. $r>(1/2-\eta)n$.}}
If $n/2-r$ is bounded, then $(n/2-r)|T|$ is absorbed in the error term of~\eqref{eqn:overview_size}, which then says little about $S$ and $T$, and an $r$-factor may be close to two disjoint cliques, as in Figure~\ref{fig:example}. We therefore proceed in two steps. We first find an $r$-factor of $G$ with at least $r-1$ edges across every cut (Theorem~\ref{thm:selection}). As $r$ is even, every cut then has at least $r$ edges. We then show that every $r$-regular graph with this property and $r>(1/2-\eta)n$ has the required decomposition (Lemma~\ref{lem:nearhalf-regular-decomposition}).

\smallskip
\noindent\emph{Finding the factor.} We call a cut~\emph{deficient} in $F$ if at most $r-2$ edges of $F$ cross it. A~\emph{four-switch} at a cut $\{A,B\}$ removes edges $a_0a_1$ and $b_0b_1$ of $F$ inside $A$ and inside $B$ and adds the free edges $a_0b_0$ and $a_1b_1$, as in Figure~\ref{fig:example}. A~\emph{six-switch} removes an edge $a_0a_1$ of $F$ inside $A$ and two edges $b_0b_2$ and $b_1b_3$ of $F$ inside $B$, and adds the free edges $a_0b_0$, $a_1b_1$ and $b_2b_3$, where $b_0b_1$ is not an edge of $F$ (Figure~\ref{fig:switches}). In both switches, every vertex keeps its degree, and two more edges of $F$ cross the cut. Starting from an arbitrary $r$-factor, we apply switches at deficient cuts. The following two facts show that we end with an $r$-factor without deficient cuts, since each switch decreases the sum, over all deficient cuts, of $r-1$ minus the number of edges of $F$ crossing the cut.
\begin{figure}[tbp]
\centering
\begin{tikzpicture}[x=1cm,y=1cm,font=\small]
\tikzset{
  fg/F/.style={draw=darkblue,line width=.9pt},
  fg/free/.style={draw=cerisepink,dashed,line width=.9pt},
  fg/other/.style={draw=black!50,densely dotted,line width=.8pt}
}
  \draw[fhfig/shore] (0.3,0.2) rectangle (2.0,2.8);
  \draw[fhfig/shore] (2.8,0.2) rectangle (4.5,2.8);
  \node at (1.15,3.1) {$A$};
  \node at (3.65,3.1) {$B$};
  \coordinate (a0) at (1.3,2.2);
  \coordinate (a1) at (1.3,0.8);
  \coordinate (b0) at (3.5,2.2);
  \coordinate (b1) at (3.5,0.8);
  \draw[fg/F] (a0)--(a1);
  \draw[fg/F] (b0)--(b1);
  \draw[fg/free] (a0)--(b0);
  \draw[fg/free] (a1)--(b1);
  \foreach \p/\l/\a in {a0/a_0/east,a1/a_1/east,b0/b_0/west,b1/b_1/west} {
    \node[fhfig/vertex] at (\p) {};
    \node[anchor=\a] at (\p) {$\l$};
  }
  \node at (2.4,-0.3) {(a)};

  \begin{scope}[xshift=6.2cm]
  \draw[fhfig/shore] (0.3,0.2) rectangle (2.0,2.8);
  \draw[fhfig/shore] (2.8,0.2) rectangle (6.1,2.8);
  \node at (1.15,3.1) {$A$};
  \node at (4.45,3.1) {$B$};
  \coordinate (a0) at (1.3,2.2);
  \coordinate (a1) at (1.3,0.8);
  \coordinate (b0) at (3.5,2.2);
  \coordinate (b1) at (3.5,0.8);
  \coordinate (b2) at (5.3,2.2);
  \coordinate (b3) at (5.3,0.8);
  \draw[fg/F] (a0)--(a1);
  \draw[fg/F] (b0)--(b2);
  \draw[fg/F] (b1)--(b3);
  \draw[fg/free] (a0)--(b0);
  \draw[fg/free] (a1)--(b1);
  \draw[fg/free] (b2)--(b3);
  \draw[fg/other] (b0)--(b1);
  \foreach \p in {a0,a1,b0,b1,b2,b3} {
    \node[fhfig/vertex] at (\p) {};
  }
  \node[anchor=south] at (b0) {$b_0$};
  \node[anchor=north] at (b1) {$b_1$};
  \node[anchor=south] at (b2) {$b_2$};
  \node[anchor=north] at (b3) {$b_3$};
  \node[anchor=east] at (a0) {$a_0$};
  \node[anchor=east] at (a1) {$a_1$};
  \node at (3.2,-0.3) {(b)};
  \end{scope}
\end{tikzpicture}
\caption{A four-switch (a) and a six-switch (b) at $\{A,B\}$. They remove the solid edges of $F$ and add the dashed free edges. In (b), the dotted pair $b_0b_1$ is not an edge of $F$.}
\label{fig:switches}
\end{figure}
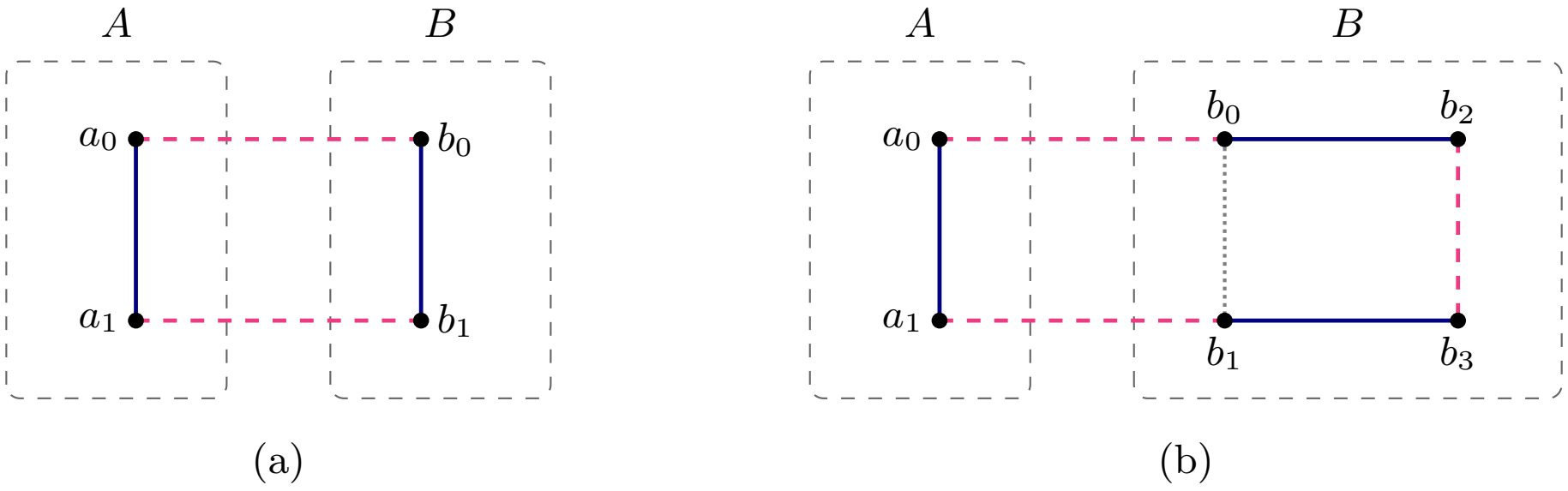
\begin{itemize}
    \item A switch at a deficient cut creates no new deficient cut and does not decrease the number of edges of $F$ across another deficient cut (Lemma~\ref{lem:safety}).
    \item Every deficient cut has a switch (Lemma~\ref{lem:switch_exists}).
\end{itemize}
For the first fact, note that both parts of a deficient cut have more than $r$ vertices. If a switch at one deficient cut decreases the number of edges across a second cut which is deficient afterwards, then we consider the four intersections of the parts of the two cuts and count the edges to show that the two cuts are nested, as $n\le3r+1$. In such a case, we can show that only a six-switch can decrease the number of edges across the second cut, and the condition that $b_0b_1$ is not an edge of $F$ rules this out.

For the second fact, suppose that a deficient cut $\{A,B\}$ with $|A|\le|B|$ has no switch. If $n/2-r$ is bounded by a constant and $|A|<|B|$, the absence of switches forces every free edge between $A$ and $B$ to meet one of two vertices of $B$ (Lemma~\ref{lem:one_pair}). We can further show that $n$ is even and $|A|=n/2-1$, so moving one of these two vertices to $A$ gives two sets of $n/2$ vertices which are almost complete in $G$, as in Figure~\ref{fig:example}. Both sets then have regular spanning subgraphs of the same degree larger than $r$, contrary to the maximality of $r$. If $n/2-r$ is bounded and $|A|=|B|$, counting free edges inside $A$ and inside $B$ shows that both the number $c$ of edges of $F$ across the cut and $r-c$ are bounded in terms of $n/2-r$, which is impossible as $r$ is large.

If $\rho:=n/2-r$ is $\omega(1)$, we use the $r$-Tutte pair again (Section~\ref{subsec:every_deficit}). As $\eta$ may be chosen arbitrarily small, we may assume $\rho=o(n)$. Both parts of the cut have $r+o(n)$ vertices, and each of $F[A]$ and $F[B]$ misses only $O(\rho n)=o(n^2)$ pairs. As~\eqref{eqn:overview_exceptions} gives $e_F(S)<2n$, neither $S\cap A$ nor $S\cap B$ has linear size, and so $|S|=o(n)$. Moreover, only $o(\rho n)$ pairs between $S$ and $T$ inside a part of the cut are non-edges of $F$.
Every vertex of $T$ has at least $\rho$ free neighbors. Together with~\eqref{eqn:overview_exceptions} and the bound above, this shows that almost all free-edge incidences at vertices of $T$ go to $S$ on the other side of the cut. Two such free edges in opposite directions form a four-switch unless one of the two pairs joining their ends inside a part is not an edge of $F$. As there are only $o(\rho n)$ such pairs, a double count shows that one part, say $B$, contains only $o(n)$ vertices of $T$.
Together with $|T\cap B|=o(n)$, the bound in~\eqref{eqn:overview_exceptions} and the fact that the cut is deficient then give $|S\cap B|=O(1)$, and the same free-edge count gives $|T\cap A|=o(n)$. Hence $|T|=o(n)$. Together with $|S|=o(n)$, this contradicts $|S|+|T|\ge n/4$.

\smallskip
\noindent\emph{Decomposing the factor.} By a theorem of K\"uhn, Lapinskas and Osthus (Theorem~\ref{thm:trichotomy}), an $r$-regular graph $F$ with $r>(1/2-\eta)n$ is a robust expander, almost bipartite or close to two disjoint cliques. In the first two cases the decomposition follows from known theorems (Lemma~\ref{lem:odd_reduction} and Theorem~\ref{thm:almost_bipartite_ham_decomp}). In the two-cliques case, Csaba, K\"uhn, Lo, Osthus and Treglown~\cite[Theorem~1.3.3]{cklot2016} obtain the decomposition when $r\ge n-2\lfloor n/4\rfloor-1\approx n/2$ and every cut of $F$ has at least $r-1$ edges. They divide the vertex set into two almost complete parts and a few exceptional vertices, distribute the \emph{crossing edges} between the parts among $r/2$ path systems which cover the exceptional vertices, and extend each path system to a Hamilton cycle using edges inside the parts. If there are only $r$ crossing edges, every cycle uses exactly two of them, and these two have no common vertex. Hence no vertex can have more crossing edges than there are cycles (Figure~\ref{fig:fh-hub}). In their proof, the bound $r\ge n-2\lfloor n/4\rfloor-1$ gives at least $r$ crossing edges and bounds the second-largest number of crossing edges at a vertex. We extend their proof to our range by three modifications (Section~\ref{sec:framework}).
\begin{itemize}
    \item We take the crossing edges of a cut with the fewest edges among the cuts whose parts have at least $n/3$ vertices. Then no vertex has more than $r/2$ crossing edges, and two adjacent vertices of the same part have at most $r-1$ together, as otherwise moving one or both of them would give such a cut with fewer edges. There are at least $r$ crossing edges, as every cut of $F$ has at least $r$ edges.
    \item We choose and delete a few Hamilton cycles which cover the edges inside the exceptional sets so that the vertices do not have too many crossing edges compared with the number of remaining Hamilton cycles to pack (Lemma~\ref{lem:fh-cleaning}).
    \item In the \emph{critical case}, roughly when the crossing edges are concentrated at a few vertices, we adapt~\cite[Lemma~2.7.4]{cklot2016} to $r\ge n/3$ to spread the crossing edges at these vertices over the path systems (Appendix~\ref{sec:critical-allocation}).
\end{itemize}

\section{Preliminaries}\label{sec:preliminaries}

\subsection{Notation and tools}

We write $\mathbb N$ for the set of positive integers, and for $k\in\mathbb N$, we let $[k]:=\{1,\ldots,k\}$.
Unless stated otherwise, all graphs are finite, undirected and simple.

For graphs $G$ and $H$, the graph $G-H$ has vertex set $V(G)$ and edge set $E(G)\setminus E(H)$. Here, we do not require $H$ to be a subgraph of $G$. For $X\subseteq V(G)$, the graph $G-X$ is obtained from $G$ by deleting the vertices of $X$.
We write $G\cup H$ for their union, with vertex set $V(G)\cup V(H)$ and edge set $E(G)\cup E(H)$.
For a graph $G$ and an edge $e$, we write $G+e$ for the graph obtained from $G$ by adding $e$ and its ends.
When an ambient vertex set $V$ is defined, we extend the degree function $d_G$ to $V$ by setting $d_G(u):=0$ for $u\in V\setminus V(G)$.
We write $e(G):=|E(G)|$. For a vertex set $X$, we write $G[X]$ for the graph on $X$ whose edges are the edges of $G$ with both endpoints in $X$, and $e_G(X):=|E(G[X])|$.
For disjoint vertex sets $X,Y$, we write $G[X,Y]$ for the bipartite graph on $X\cup Y$ whose edges are the edges of $G$ between $X$ and $Y$.
In both definitions, the sets need not be subsets of $V(G)$.
A~\emph{path system} is a graph whose components are paths, and a path may consist of a single vertex. Where a vertex set is required, we identify a component with its vertex set.

For a graph $G$ and vertex sets $S,T$, let $e_G(S,T) := |\{ (s,t) \in S \times T : st \in E(G) \}|$.
Here, we do not require $S,T \subseteq V(G)$, and note that an edge of $G$ with both ends in $S\cap T$ is counted twice in $e_G(S,T)$.
For $v\in V(G)$, we write $N_G(v)$ for the set of neighbors of $v$ in $G$ and $d_G(v,T):=e_G(\{v\},T)$.

For a graph $J$ and $X\subseteq V(J)$, we write $c_J(X):=e_J(X,V(J)\setminus X)$. A~\emph{cut} of $J$ is an unordered partition $\{A,B\}$ of $V(J)$ into two nonempty parts $A$ and $B$. We may denote a cut by either of its parts $X$, since $c_J(X)=c_J(V(J)\setminus X)$. For an integer $k\ge0$, we say that $J$ is~\emph{$k$-edge-connected} if $c_J(X)\ge k$ for every cut $X$ of $J$. If $F$ is $r$-regular and $\varnothing\ne X\subseteq V(F)$, then counting the degrees in $X$ and using $e_F(X)\le|X|(|X|-1)/2$, we obtain
\begin{equation}\label{eqn:cut_identity}
    c_F(X)=r|X|-2e_F(X)\equiv r|X|\modu{2}\quad\text{and}\quad c_F(X)\ge|X|(r-|X|+1),
\end{equation}
and so, by concavity, $c_F(X)\ge r$ if $|X|\le r$.

For real $a,b,c$, the notation $a=b\pm c$ means $b-c\le a\le b+c$.
We use the symbol $\ll$ for the hierarchy of constants as follows.
If we say that a claim holds when $0<\delta\ll\gamma,\beta\ll\alpha$, we mean that there are functions $f$ and $g$ with values in $(0,1]$, each nondecreasing in every argument, such that the claim holds whenever $\gamma,\beta\le f(\alpha)$ and $\delta\le g(\gamma,\beta,\alpha)$. Hierarchies with more levels are read in the same way, from right to left.

We use the following form of Chernoff's inequality (see~\cite[Theorem 2.8]{janson2000random}).

\begin{lemma}[Chernoff's inequality]\label{lem:chernoff}
Let $m \ge 0$ be an integer, and let $0<\varepsilon\le1$.
Let $X_1,\ldots,X_m$ be independent random variables in $\{ 0,1 \}$, and let $X:=\sum_{i=1}^m X_i$ and $\mu:=\mathbb E[X]$.
Then $\Pr(|X-\mu|\ge\varepsilon\mu)\le2\exp(-\varepsilon^2\mu/3)$.
\end{lemma}

We use the following lemma in the proof of Lemma~\ref{lem:replacement}. Its proof is a routine flow argument, which we give in Appendix~\ref{app:bipartite_degrees}.

\begin{lemma}\label{lem:bipartite}
Let $R$ be a bipartite graph with nonempty parts $A$ and $B$, and let $(g_v)_{v\in A\cup B}$ be integers with $\sum_{v\in A} g_v =\sum_{w\in B} g_w$ such that
\begin{align*}
    d_R(x)\ge\frac{7|B|}{10}\quad\text{and}\quad\frac{|B|}{5}\le g_x\le\frac{3|B|}{10}\quad&\text{for all }x\in A,\\
    d_R(y)\ge\frac{7|A|}{10}\quad\text{and}\quad\frac{|A|}{5}\le g_y\le\frac{3|A|}{10}\quad&\text{for all }y\in B.
\end{align*}
Then $R$ has a spanning subgraph $R'$ with $d_{R'}(v) = g_v$ for all $v \in A \cup B$.
\end{lemma}

We use the following lemma in the proof of Lemma~\ref{lem:bounded_deficit} to find regular spanning subgraphs of dense graphs which miss only a few pairs of vertices.

\begin{lemma}\label{lem:completion}
Let $q\ge 0$ and $N\ge 5q+3$ be integers such that $Nq$ is even, and let $J_0$ be a graph on $N$ vertices with at most $q$ edges. Then there exists a $q$-regular graph $J$ on $V(J_0)$ such that $J_0\subseteq J$.
\end{lemma}
\begin{proof}
We may assume that $q\ge 1$. Among all graphs $J$ with $J_0\subseteq J$ and $\Delta(J)\le q$ on the vertex set of $J_0$, choose one with the maximum number of edges. Such a graph exists since $\Delta(J_0)\le e(J_0)\le q$. Suppose to the contrary that $J$ is not $q$-regular. By the maximality of $J$, the vertices $v$ with $d_J(v)<q$ form a clique in $J$. Since each of them has degree at most $q-1$, there are at most $q$ of them, and so $e(J)\ge q(N-q)/2$. Moreover, $\sum_v(q-d_J(v))=Nq-2e(J)$ is even and positive, so it is at least two. Thus we can choose vertices $a,b$ with $d_J(a),d_J(b)<q$ such that either $a\ne b$, or $a=b$ and $d_J(a)\le q-2$.

Let $X:=\{a,b\}\cup N_J(a)\cup N_J(b)$. Then $|X|\le 2q$, so at most $2q^2$ edges of $J$ have an end in $X$. Since $N\ge 5q+3$, we have $e(J)\ge q(N-q)/2>2q^2+q$, so there exists an edge $uv\in E(J)\setminus E(J_0)$ with $u,v\notin X$. Now we remove $uv$ and add $au$ and $bv$. The resulting graph contains $J_0$, has maximum degree at most $q$, and has more edges than $J$, a contradiction.
\end{proof}

\subsection{Tutte's \texorpdfstring{$r$}{r}-factor theorem}

The following theorem characterizes the graphs with an $r$-factor.

\begin{theorem}[Tutte's $r$-factor theorem~\cite{tutte1952, tutte1954}]\label{thm:tutte}
Let $G$ be a graph, and let $r \geq 1$ be an integer.
The graph $G$ has an $r$-factor if and only if for all disjoint $S,T \subseteq V(G)$, we have
\begin{align*}
    q_r(S,T) \leq \sum_{v \in T} d_{G-S}(v) - r(|T|-|S|),
\end{align*}
where $q_r(S,T)$ is the number of components $C$ of $G - (S \cup T)$ such that $r|C| + e_G(C,T)$ is odd.
\end{theorem}

Note that $q_r(S,T) = q_{r+2}(S,T)$ for all disjoint $S,T \subseteq V(G)$. We use $r+2$ rather than $r+1$, since $G$ has no $(r+1)$-factor whenever $n$ is odd and $r$ is even.

\begin{definition}\label{def:tutte_pair}
Let $r\ge1$ be an integer, and let $G$ be a graph. For disjoint $S,T\subseteq V(G)$, we write $s:=|S|$, $t:=|T|$, $U:=V(G)\setminus(S\cup T)$, and
\begin{align*}
    \Lambda:=\sum_{v\in T}d_{G-S}(v)+r(s-t).
\end{align*}
We call $(S,T)$ an~\emph{$r$-Tutte pair} of $G$ if $q_r(S,T)\le\Lambda<q_r(S,T)+2(t-s)$.
\end{definition}
For disjoint $S,T\subseteq V(G)$, the right-hand side of the inequality of Theorem~\ref{thm:tutte} is $\Lambda$ for $r$ and $\Lambda-2(t-s)$ for $r+2$. Thus an $r$-Tutte pair satisfies this inequality for $r$ and violates it for $r+2$, and so $G$ has no $(r+2)$-factor.

Let $F$ be an $r$-factor of a graph $G$. We call the edges of $G-F$~\emph{free} with respect to $F$ and the neighbors of a vertex $v$ in $G-F$ the~\emph{free neighbors} of $v$ with respect to $F$. When $F$ is clear from the context, we omit ``with respect to $F$''.

\begin{corollary}\label{cor:tutte_certificate}
Let $n,r \geq 1$ be integers, and let $G$ be a graph on $n$ vertices with $\delta(G) \geq n/2$. If $G$ has an $r$-factor but does not have an $(r+2)$-factor, then $G$ has an $r$-Tutte pair, and for every $r$-Tutte pair $(S,T)$ and every $r$-factor $F$ of $G$, we have
\begin{equation}\label{eqn:certificate}
    (n/2 - r)t + (r-t)s\leq \Lambda=2e_{G-F}(T)+e_{G-F}(T,U)+2e_F(S)+e_F(S,U) < 2n
\end{equation}
and
\begin{equation}\label{eqn:dirac_identity}
    \Lambda-(n/2-r)t-(r-t)s=\sum_{v\in T}\Big(d_G(v)-\frac{n}{2}\Big)+\big(st-e_G(S,T)\big),
\end{equation}
where both terms on the right-hand side are nonnegative. Moreover, if $n/2-r\ge5$, then $s+t\ge n/4$.
\end{corollary}
\begin{proof}
Let $F$ be any $r$-factor of $G$.

We first prove the identity in~\eqref{eqn:certificate} for all disjoint $S,T \subseteq V(G)$. Each edge of $G-S$ at a vertex $v\in T$ lies in $F$ or in $G-F$, so $d_{G-S}(v)=r-d_F(v,S)+d_{G-F}(v,T\cup U)$. Summing this over all $v\in T$, we obtain
\begin{align*}
    \Lambda=rs-e_F(S,T)+2e_{G-F}(T)+e_{G-F}(T,U).
\end{align*}
Counting the degrees of $F$ in $S$ gives $rs-e_F(S,T)=2e_F(S)+e_F(S,U)$, which yields the identity.

As $G$ has an $r$-factor but no $(r+2)$-factor, Theorem~\ref{thm:tutte} for $r$ and for $r+2$ yields disjoint $S,T \subseteq V(G)$ such that
\begin{align*}
    q_r(S,T) \leq \Lambda < q_{r+2}(S,T) + 2(t-s) = q_r(S,T) + 2(t-s).
\end{align*}
Thus $G$ has an $r$-Tutte pair. From now on, let $(S,T)$ be any $r$-Tutte pair of $G$.
Then $t>s$ by Definition~\ref{def:tutte_pair}. Since $q_r(S,T) \leq n-s-t$,
\begin{align*}
    \Lambda < (n-s-t) + 2(t-s) = n + t - 3s \leq 2n,
\end{align*}
proving the right-hand side of~\eqref{eqn:certificate}.
On the other hand, since $d_{G-S}(v)=d_G(v)-d_G(v,S)$ for every $v\in T$ and $\sum_{v\in T}d_G(v,S)=e_G(S,T)$, we have
\begin{align*}
    \Lambda-(n/2-r)t-(r-t)s=\sum_{v\in T}d_{G-S}(v)-t\Big(\frac{n}{2}-s\Big)=\sum_{v\in T}\Big(d_G(v)-\frac{n}{2}\Big)+\big(st-e_G(S,T)\big).
\end{align*}
Both terms on the right-hand side are nonnegative, since $\delta(G)\ge n/2$ and $e_G(S,T)\le st$. This proves~\eqref{eqn:dirac_identity} and the left-hand side of~\eqref{eqn:certificate}.

Finally, suppose that $n/2-r\ge5$ and $s+t<n/4$. Since $(n/2-r)t+(r-t)s=(n/2-r)(t-s)+s(n/2-t)$ and $t<n/2$, we have $\Lambda\ge5(t-s)$ by the left-hand side of~\eqref{eqn:certificate}. Every vertex of $U$ has at most $s+t<n/4$ neighbors outside $U$, and hence more than $n/4$ neighbors in $U$. Thus every component of $G[U]$ has more than $n/4$ vertices. Hence $q_r(S,T)\le3$, and so $5(t-s)\le\Lambda<3+2(t-s)$. Thus $t-s<1$, contrary to $t>s$.
\end{proof}

By~\eqref{eqn:certificate}, for every $r$-Tutte pair $(S,T)$ and every $r$-factor $F$ of $G$, the number $\Lambda$ counts the ends in $S$ of edges of $F$ not going to $T$ and the ends in $T$ of free edges not going to $S$. In particular, fewer than $2n$ edges of $F$ from $S$ do not go to $T$, and fewer than $2n$ free edges from $T$ do not go to $S$.

We use the following consequence of Tutte's perfect matching theorem to find perfect matchings in odd-regular graphs (Lemmas~\ref{lem:odd_reduction} and~\ref{lem:balanced} and the proof of Lemma~\ref{lem:nearhalf-regular-decomposition}).

\begin{lemma}\label{lem:no_pm}
Let $r$ be odd, and let $F$ be an $r$-regular graph on $n$ vertices with no perfect matching. Then there exists $C\subseteq V(F)$ with $r+2\le|C|\le n/3$ and $c_F(C)<r$.
\end{lemma}
\begin{proof}
By Tutte's theorem~\cite{tutte1947}, there exists $Z \subseteq V(F)$ such that $F-Z$ has $k > |Z|$ components with an odd number of vertices. Since $r$ is odd, $n$ is even. As $F-Z$ has $n-|Z|$ vertices, we have $k \equiv n - |Z| \equiv |Z| \modu{2}$, so
\begin{align*}
	k \geq |Z|+2.
\end{align*}

Let $\mathcal{C}$ be the set of odd components of $F-Z$, so $|\mathcal{C}| = k$.
For each $C \in \mathcal{C}$, the number $c_F(C)$ is odd by~\eqref{eqn:cut_identity}, so $c_F(C) \geq 1$. Moreover, each edge leaving $C$ has its other endpoint in $Z$. Thus
\begin{align*}
	\sum_{C \in \mathcal{C}} c_F(C) \leq r|Z|.
\end{align*}

Let $m$ be the number of $C \in \mathcal{C}$ with $c_F(C) < r$. If $m \leq 2$, then the two displayed bounds above give
\begin{align*}
    r|Z| \geq \sum_{C \in \mathcal{C}} c_F(C) \geq r(k - m) + m \geq r(k - 2) + 2 \geq r|Z| + 2,
\end{align*}
a contradiction. Hence there exist three disjoint odd components $C_1 , C_2 , C_3 \in \mathcal{C}$ such that $c_F(C_i) < r$ for all $i\in [3]$.
By~\eqref{eqn:cut_identity}, we have $|C_i|\ge r+1$, and so $|C_i|\ge r+2$ as $|C_i|$ and $r$ are odd. Since $C_1$, $C_2$ and $C_3$ are disjoint, the smallest of them has at most $n/3$ vertices.
\end{proof}

\subsection{Robust expanders and Hamilton decompositions}

Robust expansion was introduced for digraphs by K\"uhn, Osthus and Treglown~\cite{KOT2010}. We use the following version for graphs, defined by K\"uhn and Osthus~\cite{KO2014}.

\begin{definition}[Robust expanders]\label{def:robust_expander}
Let $n \in \mathbb{N}$, and let $0 < \nu \leq \tau < 1$.
Let $G$ be a graph on $n$ vertices.
We say that $G$ is a~\emph{robust $(\nu,\tau)$-expander} if for any $X \subseteq V(G)$ with $\tau n \leq |X| \leq (1 - \tau)n$, at least $|X| + \nu n$ vertices of $G$ have at least $\nu n$ neighbors in $X$.
\end{definition}

\begin{theorem}[K\"uhn and Osthus~{\cite[Theorem~1.2]{KO2014}}]\label{thm:robust_exp_ham}
Let $0 < 1/n \ll \nu \leq \tau \ll 1$.
For even $r \geq n/10$, if $G$ is an $r$-regular graph on $n$ vertices that is a robust $(\nu,\tau)$-expander, then $G$ has a Hamilton decomposition.
\end{theorem}

K\"uhn and Osthus~\cite{KO2014} note after this theorem that it extends to odd $r$ by first removing a perfect matching. We use it in the following form.

\begin{lemma}[K\"uhn and Osthus~{\cite{KO2014}}]\label{lem:odd_reduction}
Let $0<1/n\ll\nu\le\tau\ll1$. Let $F$ be an $r$-regular robust $(\nu,\tau)$-expander on $n$ vertices, where $r\ge n/5$. Then $F$ has a decomposition into $\lfloor r/2\rfloor$ Hamilton cycles and, if $r$ is odd, one perfect matching.
\end{lemma}

Indeed, if $r$ is odd, then $F$ has a perfect matching $M$, since otherwise the set $C$ given by Lemma~\ref{lem:no_pm} would have between $\tau n$ and $(1-\tau)n$ vertices, as $n/5\le r+2\le|C|\le n/3$, but fewer than $n$ edges leaving it. So fewer than $1/\nu<\nu n$ vertices outside $C$ would have at least $\nu n$ neighbors in $C$, contrary to robust expansion. Moreover, deleting $M$ removes at most one neighbor of each vertex. Thus $F-M$ is a robust $(\nu/2,\tau)$-expander of even degree $r-1\ge n/10$, so Theorem~\ref{thm:robust_exp_ham} applies to it.

In the interior and saturated cases (Section~\ref{subsec:interior} and the proof of Lemma~\ref{lem:replacement}), we show that an $r$-factor is a robust expander by contradiction, using the following description of regular graphs which are not robust expanders. It is a simple form of the first step in the proof of the robust partition theorem of K\"uhn, Lo, Osthus and Staden~\cite[Section~4]{KLOS2015}. We include the short proof, since we need the bounds in the form below.

\begin{figure}[htbp]
\centering
\begin{tikzpicture}[x=1cm,y=0.7cm,font=\small]
\tikzset{
  fs/aligned/.style={draw=darkblue,line width=.6pt},
  fs/other/.style={draw=cerisepink!85!black,densely dotted,line width=.9pt},
  fs/brace/.style={decorate,decoration={brace,amplitude=5pt},line width=.5pt}
}
  \draw[fhfig/core] (0,0.2) rectangle (2.3,3.0);
  \draw[fhfig/core] (3.5,0.4) rectangle (4.7,2.8);
  \draw[fhfig/core] (6.5,0.4) rectangle (7.7,2.8);
  \draw[fhfig/core] (9.0,0.5) rectangle (10.8,2.7);
  \foreach \x/\l in {1.15/P,4.1/Q,7.1/W,9.9/Z} {\node at (\x,3.3) {$\l$};}
 
  \foreach \i/\y in {1/2.2,2/1.0} {
    \coordinate (p\i1) at (0.55,\y);
    \coordinate (p\i2) at (1.75,\y);
    \coordinate (z\i1) at (9.4,\y);
    \coordinate (z\i2) at (10.4,\y);
  }
  \foreach \i/\y in {1/2.35,2/1.85,3/1.35,4/0.85} {
    \coordinate (q\i) at (4.1,\y);
    \coordinate (w\i) at (7.1,\y);
  }
 
  \foreach \u/\v in {p11/p12,p21/p22,p11/p21,p12/p22,p11/p22,q1/w1,q1/w2,q2/w1,q2/w3,q3/w2,q3/w4,q4/w3,q4/w4,z11/z12,z21/z22,z11/z21,z12/z22,z11/z22,z12/z21} {
    \draw[fs/aligned] (\u)--(\v);
  }
 
  \draw[fs/other] (p22)--(q4);
  \draw[fs/other] (q1)--(q2);
  \draw[fs/other] (w3)--(w4);
  \draw[fs/other] (w1)--(z11);
 
  \foreach \p in {p11,p12,p21,p22,z11,z12,z21,z22,q1,q2,q3,q4,w1,w2,w3,w4} {
    \node[fhfig/vertex] at (\p) {};
  }
 
  \draw[fs/brace] (0,3.75)--(7.7,3.75)
    node[midway,above=6pt] {$|V(L)\setminus Z|\ge\tau n$};
  \draw[fs/brace] (7.7,0.2)--(3.5,0.2)
    node[midway,below=6pt] {$|Q|\approx|W|$};
  \draw[fs/brace] (10.8,-0.8)--(3.5,-0.8)
    node[midway,below=6pt] {$|V(L)\setminus P|\ge\tau n$};
 
  \begin{scope}[shift={(-0.2,-2.1)},font=\footnotesize]
    \draw[fs/aligned] (0,0)--(0.6,0);
    \node[anchor=west] at (0.7,0) {edges inside $P$, inside $Z$, or between $Q$ and $W$};
    \draw[fs/other] (0,-0.6)--(0.6,-0.6);
    \node[anchor=west] at (0.7,-0.6) {other edges};
  \end{scope}
\end{tikzpicture}
\caption{The partition of Lemma~\ref{lem:four_sets} for an $r$-regular graph $L$ which is not a robust $(\nu,\tau)$-expander.}
\label{fig:four_sets}
\end{figure}
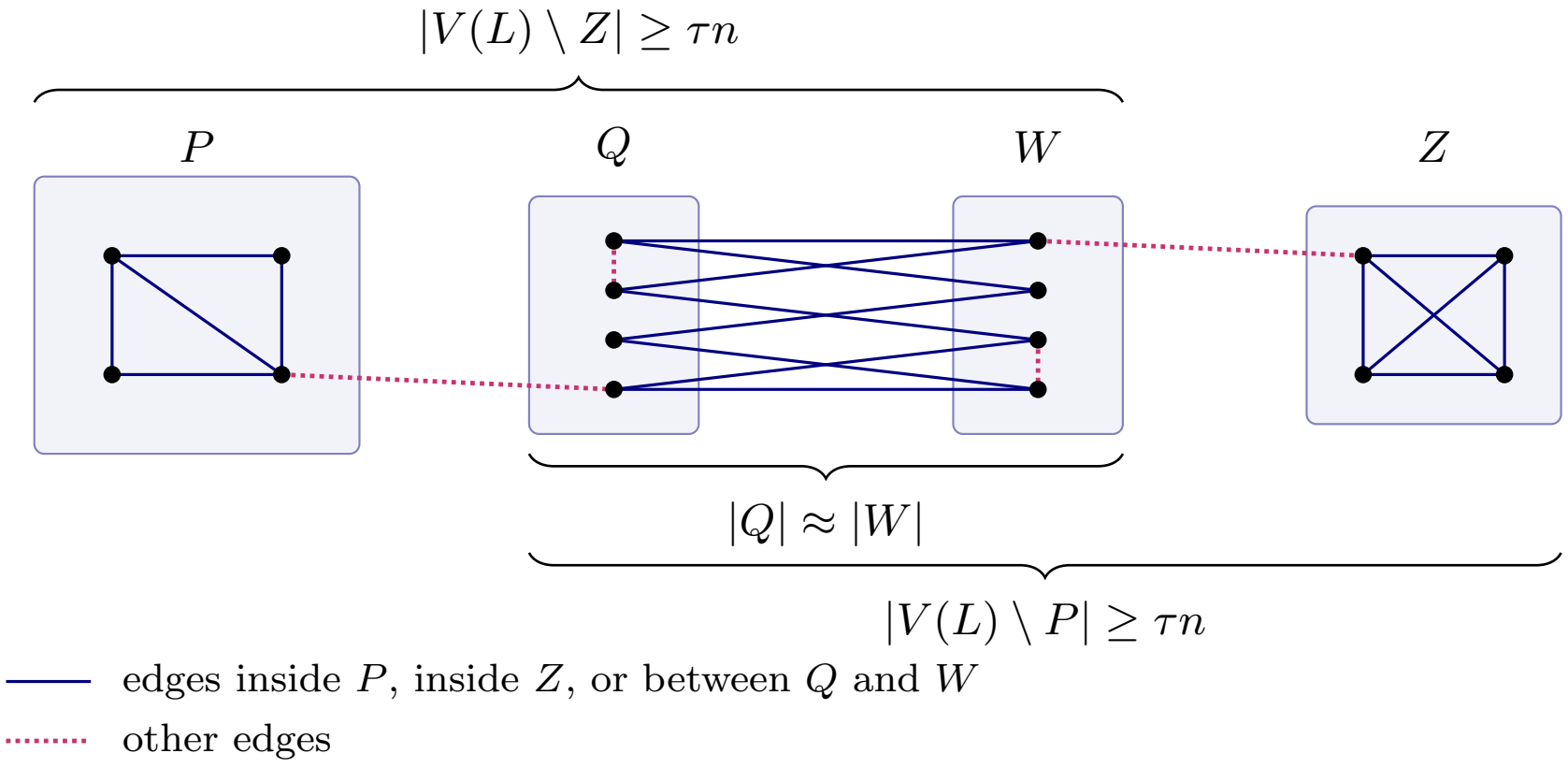

Let $(P,Q,W,Z)$ be a labeled partition of the vertex set of a graph, allowing empty sets.
Let $\pi$ be the map on the labels $P,Q,W,Z$ given by $\pi(P)=P$, $\pi(Q)=W$, $\pi(W)=Q$ and $\pi(Z)=Z$.
Then an edge lies inside $P$, inside $Z$, or between $Q$ and $W$ if and only if its ends lie in $C$ and $\pi(C)$ for some $C \in \{P,Q,W,Z\}$ (Figure~\ref{fig:four_sets}).

\needspace{9\baselineskip}
\begin{lemma}\label{lem:four_sets}
Let $0<\nu\le\tau<1$, let $n,r\ge 1$ be integers, and let $L$ be an $r$-regular graph on $n$ vertices which is not a robust $(\nu,\tau)$-expander. Then there exists a partition $V(L) = P\cup Q\cup W\cup Z$ into possibly empty sets such that the following hold.
\begin{enumerate}[label=\textup{(F\arabic*)}]
    \item\label{F1} $|V(L)\setminus P|\ge \tau n$ and $|V(L)\setminus Z|\ge \tau n$.
    \item\label{F2} Fewer than $3\nu n^2$ edges of $L$ lie outside $L[P]\cup L[Q,W]\cup L[Z]$.
    \item\label{F3} $\big| |Q|-|W|\big|<3\nu n^2/r$.
\end{enumerate}
\end{lemma}

\begin{proof}
Since $L$ is not a robust $(\nu,\tau)$-expander, there exists $X\subseteq V(L)$ with $\tau n\le |X|\le (1-\tau)n$ such that the set $Y$ of vertices with at least $\nu n$ neighbors in $X$ in the graph $L$ satisfies $|Y|<|X|+\nu n$. Let
\begin{align*}
    P:=X\cap Y, \quad Q:=X\setminus Y,\quad W:=Y\setminus X, \quad\text{and}\quad Z:=V(L)\setminus (X\cup Y).
\end{align*}
Then $|V(L)\setminus P|\ge |V(L) \setminus X|\ge \tau n$ and $|V(L)\setminus Z|=|X\cup Y|\ge |X|\ge \tau n$, so~\ref{F1} holds.
 
Let
\begin{align*}
    D_1:= \sum_{v\notin Y} d_L(v,X)\quad\text{and}\quad D_2:=\sum_{v\in Y} d_L(v,V(L)\setminus X).
\end{align*}
By the definition of $Y$, each vertex outside $Y$ has fewer than $\nu n$ neighbors in $X$, which implies $D_1<\nu n^2$. Summing the degrees in $L$ over $X$ and over $Y$, we obtain $r|X|-D_1=\sum_{v\in Y}d_L(v,X)=r|Y|-D_2$. Hence
\begin{align*}
    D_2=r(|Y|-|X|)+D_1< r\nu n+\nu n^2\le 2\nu n^2.
\end{align*}
The edges of $L$ outside $L[P]\cup L[Q,W]\cup L[Z]$ are exactly the edges inside $Q$, inside $W$, or between one of the pairs $(P,Q)$, $(P,W)$, $(P,Z)$, $(Q,Z)$ and $(W,Z)$. Expanding $D_1$ and $D_2$ over the four sets, we obtain
\begin{align*}
    D_1 &=2e_L(Q)+e_L(P,Q)+e_L(P,Z)+e_L(Q,Z), \text{ and}\\
    D_2 &=2e_L(W)+e_L(P,W)+e_L(P,Z)+e_L(W,Z).
\end{align*}
Thus each such edge contributes at least one to $D_1+D_2$, and so there are fewer than $3\nu n^2$ such edges. This proves~\ref{F2}.
 
Since $|Q|-|W|=|X|-|Y|$, the identity $r|X|-D_1=r|Y|-D_2$ yields $r(|Q|-|W|)=D_1-D_2$. Hence $\big||Q|-|W|\big|<3\nu n^2/r$, proving~\ref{F3}.
\end{proof}

For graphs of minimum degree close to $n/2$, the following theorem of K\"uhn, Lapinskas and Osthus gives a more precise description. We also use two results on Hamilton cycles in almost bipartite graphs.
Roughly speaking, a graph is almost bipartite if its vertex set splits into two sets of about equal size which both induce only a small number of edges. Theorems~\ref{thm:almost_bipartite_ham_decomp} and~\ref{thm:almost_bipartite} state the exact conditions.
Theorems~\ref{thm:trichotomy} and~\ref{thm:almost_bipartite_ham_decomp} are needed in the proof of Lemma~\ref{lem:nearhalf-regular-decomposition}, and Theorem~\ref{thm:almost_bipartite} in the balanced case (Section~\ref{subsec:balanced}).

\begin{theorem}[K\"uhn, Lapinskas and Osthus~{\cite[Lemma~26]{KLO2013}}]\label{thm:trichotomy}
Let $0 < 1/n \ll \kappa \ll \nu \ll \tau, \eps < 1$. Let $H$ be a graph on $n$ vertices with $\delta(H) \geq (1/2 - \kappa)n$. Then one of the following holds.
\begin{enumerate}[label=\textup{(\roman*)}]
    \item There exists $A \subseteq V(H)$ with $|A| = \lfloor n/2 \rfloor$ and $e_H(A) \leq \eps n^2$.
    
    \item There exists $A \subseteq V(H)$ with $|A| = \lfloor n/2 \rfloor$ and $e_H(A , V(H) \setminus A) \leq \eps n^2$.
    
    \item $H$ is a robust $(\nu,\tau)$-expander.
\end{enumerate}
\end{theorem}

\begin{theorem}[Csaba, K\"uhn, Lo, Osthus and Treglown~{\cite[Theorem~1.3.5]{cklot2016}}]\label{thm:almost_bipartite_ham_decomp}
There exist $\eps > 0$ and $n_0 \in \mathbb N$ such that the following holds.
Let $H$ be a $D$-regular graph on $n\ge n_0$ vertices, where $D\ge(1/2-\eps)n$ is even, and suppose that $e_H(A),e_H(V(H)\setminus A)\le\eps n^2$ for some $A\subseteq V(H)$ with $|A|=\lfloor n/2\rfloor$. Then $H$ has a Hamilton decomposition.
\end{theorem}

\begin{theorem}[Csaba, K\"uhn, Lo, Osthus and Treglown~{\cite[Theorem~1.3.8]{cklot2016}}]\label{thm:almost_bipartite}
For any $\alpha > 0$, there exist $\eps > 0$ and $n_0 \in \mathbb N$ such that the following holds.
Let $H$ be a graph on $n\ge n_0$ vertices with $\delta(H)\ge(1/2-\eps)n$ and a $D$-factor for some even $D\in[n/100,(1/2-\alpha)n]$, and suppose that $e_H(A),e_H(V(H)\setminus A)\le\eps n^2$ for some $A\subseteq V(H)$ with $|A|=\lfloor n/2\rfloor$. Then $H$ contains $D/2$ pairwise edge-disjoint Hamilton cycles.
\end{theorem}

\section{Factors of degree well below \texorpdfstring{$n/2$}{n/2}}\label{sec:small-factor}

In this section, we prove Theorem~\ref{thm:packing_ham} for Dirac graphs $G$ with ${\rm reg}(G)\le(1/2-\eta)n$ (Lemma~\ref{lem:small_degree}). For a Dirac graph $G$ in this range, set $r:={\rm reg}(G)$ and choose an $r$-Tutte pair $(S,T)$ by Corollary~\ref{cor:tutte_certificate}. We distinguish three cases according to the sizes of $S$ and $T$ (Lemma~\ref{lem:R1R2R3}). In the interior case, we show that every $r$-factor is a robust expander, and we decompose an arbitrary $r$-factor (Section~\ref{subsec:interior}). In the saturated case, we replace the edges of an $r$-factor between large subsets of $S$ and $T$ to obtain an $r$-factor which is a robust expander, and we decompose this factor (Sections~\ref{subsec:replacement} and~\ref{subsec:saturated}). In the balanced case, we find the Hamilton cycles in an almost bipartite graph which contains an $r$-factor (Section~\ref{subsec:balanced}).

Recall that $s=|S|$, $t=|T|$ and $U=V(G)\setminus(S\cup T)$, and that for an $r$-factor $F$ of $G$, the edges of $G-F$ are free and $\Lambda$ counts the ends in $S$ of edges of $F$ not going to $T$ and the ends in $T$ of free edges not going to $S$. By a theorem of Hartke, Martin and Seacrest (see~\cite[Theorem~4]{KLO2013}), every Dirac graph $G$ on $n$ vertices satisfies ${\rm reg}(G)>n/4-1$.

We state the division for a sequence of graphs and pass to limits, where approximate equalities become exact. The limit $(a,b)$ of $(|S|/n,|T|/n)$ then lies in a region as in Figure~\ref{fig:three-cases}(b). Its two marked corners are the saturated and the balanced case, and all its other points belong to the interior case. If $r/n\to1/4$, the two corners coincide, and this point belongs to the balanced case.

\begin{lemma}\label{lem:R1R2R3}
Let $\eta>0$. For each $i\in\mathbb{N}$, let $G_i$ be a graph on $n_i$ vertices with $\delta(G_i)\ge n_i/2$ and $r_i:={\rm reg}(G_i)\le (1/2-\eta)n_i$, where $n_i\to\infty$, and let $(S_i,T_i)$ be an $r_i$-Tutte pair of $G_i$. Suppose that
\begin{align*}
    \frac{r_i}{n_i}\to\theta,\quad\frac{|S_i|}{n_i}\to a,\quad\text{and}\quad\frac{|T_i|}{n_i}\to b.
\end{align*}
Then exactly one of the following holds.
\begin{enumerate}[label=\textup{(R\arabic*)}]
    \item\label{R1} \textup{(Interior case)} $1 - 2\theta < a < 1/2$.
    \item\label{R2} \textup{(Saturated case)} $(a,b) = (1 - 2\theta, 2\theta)$ and $\theta > 1/4$.
    \item\label{R3} \textup{(Balanced case)} $(a,b) = (1/2,1/2)$.
\end{enumerate}
\end{lemma}
\begin{proof}
For simplicity, we omit the index $i$ and write $G:=G_i$, $n:=n_i$, $r:=r_i$, $S:=S_i$ and $T:=T_i$.

For all sufficiently large $n$, we have $n/2-r\ge\eta n\ge5$, so Corollary~\ref{cor:tutte_certificate} implies $s+t\ge n/4$. As $s<t$ by Definition~\ref{def:tutte_pair}, this yields $t>n/8$, and hence $b\ge1/8$. Since $s<t$ and $s+t\le n$, we also have $0\le a\le b\le1-a$, which implies $a\le1/2$. Moreover, $\theta\le1/2-\eta<1/2$. Dividing~\eqref{eqn:certificate} by $n^2$ and letting $n\to\infty$, we obtain $(1/2-\theta)b+(\theta-b)a\le0$, that is, $(a+\theta-1/2)b\ge\theta a$. As $b>0$ and $\theta a\ge0$, this implies $a+\theta-1/2\ge0$, and so $b\le1-a$ yields
\begin{equation}\label{eqn:R1R2R3_ineq}
    0\le\Big(a+\theta-\frac12\Big)b-\theta a\le\Big(a+\theta-\frac12\Big)(1-a)-\theta a=\Big(\frac12-a\Big)(a+2\theta-1).
\end{equation}

If $a=1/2$, then $a\le b\le1-a$ gives $b=1/2$, and so~\ref{R3} holds. Suppose now that $a<1/2$. Then~\eqref{eqn:R1R2R3_ineq} gives $a\ge1-2\theta$.

If $a=1-2\theta$, then the right-hand side of~\eqref{eqn:R1R2R3_ineq} is zero, and so equality holds in its second inequality. As $a+\theta-1/2=1/2-\theta>0$, this gives $b=1-a=2\theta$, and so~\ref{R2} holds, where $\theta>1/4$ since $1-2\theta=a<1/2$.

If $1-2\theta<a<1/2$, then~\ref{R1} holds. Clearly, the three cases are disjoint.
\end{proof}

\subsection{The interior case}\label{subsec:interior}

We now treat the interior case, in which every $r$-factor is a robust expander. We state the lemma for minimum degree at least $cn$ with $c\ge1/2$, so that it also applies in Section~\ref{subsec:large_degree}. For $c=1/2$, its hypothesis~\eqref{eqn:interior_hyp} is a quantitative form of~\ref{R1} and of $\theta<1/2$, with $\theta=r/n$ and $a=s/n$.

\begin{lemma}\label{lem:interior}
Let $1/2\le c<1$ and $0<1/n\ll\nu\ll\gamma,\tau<1$. Let $(S,T)$ be an $r$-Tutte pair of a graph $G$ on $n$ vertices with $\delta(G)\ge cn$, where $s=|S|$. Suppose that
\begin{align}\label{eqn:interior_hyp}
    r\le(c-\gamma)n\quad\text{and}\quad\max\{\gamma n,n-2r+\gamma n\}\le s\le(1/2-\gamma)n.
\end{align}
Then every $r$-factor of $G$ is a robust $(\nu,\tau)$-expander.
\end{lemma}
\begin{proof}
Let $F$ be an $r$-factor of $G$. Suppose that $F$ is not a robust $(\nu,\tau)$-expander, and let $P,Q,W,Z$ be the partition given by Lemma~\ref{lem:four_sets}. We use the Tutte pair to show that almost all vertices of $S$ lie in one of these four sets, and we then rule out each choice of this set. Choose $\beta$ so that $\nu\ll\beta\ll\gamma,\tau$. The bounds $n-2r+\gamma n\le s\le(1/2-\gamma)n$ imply $r\ge(1/4+\gamma)n$. Recall that $\pi(P)=P$, $\pi(Z)=Z$, $\pi(Q)=W$ and $\pi(W)=Q$.

Let $S'$ consist of the vertices $v\in S$ for which $d_F(v,S\cup U)\le\beta n$ and at most $\beta n$ incident edges of $F$ lie outside $F[P]\cup F[Q,W]\cup F[Z]$. We first show that $|S\setminus S'|\le\beta n$. By~\eqref{eqn:certificate}, we have
\[
    \sum_{v\in S}d_F(v,S\cup U)=2e_F(S)+e_F(S,U)\le\Lambda<2n,
\]
and hence there are at most $2/\beta$ vertices $v\in S$ with $d_F(v,S\cup U)>\beta n$. Since the edges of $F$ outside $F[P]\cup F[Q,W]\cup F[Z]$ have at most $6\nu n^2$ ends in total by~\ref{F2}, there are at most $6\nu n/\beta$ vertices incident to more than $\beta n$ such edges. Therefore, as $1/n, \nu \ll \beta$, we have $|S\setminus S'|\le 2/\beta+6\nu n/\beta\le\beta n$.

Let $v\in S'$. Then $d_F(v,T)=r-d_F(v,S\cup U)\ge r-\beta n$, and at most $\beta n$ of these edges lie outside $F[P]\cup F[Q,W]\cup F[Z]$. Thus, if $v$ lies in $C\in\{P,Q,W,Z\}$, then
\begin{align}\label{eqn:good_partner}
    |T\cap\pi(C)|\geq d_F(v,T\cap\pi(C))\ge r-2\beta n.
\end{align}

\begin{claim}\label{cl:one_set}
All vertices of $S'$ lie in the same set $C_0\in\{P,Q,W,Z\}$.
\end{claim}
\claimproof
We have $s\ge\gamma n>\beta n$, so $S'$ is nonempty. Suppose that two of its vertices lie in distinct sets $C_1\ne C_2$. Then $\pi(C_1)$ and $\pi(C_2)$ are disjoint, and each of them contains at least $r-2\beta n$ vertices of $T$ by~\eqref{eqn:good_partner}. Thus, by~\eqref{eqn:interior_hyp},
\[
    t\ge 2r-4\beta n>2r-\gamma n\ge n-s,
\]
contrary to $s+t\le n$.
\endclaimproof

We first show that $C_0\notin\{P,Z\}$, since otherwise too many edges of $F$ enter $C_0$ from outside. Suppose that $C_0\in\{P,Z\}$. Then $\pi(C_0)=C_0$, and $C_0$ contains at least $s-\beta n$ vertices of $S'$ and at least $r-2\beta n$ vertices of $T$ by~\eqref{eqn:good_partner}. Together with $s\ge n-2r+\gamma n$ and $\beta\ll\gamma$, we have $|C_0|\ge s+r-3\beta n\ge n-r+\gamma n/2$. By~\ref{F1}, at least $\tau n$ vertices lie outside $C_0$, and each sends at least $r-(n-|C_0|)\ge\gamma n/2$ edges of $F$ into $C_0$. So, at least $\gamma\tau n^2/2$ edges of $F$ enter $C_0$ from outside, and none of them lies in $F[P]\cup F[Q,W]\cup F[Z]$. This contradicts~\ref{F2}, as $\nu\ll\gamma,\tau$. Hence $C_0\in\{Q,W\}$, and by symmetry we may assume that $C_0=Q$.

Let $T_W:=T\cap W$ and $t_W:=|T_W|$. Then almost all edges of $F$ from $S$ go to $T_W$, and almost all edges of $G$ between $T_W$ and $T\cup U$ are edges of $F$. The degrees in $F$ of the vertices of $T_W$ sum to $rt_W$, which is too small for both kinds of edges.

First, by~\eqref{eqn:good_partner} with $C=Q$, every vertex of $S'$ has at least $r-2\beta n$ neighbors in $T_W$ in the graph $F$. Since $|S'|\ge s-\beta n$,
\begin{align}\label{eqn:from_S}
    e_F(S,T_W)\ge (s-\beta n)(r-2\beta n)\ge rs-3\beta n^2.
\end{align}
Second, let $y\in T_W$. Since $\delta(G)\ge cn$ and $V(G)\setminus S=T\cup U$, we have $d_G(y,T\cup U)\ge cn-s$, and hence
\begin{align*}
    d_F(y,T\cup U)\ge cn-s-d_{G-F}(y,T\cup U).
\end{align*}
As $T_W\subseteq T$, the sum of $d_{G-F}(y,T\cup U)$ over all $y\in T_W$ is at most $2e_{G-F}(T)+e_{G-F}(T,U)\le\Lambda<2n$ by~\eqref{eqn:certificate}. Therefore
\begin{align}\label{eqn:from_TW}
    \sum_{y\in T_W}d_F(y,T\cup U)\ge t_W(cn-s)-2n.
\end{align}
Since $T_W$ is disjoint from $S$, we have
\begin{align*}
    rt_W=\sum_{y\in T_W}d_F(y)=e_F(S,T_W)+\sum_{y\in T_W}d_F(y,T\cup U).
\end{align*} Together with~\eqref{eqn:from_S},~\eqref{eqn:from_TW} and $1/n\ll\beta$, this gives $rs+t_W(cn-s)-4\beta n^2\le rt_W$, that is,
\begin{align}\label{eqn:interior_count}
    t_W(r+s-cn)\ge rs-4\beta n^2.
\end{align}
Since $r\ge n/4$, $s\ge\gamma n$ and $\beta\ll\gamma$, the right-hand side of~\eqref{eqn:interior_count} is positive, and so $r+s-cn>0$. Moreover, $|Q|+|W|\le n$, property~\ref{F3} and $r\ge n/4$ give $t_W\le|W|\le n/2+12\nu n\le n/2+\beta n$. Multiplying this bound by $r+s-cn>0$ and using~\eqref{eqn:interior_count} and $r+s-cn\le r\le n$, we obtain
\begin{align}\label{eqn:interior_upperbound}
    rs-\frac n2(r+s-cn)\le5\beta n^2.
\end{align}
On the other hand, by~\eqref{eqn:interior_hyp} and $c\ge1/2$,
\begin{align*}
    rs-\frac n2(r+s-cn)=(cn-r)\Big(\frac n2-s\Big)+\Big(c-\frac12\Big)ns\ge\gamma^2n^2,
\end{align*}
which contradicts~\eqref{eqn:interior_upperbound}, as $\beta\ll\gamma$.
\end{proof}

\subsection{Degree-constrained bipartite subgraphs}\label{subsec:replacement}

\begin{figure}[htbp]
\centering
\begin{tikzpicture}[x=1cm,y=1cm,font=\small]
\tikzset{
  sx/F/.style={draw=darkblue,line width=.8pt},
  sx/free/.style={draw=cerisepink,dashed,line width=.5pt}
}
  \draw[fhfig/shore] (0,0) rectangle (1.6,4.0);
  \draw[fhfig/shore] (4.2,0) rectangle (6.8,4.0);
  \draw[black!40,densely dotted] (0,2.0)--(1.6,2.0);
  \draw[black!40,densely dotted] (4.2,2.0)--(6.8,2.0);
  \node at (0.8,4.35) {$S$};
  \node at (5.5,4.35) {$T$};
  \node[anchor=east] at (-0.05,3.0) {$S_1$};
  \node[anchor=east] at (-0.05,1.0) {$S_2$};
  \node[anchor=west] at (6.85,3.0) {$T_1$};
  \node[anchor=west] at (6.85,1.0) {$T_2$};
  \coordinate (a1) at (1.0,3.4); \coordinate (a2) at (1.0,2.6);
  \coordinate (a3) at (1.0,1.4); \coordinate (a4) at (1.0,0.6);
  \coordinate (b1) at (4.8,3.5); \coordinate (b2) at (4.8,2.5); \coordinate (c1) at (6.1,3.0);
  \coordinate (b3) at (4.8,1.5); \coordinate (b4) at (4.8,0.5); \coordinate (c2) at (6.1,1.0);
  \foreach \u in {a1,a2} {\foreach \v in {b3,b4} {\draw[sx/free] (\u)--(\v);}}
  \foreach \u in {a3,a4} {\foreach \v in {b1,b2} {\draw[sx/free] (\u)--(\v);}}
  \foreach \u in {a1,a2} {\foreach \v in {b1,b2} {\draw[sx/F] (\u)--(\v);}}
  \foreach \u in {a3,a4} {\foreach \v in {b3,b4} {\draw[sx/F] (\u)--(\v);}}
  \draw[sx/F] (b1)--(c1); \draw[sx/F] (b2)--(c1);
  \draw[sx/F] (b3)--(c2); \draw[sx/F] (b4)--(c2);
  \foreach \p in {a1,a2,a3,a4,b1,b2,b3,b4,c1,c2} {\node[fhfig/vertex] at (\p) {};}
  \node[font=\footnotesize,anchor=north east] at (6.75,3.95) {$m$-regular};
  \node[font=\footnotesize,anchor=north east] at (6.75,1.95) {$m$-regular};
  \node[font=\footnotesize] at (0.8,-0.3) {$4m$};
  \node[font=\footnotesize] at (5.5,-0.3) {$6m$};
\end{tikzpicture}
\caption{A Dirac graph $G$ and some edges of a disconnected ${\rm reg}(G)$-factor (solid). Some of the free edges are drawn dashed.}
\label{fig:saturated-example}
\end{figure}
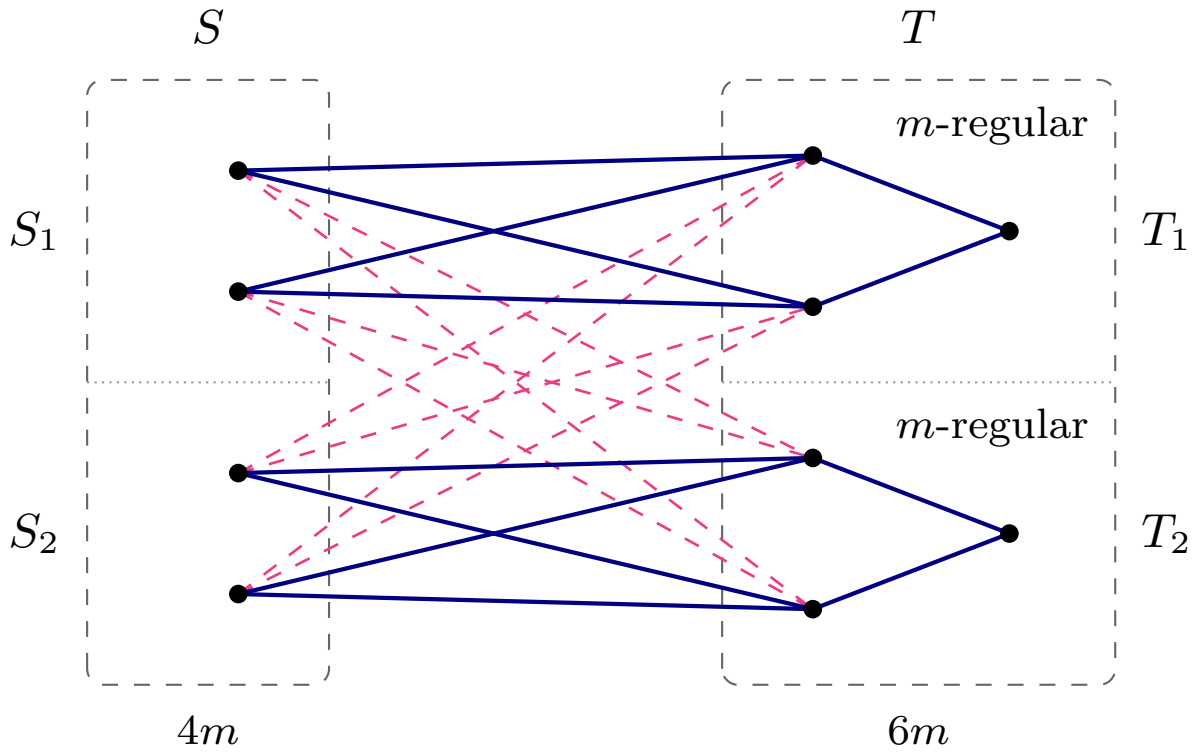

In the saturated case, an $r$-factor is not necessarily a robust expander, and it may even be disconnected. For example, let $m\ge2$ be even. Let $S$ and $T$ be disjoint sets of $4m$ and $6m$ vertices, with equipartitions $\{S_1,S_2\}$ and $\{T_1,T_2\}$, and let $G$ consist of the complete bipartite graph between $S$ and $T$ and an $m$-regular graph inside each of $T_1$ and $T_2$ (Figure~\ref{fig:saturated-example}). Then $G$ is a Dirac graph on $n=10m$ vertices. In a $k$-factor of $G$, exactly $k(|T|-|S|)/2=km$ edges lie inside $T$, as in the example with parts $V_1$ and $V_2$ in the introduction, while $G$ has only $3m^2$ edges inside $T$. Hence ${\rm reg}(G)\le3m$, and the edges between $S_1$ and $T_1$ and between $S_2$ and $T_2$, together with the edges inside $T$, form a disconnected $3m$-factor. Thus $r={\rm reg}(G)=3m$, and $(S,T)$ is an $r$-Tutte pair with $|S|=n-2r$ and $|T|=2r$, since $U=\varnothing$ gives $q_r(S,T)=0$ and $\Lambda=6m\cdot m+r(4m-6m)=0<2(|T|-|S|)$.

We therefore replace the edges of a given $r$-factor between large subsets of $S$ and $T$, where $G$ is almost complete and the factor uses only about half of the edges, by a bipartite graph with the same degrees which contains a random bipartite graph. The new $r$-factor is a robust expander (Lemma~\ref{lem:replacement}).

\begin{lemma}\label{lem:replacement}
Let $0<1/n\ll\nu,\delta_0\ll \zeta, \tau<1$. Let $L$ be an $r$-regular graph on $n$ vertices. Let $A,B\subseteq V(L)$ be disjoint sets with
\begin{align*}
    \zeta n\le|A|\le|B|-\zeta n\quad\text{and}\quad |V(L)\setminus (A\cup B)|\le \delta_0 n.
\end{align*}
Let $H$ be a bipartite graph with parts $A$ and $B$ in which every vertex has at most $\delta_0 n$ non-neighbors in the other part. Suppose that $d_L(v,Y)=|Y|/2\pm\delta_0 n$ for every choice of $\{X,Y\}=\{A,B\}$ and every $v\in X$.
Then $H$ has a spanning subgraph $H'$ such that $d_{H'}(v)=d_{L[A,B]}(v)$ for all $v\in A\cup B$ and $L':=(L-L[A,B])\cup H'$ is an $r$-regular robust $(\nu,\tau)$-expander.
\end{lemma}

\begin{proof}
Choose $\kappa$ such that $\nu,\delta_0\ll\kappa\ll \zeta,\tau$. Let $J$ be the random spanning subgraph of $H$ obtained by keeping each edge independently with probability $1/4$. The degrees in $J$ will be about half of those in $L[A,B]$, and we will obtain the other half by Lemma~\ref{lem:bipartite}. Moreover, $J$ will have many edges between any two large subsets of $A$ and $B$, and we use this to show that $L'$ is a robust expander. Since every vertex has at most $\delta_0 n$ non-neighbors in the other part in $H$, Chernoff's inequality (Lemma~\ref{lem:chernoff}) and a union bound show that, with probability tending to one,
\begin{align}\label{eqn:J_degrees}
    d_J(x)=|B|/4\pm\delta_0 n\ \text{ for all }x\in A,\quad\text{and}\quad d_J(y)=|A|/4\pm\delta_0 n\ \text{ for all }y\in B.
\end{align}

If $X\subseteq A$ and $Y\subseteq B$ with $|X|,|Y|\ge\kappa n$, then $e_H(X,Y)\ge(1-\delta_0/\kappa)|X||Y|$, 
so applying Lemma~\ref{lem:chernoff} again, the event $e_J(X,Y)<|X||Y|/5$ has probability at most $\exp(-\Omega(\kappa^2n^2))$.
As there are at most $2^n$ such pairs $(X,Y)$, by a union bound, with probability tending to one,
\begin{align}\label{eqn:J_dense}
    e_J(X,Y)\ge|X||Y|/5\quad\text{for all } X\subseteq A \text{ and } Y\subseteq B \text{ with } |X|,|Y|\ge\kappa n.
\end{align}

Thus, we can fix an outcome $J$ which satisfies both~\eqref{eqn:J_degrees} and~\eqref{eqn:J_dense}.

Let $g_v:=d_{L[A,B]}(v)-d_J(v)$ for all $v\in A\cup B$. By~\eqref{eqn:J_degrees} and the assumptions, we have $g_x=|B|/4\pm2\delta_0 n$ for all $x\in A$. As $|B|\ge \zeta n$ and $\delta_0\ll \zeta$, we obtain
\begin{align*}
    d_{H-J}(x)\ge\frac{3|B|}{4}-2\delta_0 n\ge\frac{7|B|}{10}\quad\text{and}\quad\frac{|B|}{5}\le g_x\le\frac{3|B|}{10}\quad\text{for all }x\in A.
\end{align*}
Similarly, as $|A|\ge\zeta n$, we have $d_{H-J}(y)\ge7|A|/10$ and $|A|/5\le g_y\le3|A|/10$ for all $y\in B$. Moreover, $\sum_{v\in A}g_v=\sum_{w\in B}g_w=e_L(A,B)-e(J)$. Thus Lemma~\ref{lem:bipartite}, applied to $H-J$, yields a spanning subgraph $R'$ of $H-J$ with $d_{R'}(v)=g_v$ for all $v\in A\cup B$. Let $H':=J\cup R'$. Then $d_{H'}(v)=d_{L[A,B]}(v)$ for all $v\in A\cup B$, so $L'$ is $r$-regular.

Suppose to the contrary that $L'$ is not a robust $(\nu,\tau)$-expander, and let $P,Q,W,Z$ be the partition of $V(L)$ obtained by applying Lemma~\ref{lem:four_sets} to $L'$. Let $C,C'\in\{P,Q,W,Z\}$ with $C'\ne\pi(C)$. Then no edge between $C$ and $C'$ lies in $L'[P]\cup L'[Q,W]\cup L'[Z]$. If both $|A\cap C|$ and $|B\cap C'|$ were at least $\kappa n$, then by~\eqref{eqn:J_dense}, $L'\supseteq J$ would contain at least $\kappa^2n^2/5>3\nu n^2$ such edges since $\nu\ll\kappa$. This would contradict~\ref{F2}. Hence
\begin{align}\label{eqn:small_pairs}
    \min\{|A\cap C|,|B\cap C'|\}<\kappa n \quad\text{whenever } C'\ne\pi(C).
\end{align}
We first show that almost all of $B$ lies in one set $C$ and almost all of $A$ lies in $\pi(C)$. We then obtain a contradiction to~\ref{F1} if $C\in\{P,Z\}$, and to~\ref{F3} if $C\in\{Q,W\}$, since then $|Q|$ and $|W|$ differ by about $|B|-|A|\ge\zeta n$. By the pigeonhole principle, there exists $C\in\{P,Q,W,Z\}$ with $|B\cap C|\ge |B|/4\ge \zeta n/4\ge \kappa n$. For every $D\in\{P,Q,W,Z\}$ with $D\ne\pi(C)$, we have $C\ne\pi(D)$, and so~\eqref{eqn:small_pairs} applied to the pair $(D,C)$ gives $|A\cap D|<\kappa n$. Summing over the three sets $D\ne\pi(C)$, we obtain $|A\setminus\pi(C)|<3\kappa n$. As $|A\cap\pi(C)|\ge|A|-3\kappa n>\kappa n$, the same argument with the pairs $(\pi(C),D)$, where $D\ne C$, shows that $|B\cap D|<\kappa n$ for all $D\ne C$. Hence $|B\setminus C|<3\kappa n$.

If $C=P$, then $\pi(C)=P$, and since $\delta_0\ll \kappa \ll \tau$, we have
\begin{align*}
    |V(L)\setminus P|\le |A\setminus P|+|B\setminus P|+|V(L)\setminus (A\cup B)|<6\kappa n+\delta_0 n<\tau n,
\end{align*}
contradicting~\ref{F1}. Similarly, $C\ne Z$. Hence $\{C,\pi(C)\}=\{Q,W\}$, and so $\pi(C)\cap B\subseteq B\setminus C$. Using $|B\setminus C|<3\kappa n$, $|B|-|A|\ge \zeta n$ and $\delta_0\ll\kappa\ll \zeta$, we obtain
\begin{align*}
    \big||Q|-|W|\big|
    &\ge|C|-|\pi(C)|\ge|B\cap C|-|A|-|B\setminus C|-|V(L)\setminus(A\cup B)|\\
    &>|B|-|A|-6\kappa n-\delta_0 n\ge\frac{\zeta n}{2}.
\end{align*}
On the other hand, every $x\in A$ satisfies $r\ge d_L(x,B)\ge|B|/2-\delta_0 n\ge \zeta n/2$, since $|B|\ge 2\zeta n$. Therefore, $\big| |Q|-|W|\big|<3\nu n^2/r\le6\nu n/\zeta<\zeta n/2$ by~\ref{F3} and $\nu\ll \zeta$, a contradiction.
\end{proof}

\subsection{The saturated case}\label{subsec:saturated}

Recall that in the saturated case, we have $s\approx n-2r$, $t\approx 2r$ and $|U|=o(n)$, and $r-n/4$ is linear in $n$. Thus $t-s\approx 4r-n$ is linear in $n$, as Lemma~\ref{lem:replacement} requires.

\begin{lemma}\label{lem:saturated}
Let $0<1/n\ll\sigma\ll\zeta<1$, and let $(S,T)$ be an $r$-Tutte pair of a Dirac graph $G$ on $n$ vertices, where $r={\rm reg}(G)$, $s=|S|$ and $t=|T|$. Suppose that
\begin{align}\label{eqn:saturated_hyp}
    \Big(\frac{1}{4}+\zeta\Big)n\le r\le\Big(\frac{1}{2}-\zeta\Big)n,\quad s=n-2r\pm\sigma n, \quad\text{and}\quad t=2r\pm\sigma n.
\end{align}
Then $G$ satisfies the conclusion of Theorem~\ref{thm:packing_ham}.
\end{lemma}

\begin{proof}
Let $\tau>0$ be sufficiently small for Lemma~\ref{lem:odd_reduction}, and choose $\nu$ and $\beta$ such that $1/n\ll\nu\ll\zeta,\tau$ and $\sigma\ll \beta\ll\zeta,\tau$, so that Lemma~\ref{lem:replacement} can be applied with $\delta_0=4\beta$. Let $F$ be an $r$-factor of $G$.

\begin{claim}
There exist $S_0\subseteq S$ and $T_0\subseteq T$ which satisfy the hypotheses of Lemma~\ref{lem:replacement} with $L=F$, $A=S_0$, $B=T_0$, $H=G[S_0,T_0]$ and $\delta_0=4\beta$.
\end{claim}
\claimproof
We choose as $S_0$ and $T_0$ the vertices of $S$ and $T$ at which $G$ and $F$ look almost as in the example of Section~\ref{subsec:replacement}. To each vertex of $S\cup T$, we assign a nonnegative value which is zero in that example. Let $\Gamma:=\Lambda-(n/2-r)t-(r-t)s$. By~\eqref{eqn:dirac_identity}, we have
\begin{align*}
    \Gamma=\sum_{y\in T}\Big(d_G(y)-\frac{n}{2}\Big)+\big(st-e_G(S,T)\big),
\end{align*}
and both terms on the right-hand side are nonnegative. Writing $s=n-2r+(s-(n-2r))$ and $t=2r+(t-2r)$, we obtain
\begin{align*}
\Gamma=\Lambda+\Big(\frac{n}{2}-r\Big)(t-2r)+r\big(s-(n-2r)\big)+\big(s-(n-2r)\big)(t-2r).
\end{align*}
Using~\eqref{eqn:certificate} and~\eqref{eqn:saturated_hyp}, we have $\Gamma\le 2n+\sigma n^2$. Hence $\Lambda+\Gamma\le 4n+\sigma n^2\le 2\sigma n^2$ since $1/n\ll\sigma$.

If $\Lambda=\Gamma=0$, as in that example, then every $x\in S$ has all its edges of $F$ in $T$ and is adjacent in $G$ to all of $T$, and every $y\in T$ has degree $n/2$ in $G$, is adjacent to all of $S$ and has no free neighbor in $T\cup U$. Let
\begin{align*}
    m_x&:=d_F(x,S\cup U)+\big(t-d_G(x,T) \big) \quad\text{for } x\in S, \text{ and}\\
    m_y&:=\Big(d_G(y)-\frac{n}{2}\Big)+\big(s-d_G(y,S)\big)+d_{G-F}(y,T\cup U) \quad\text{for } y\in T.
\end{align*}
All terms in these definitions are nonnegative, and
\begin{align*}
    \sum_{x\in S}m_x&=2e_F(S)+e_F(S,U)+\big(st-e_G(S,T)\big)\le\Lambda+\Gamma,\quad\text{and}\\
    \sum_{y\in T}m_y&=\Gamma+2e_{G-F}(T)+e_{G-F}(T,U)\le\Gamma+\Lambda.
\end{align*}

Let $S_0$ be the set of vertices $x\in S$ with $m_x\le \beta n$, and let $T_0$ be the set of vertices $y\in T$ with $m_y\le \beta n$. As $\Lambda+\Gamma\le2\sigma n^2$, we have
\begin{align*}
    |S\setminus S_0|, |T\setminus T_0|\le \frac{2\sigma n^2}{\beta n}\le\frac{\beta n}{2}.
\end{align*}
We now check the sizes of $S_0$ and $T_0$. The hypotheses~\eqref{eqn:saturated_hyp} and $\sigma\ll \beta\ll\zeta$ imply
\begin{align*}
    |S_0|\ge n-2r-\sigma n-\frac{\beta n}{2}\ge\zeta n\quad\text{and}\quad |T_0|-|S_0|\ge (t-s)-\frac{\beta n}{2}\ge 4r-n-2\sigma n-\frac{\beta n}{2}\ge 3\zeta n.
\end{align*}
Thus $\zeta n\le|S_0|\le|T_0|-\zeta n$. Moreover, $|U|=n-s-t\le2\sigma n$ by~\eqref{eqn:saturated_hyp}, and so $|V(G)\setminus (S_0\cup T_0)|\le |U|+\beta n\le 2\beta n$ since $\sigma\ll \beta$.

Next, we bound the numbers of non-neighbors in $G[S_0,T_0]$. For every $x\in S_0$, the definition of $m_x$ gives $|T_0\setminus N_G(x)|\le t-d_G(x,T)\le m_x \le \beta n$.
Similarly, every $y\in T_0$ satisfies $|S_0\setminus N_G(y)|\le s-d_G(y,S)\le m_y \le \beta n$.

It remains to check the degrees of $F$ between $S_0$ and $T_0$. Let $x\in S_0$. Then $d_F(x,T)=r-d_F(x, S\cup U) \ge r-m_x\ge r-\beta n$, so $r-2\beta n\le d_F(x,T_0)\le r$ as $|T\setminus T_0|\le\beta n/2$. This implies $d_F(x,T_0)=|T_0|/2\pm 3\beta n$, since $|T_0|=t\pm \beta n=2r\pm 2\beta n$.

Now let $y\in T_0$. Since every edge of $G$ at $y$ is either in $F$ or free, we have $d_G(y)-d_G(y,S)=d_G(y,T\cup U)=r-d_F(y,S)+d_{G-F}(y,T\cup U)$. Solving for $d_F(y,S)$ gives
\begin{align*}
    d_F(y,S)=r-\frac{n}{2}+s-\Big(d_G(y)-\frac{n}{2}\Big)-\big(s-d_G(y,S)\big)+d_{G-F}(y,T\cup U)=r-\frac{n}{2}+s\pm m_y.
\end{align*}
As $r-n/2+s=s/2+(s-(n-2r))/2=s/2\pm\sigma n$ and $m_y\le \beta n$, we obtain $d_F(y,S)=s/2\pm 2\beta n$. Also, $d_F(y,S_0)=d_F(y,S)\pm \beta n$ and $|S_0|=s\pm \beta n$. Hence $d_F(y,S_0)=|S_0|/2\pm 4\beta n$.
\endclaimproof

Let $S_0$ and $T_0$ be given by the claim. Lemma~\ref{lem:replacement} yields a spanning subgraph $H'$ of $G[S_0,T_0]$ such that $(F-F[S_0,T_0])\cup H'$ is an $r$-regular robust $(\nu,\tau)$-expander. This graph is an $r$-factor of $G$, and as $r\ge n/4$, Lemma~\ref{lem:odd_reduction} shows that it has a decomposition into $\lfloor r/2\rfloor$ Hamilton cycles and, if $r$ is odd, one perfect matching.
\end{proof}

\subsection{The balanced case}\label{subsec:balanced}
 
In the balanced case, we cannot argue as in the interior and saturated cases. Almost all edges of an $r$-factor $F$ from $S$ go to $T$, and $G$ has only a few edges inside $T$, so $F$ is almost bipartite between $S$ and $T$. As $|S|\approx|T|\approx n/2$, the set $S$ shows that no $r$-factor $F$ of $G$ is a robust expander: for fixed $\nu>0$, fewer than $2/\nu$ vertices outside $T$ have at least $\nu n$ neighbors in $S$ in $F$. The degree $r$ of $F$ may also be too small to apply Theorem~\ref{thm:almost_bipartite_ham_decomp} or Theorem~\ref{thm:almost_bipartite} to $F$ itself. Instead, we delete from $G$ the free edges inside $S$ whose ends both have many neighbors in $T$. The resulting graph $J\supseteq F$ is almost bipartite and has minimum degree close to $n/2$. We find the Hamilton cycles in $J$ by a theorem of Csaba, K\"uhn, Lo, Osthus and Treglown (Theorem~\ref{thm:almost_bipartite}). If $r$ is odd, we first set aside a perfect matching $M$ of $F$ and apply the theorem to $J-M$, which contains the even factor $F-M$. The Hamilton cycles may use edges not in $F$.

\begin{lemma}\label{lem:balanced}
Let $0<1/n\ll\sigma\ll\eta<1$, and let $(S,T)$ be an $r$-Tutte pair of a Dirac graph $G$ on $n$ vertices, where $r={\rm reg}(G)$, $s=|S|$ and $t=|T|$. Suppose that $r\le(1/2-\eta)n$ and $s,t=n/2\pm\sigma n$. Then $G$ satisfies the conclusion of Theorem~\ref{thm:packing_ham}.
\end{lemma}
\begin{proof}
Let $F$ be an $r$-factor of $G$. Let $\varepsilon\le1/1000$ be small enough for Theorem~\ref{thm:almost_bipartite} with $\alpha=\eta$. Since $\varepsilon$ depends only on $\eta$ and $\sigma\ll\eta$, we may assume that $\sigma\ll\varepsilon$. We first bound $e_G(T)$, $e_F(S)$ and $st-e_G(S,T)$. By the definition of $\Lambda$ and~\eqref{eqn:certificate}, we have
\begin{align*}
    2e_G(T)\le\sum_{v\in T} d_{G-S}(v)=\Lambda+r(t-s)<2n+\sigma n^2.
\end{align*}
Hence $e_G(T)\le\sigma n^2$ since $1/n\ll\sigma$. We also have $e_F(S)\le\Lambda/2<n$ by~\eqref{eqn:certificate}. Moreover,~\eqref{eqn:dirac_identity} and $n/2-s\ge-\sigma n$ give
\begin{equation}\label{eqn:non_neighbor}
    st-e_G(S,T)\le \Lambda+r(t-s)-t(n/2-s)\le 2n+\sigma n^2+\sigma n^2\le 3\sigma n^2.
\end{equation}
 
We delete only free edges inside $S$ whose ends both have many neighbors in $T$. Let $X$ be the set of vertices $x\in S$ with $d_G(x,T)<(1/2-\varepsilon/2)n$. Each $x\in X$ has more than $t-(1/2-\varepsilon/2)n\ge(\varepsilon/2-\sigma)n\ge\varepsilon n/4$ non-neighbors in $T$. Summing over all $x\in X$ and using~\eqref{eqn:non_neighbor}, we have $|X|\cdot\varepsilon n/4<3\sigma n^2$, so $|X|<12\sigma n/\varepsilon$.

Let $J$ be the graph obtained from $G$ by deleting the free edges of $G[S\setminus X]$. Then $F\subseteq J$. Vertices of $T\cup U\cup X$ lose no edge, so they have degree at least $n/2$ in $J$. Every $x\in S\setminus X$ keeps all its edges to $T$, and so $d_J(x)\ge d_G(x,T)\ge(1/2-\varepsilon/2)n$. Thus $\delta(J)\ge (1/2-\varepsilon/2)n$. Moreover,
\begin{align*}
    e_J(S)\le e_F(S)+|X|n<n+\frac{12\sigma}{\varepsilon}n^2\quad\text{and}\quad e_J(T)=e_G(T)\le\sigma n^2.
\end{align*}
 
We now choose a partition of $V(G)$ with the part sizes required by Theorem~\ref{thm:almost_bipartite}. Since $s<t$ and $s+t\le n$, we have $s\le\lfloor n/2\rfloor$. Let $A$ be the union of $S$ and $\lfloor n/2\rfloor-s\le\sigma n$ arbitrary vertices outside $S$, and let $B:=V(G)\setminus A$. Then $B\subseteq T\cup U$, where $|U|=n-s-t\le 2\sigma n$. Since $1/n\ll\sigma\ll\varepsilon$, we obtain
\begin{align*}
    e_J(A)\le n+\frac{12\sigma}{\eps}n^2+\sigma n^2\le\varepsilon n^2 \quad\text{and}\quad e_J(B)\le\sigma n^2+2\sigma n^2\le\varepsilon n^2.
\end{align*}

Recall that $r>n/4-1$, and so $r-1 \ge n/5$ for large $n$.

\begin{claim}
   If $r$ is odd, then $F$ contains a perfect matching.
\end{claim}
\claimproof
Suppose that $F$ does not contain a perfect matching. Then, by Lemma~\ref{lem:no_pm}, there exists $C\subseteq V(G)$ such that $r+2\le|C|\le n/3$ and $c_F(C)<r$. As $c_F(C)<r$, identity~\eqref{eqn:cut_identity} implies $2e_F(C)=r|C|-c_F(C)>r(|C|-1)$. At most $|C|^2/4$ edges of $F$ join $C\cap A$ and $C\cap B$, and $F\subseteq J$, so
\begin{align*}
    e_F(C)-\frac{|C|^2}{4}\le e_F(C\cap A)+e_F(C\cap B)\le e_J(A)+e_J(B)\le2\varepsilon n^2.
\end{align*}
On the other hand, since $r\ge n/5$ and $r+2\le|C|\le n/3$, we have $|C|\ge n/5$ and $2r-|C|\ge n/15$. Hence
\begin{align*}
    e_F(C)-\frac{|C|^2}{4}>\frac{|C|(2r-|C|)}{4}-\frac{r}{2}\ge\frac{n^2}{300}-\frac{n}{2},
\end{align*}
which contradicts the previous inequality, as $\varepsilon\le1/1000$ and $1/n\ll\sigma$.
\endclaimproof

Let $M:=\varnothing$ if $r$ is even and otherwise let $M$ be a perfect matching of $F$, which exists by the claim. Let $D:=r$ if $r$ is even and $D:=r-1$ if $r$ is odd. Then $F-M$ is a $D$-factor of $J-M$, where $D$ is even and $n/100\le D\le(1/2-\eta)n$. Moreover, $\delta(J-M)\ge\delta(J)-1\ge(1/2-\varepsilon)n$, and $e_{J-M}(A),e_{J-M}(B)\le\varepsilon n^2$. Applying Theorem~\ref{thm:almost_bipartite} to $J-M$ with $\alpha=\eta$, we find $D/2$ pairwise edge-disjoint Hamilton cycles in $J-M$. If $r$ is odd, these Hamilton cycles together with $M$ are pairwise edge-disjoint, since $M$ and $J-M$ are edge-disjoint. As $D/2=\lfloor r/2\rfloor$, this proves the lemma. 
\end{proof}

\subsection{Combining the three cases}\label{subsec:small_combined}

\begin{lemma}\label{lem:small_degree}
Let $0<1/n\ll\eta<1$, and let $G$ be a Dirac graph on $n$ vertices with ${\rm reg}(G)\le(1/2-\eta)n$. Then $G$ satisfies the conclusion of Theorem~\ref{thm:packing_ham}.
\end{lemma}
\begin{proof}
Suppose that the lemma fails for some $\eta>0$. Then there exists a sequence of graphs $G_i$ on $n_i$ vertices with $\delta(G_i)\ge n_i/2$, $n_i\to\infty$ and $r_i:={\rm reg}(G_i)\le(1/2-\eta)n_i$ which do not satisfy the conclusion of Theorem~\ref{thm:packing_ham}. For each $i$, let $(S_i,T_i)$ be an $r_i$-Tutte pair of $G_i$. By passing to a subsequence, we may assume that $r_i/n_i\to\theta$, $|S_i|/n_i\to a$ and $|T_i|/n_i\to b$.
By Lemma~\ref{lem:R1R2R3}, exactly one of~\ref{R1}--\ref{R3} holds.

\begin{case}
The interior case holds.
\end{case}

We have $1-2\theta<a<1/2$.
Choose $\gamma$ with $0<\gamma\le\eta$ so that $1-2\theta+\gamma<a< 1/2-\gamma$.
Let $\tau>0$ be sufficiently small for Lemma~\ref{lem:odd_reduction}, and choose $\nu$ such that $\nu\ll\tau,\gamma$. For all sufficiently large $i$, we have $1/n_i\ll\nu$, and by the choice of $\gamma$ and since $1-2\theta+\gamma>\gamma$ and $r_i\le(1/2-\eta)n_i$, the hypotheses~\eqref{eqn:interior_hyp} with $c=1/2$ hold for $G_i$ and $(S_i,T_i)$. For these $i$, Lemma~\ref{lem:interior} shows that every $r_i$-factor of $G_i$ is a robust $(\nu,\tau)$-expander. Each such factor has the required decomposition by Lemma~\ref{lem:odd_reduction}, as the bounds on $|S_i|$ in~\eqref{eqn:interior_hyp} give $r_i\ge(1/4+\gamma)n_i$.

\begin{case}
    The saturated case holds.
\end{case}
Choose $\zeta$ with $0<\zeta\le\eta$ and $\theta>1/4+\zeta$, and let $\sigma$ be sufficiently small depending on $\zeta$. Since $(a,b)=(1-2\theta,2\theta)$ by~\ref{R2}, $\theta>1/4+\zeta$ and $r_i\le(1/2-\eta)n_i\le(1/2-\zeta)n_i$, the hypotheses~\eqref{eqn:saturated_hyp} hold for $G_i$ and $(S_i,T_i)$ when $i$ is large. Thus Lemma~\ref{lem:saturated} shows that these $G_i$ satisfy the conclusion of Theorem~\ref{thm:packing_ham}.

\begin{case}
The balanced case holds.
\end{case}

Then $|S_i|,|T_i|=n_i/2+o(n_i)$. Choose $\sigma$ sufficiently small depending on $\eta$. Then, for all sufficiently large $i$, Lemma~\ref{lem:balanced}, applied to $G_i$ and $(S_i,T_i)$, shows that $G_i$ satisfies the conclusion of Theorem~\ref{thm:packing_ham}.

In each case, $G_i$ satisfies the conclusion of Theorem~\ref{thm:packing_ham} for all sufficiently large $i$, which contradicts the choice of $G_i$.
\end{proof}

\section{Finding an (\texorpdfstring{$r-1$}{r-1})-edge-connected \texorpdfstring{$r$}{r}-factor}\label{sec:edge_connected_factor}

In this section and Section~\ref{sec:framework}, we treat the range ${\rm reg}(G)\ge(1/2-\eta)n$ for a small constant $\eta>0$. In this range, we decompose the edges of an $r$-factor of $G$ directly into $\lfloor r/2\rfloor$ Hamilton cycles and, if $r$ is odd, one perfect matching, using Lemma~\ref{lem:nearhalf-regular-decomposition}. For this, the $r$-factor has to be $(r-1)$-edge-connected. In this section, we find such an $r$-factor by proving the following theorem.

\begin{theorem}\label{thm:selection}
There exists $\eta>0$ such that the following holds for every sufficiently large $n$. Let $G$ be a graph on $n$ vertices with $\delta(G)\ge n/2$, and let $r:={\rm reg}(G)$. If $r\ge(1/2-\eta)n$, then $G$ has an $(r-1)$-edge-connected $r$-factor.
\end{theorem}

Throughout this section, $G$ is a graph on $n$ vertices with $\delta(G)\ge n/2$.

We reduce Theorem~\ref{thm:selection} to two lemmas. Let $F$ be an $r$-factor of $G$. 

We say that a cut $\{A,B\}$ is~\emph{deficient in $F$} if $c_F(A)\le r-2$. Thus $F$ is $(r-1)$-edge-connected if and only if it has no deficient cut. Recall that $c_F(X)\ge r$ if $1\le|X|\le r$ by~\eqref{eqn:cut_identity}. Hence, if a cut $X$ satisfies $c_F(X)\le r-1$, then both $X$ and $V(G)\setminus X$ have at least $r+1$ vertices.

A switch at a cut replaces two or three edges of $F$ by the same number of free edges, and the removed and the added edges alternate along a cycle of length four or six (Figure~\ref{fig:switches}).

\begin{definition}[Switches]\label{def:switches}
Let $F$ be an $r$-factor of $G$, and let $\{A,B\}$ be a cut.
\begin{itemize}
    \item A \emph{four-switch} at $\{A,B\}$ consists of distinct vertices $a_0,a_1\in A$ and $b_0,b_1\in B$ such that $a_0a_1,b_0b_1\in E(F)$ and $a_0b_0,a_1b_1$ are free edges. Applying it to $F$ means replacing the edges $a_0a_1,b_0b_1$ of $F$ by $a_0b_0,a_1b_1$.
    \item A~\emph{six-switch} at $\{A,B\}$ consists of distinct vertices $a_0,a_1\in A$ and $b_0,b_1,b_2,b_3\in B$ such that $a_0a_1,b_0b_2,b_1b_3\in E(F)$, $a_0b_0,a_1b_1,b_2b_3$ are free edges, and $b_0b_1\notin E(F)$. Applying it to $F$ means replacing the edges $a_0a_1,b_0b_2,b_1b_3$ of $F$ by $a_0b_0,a_1b_1,b_2b_3$.
\end{itemize}
We also allow the roles of $A$ and $B$ to be exchanged. A~\emph{switch} is a four-switch or a six-switch.
\end{definition}

Note that if $b_0b_1\in E(F)$ and the other conditions hold, then $a_0,a_1,b_0,b_1$ form a four-switch. We need the condition $b_0b_1\notin E(F)$ in the proof of Lemma~\ref{lem:safety}.

The graph $F'$ obtained by a switch at $\{A,B\}$ is again an $r$-factor of $G$, as each vertex of the switch lies on one removed and one added edge. Moreover, $c_{F'}(A)=c_F(A)+2$, as the removed edges lie inside the parts and exactly two of the added edges cross the cut. However, a switch at a deficient cut might create a new deficient cut or decrease the number of edges of $F$ across another deficient cut, and a deficient cut might have no switch. The next two lemmas show that none of this happens in the range of Theorem~\ref{thm:selection}.

\begin{lemma}\label{lem:safety}
Let $r$ be a positive integer with $n\le 3r+1$, and let $F'$ be obtained from an $r$-factor $F$ of $G$ by a switch at a deficient cut of $F$. Then $c_{F'}(C)\ge\min\{c_F(C),r-1\}$ for every cut $C$.
\end{lemma}

The following lemma is the main part of this section.

\begin{lemma}\label{lem:switch_exists}
Let $0<1/n\ll\eta\ll 1$, and let $G$ be a graph on $n$ vertices with $\delta(G)\ge n/2$ such that $r:={\rm reg}(G)$ satisfies $r\ge(1/2-\eta)n$. Then every deficient cut of every $r$-factor of $G$ admits a switch.
\end{lemma}

\lateproof{Theorem~\ref{thm:selection}}
Choose $0<\eta\le 1/6$ such that Lemma~\ref{lem:switch_exists} applies with this $\eta$ for every sufficiently large $n$. Let $n$ be sufficiently large, and let $G$ be a graph on $n$ vertices with $\delta(G)\ge n/2$ such that $r:={\rm reg}(G)$ satisfies $r\ge(1/2-\eta)n$. Then $r\ge n/3$ as $\eta\le 1/6$, and so $n\le 3r$.

We choose an $r$-factor $F$ of $G$ minimizing
\[
    \Psi(F):=\sum_{X}\max\{0,\, r-1-c_F(X)\},
\]
where the sum is taken over all cuts $\{X,V(G)\setminus X\}$, each counted once, and suppose to the contrary that $F$ has a deficient cut $\{A,B\}$. By Lemma~\ref{lem:switch_exists}, there is a switch at $\{A,B\}$. Let $F'$ be obtained from $F$ by this switch. Then $c_{F'}(C)\ge\min\{c_F(C),r-1\}$ for every cut $C$ by Lemma~\ref{lem:safety}, so no term of $\Psi$ increases. Moreover, the term of $\{A,B\}$ decreases, as $c_{F'}(A)=c_F(A)+2$ and $c_F(A)\le r-2$. Hence $\Psi(F')<\Psi(F)$, which contradicts the choice of $F$. This completes the proof.
\endproof

We prove Lemma~\ref{lem:safety} in Section~\ref{subsec:safety}. In Sections~\ref{subsec:altpaths}--\ref{subsec:unbalanced_cuts}, we prove Lemma~\ref{lem:switch_exists} when $\rho := n/2 - r$ is bounded by a constant. In Section~\ref{subsec:every_deficit}, we complete the proof by a limit argument based on an $r$-Tutte pair of $G$. We use the maximality of $r$ only at the end of Section~\ref{subsec:unbalanced_cuts} and, through the Tutte pair, in Section~\ref{subsec:every_deficit}.

\subsection{The effect of a switch on other cuts: proof of Lemma~\ref{lem:safety}}\label{subsec:safety}

We show that a cut violating Lemma~\ref{lem:safety} cannot cross the switched cut, since two of the four intersections of their parts would then have more than $r$ vertices each and together form a part of one of the cuts. We then rule out the two ways in which the cuts can be nested. One of them needs the condition $b_0b_1\notin E(F)$ in the definition of a six-switch.

\begin{proof}
Let $\{A,B\}$ be a deficient cut in $F$, and let $F'$ be obtained from $F$ by a switch at $\{A,B\}$. By symmetry, we may assume that $a_0,a_1\in A$, using the notation of Definition~\ref{def:switches}. For every $X\subseteq V(G)$, the identity in~\eqref{eqn:cut_identity} gives $c_{F'}(X)-c_F(X)=2(e_F(X)-e_{F'}(X))$, an even number. Since at most three edges are removed, we have $c_{F'}(X)\ge c_F(X)-3$, and hence
\begin{align}\label{eqn:sel_change}
    c_{F'}(X)\ge c_F(X)-2.
\end{align}

Suppose to the contrary that $c_{F'}(C)<\min\{c_F(C),r-1\}$ for some cut $C$. Then $c_{F'}(C)\le r-2$, so both $C$ and $V(G)\setminus C$ have at least $r+1$ vertices by~\eqref{eqn:cut_identity} applied to $F'$. We also have $c_F(C)\le c_{F'}(C)+2\le r$ by~\eqref{eqn:sel_change}. Since $c_F(A)\le r-2$, we obtain
\begin{align}\label{eqn:sel_two_cuts}
    c_F(A)+c_F(C)\le 2r-2.
\end{align}
Moreover, each of $A$, $B$, $C$ and $V(G)\setminus C$ has at most $n-(r+1)\le 2r$ vertices, since its complement has at least $r+1$ vertices and $n\le 3r+1$.

We first show that one of the following four sets is empty. Let $X_1:=A\cap C$, $X_2:=A\setminus C$, $X_3:=C\setminus A$ and $X_4:=V(G)\setminus(A\cup C)$, as shown below.
\[
\begin{array}{c|cc}
 & C & V(G)\setminus C\\ \hline
A & X_1 & X_2\\
B & X_3 & X_4
\end{array}
\]
Counting the contributions of the edges of $F$ to the two cuts gives
\begin{align*}
c_F(A)+c_F(C)=c_F(X_1)+c_F(X_4)+2e_F(X_2,X_3)=c_F(X_2)+c_F(X_3)+2e_F(X_1,X_4).
\end{align*}
Here the edges of $F$ between $X_2$ and $X_3$, and those between $X_1$ and $X_4$, cross both cuts and are counted twice.
Together with~\eqref{eqn:sel_two_cuts}, we obtain $c_F(X_1)+c_F(X_4)\le 2r-2$ and $c_F(X_2)+c_F(X_3)\le 2r-2$. Suppose that all four sets $X_1,\dots,X_4$ are nonempty. Then $c_F(X_i)\le r-1$ for some $i\in\{1,4\}$ and $c_F(X_j)\le r-1$ for some $j\in\{2,3\}$, and so each of $X_i$ and $X_j$ has at least $r+1$ vertices by~\eqref{eqn:cut_identity}. However, the union of these two sets is one of $A=X_1\cup X_2$, $C=X_1\cup X_3$, $V(G)\setminus C=X_2\cup X_4$ and $B=X_3\cup X_4$, which has at most $2r$ vertices, a contradiction. Thus one of $X_1,\dots,X_4$ is empty. We may assume that $C\subseteq A$ or $A\subseteq C$, by replacing $C$ with $V(G)\setminus C$ if necessary.

Suppose first that $C\subseteq A$. Among the vertices of the switch, only $a_0$ and $a_1$ may lie in $C$, so $a_0a_1$ is the only removed edge which may cross $C$. Hence $c_{F'}(C)\ge c_F(C)-1$, and so $c_{F'}(C)\ge c_F(C)$, as the difference is even.

Suppose now that $A\subseteq C$ and $c_{F'}(C)<c_F(C)$, and let $W:=C\setminus A\subseteq B$. The removed edge $a_0a_1$ lies inside $C$, so at most two removed edges cross $C$. As $c_F(C)-c_{F'}(C)$ is positive and even, exactly two removed edges cross $C$ and no added edge does. Hence the switch is a six-switch, and $b_0b_2$ and $b_1b_3$ cross $C$. Since $a_0b_0$ and $a_1b_1$ do not cross $C$, we have $b_0,b_1\in W$.

We show that this is impossible. As $b_0,b_1\in W$, we have $|W|\ge2$. Moreover, as $|A|,|V(G)\setminus C|\ge r+1$ and $n\le3r+1$,
\[
    |W|\le n-|A|-|V(G)\setminus C|\le n-2(r+1)\le r-1.
\] Since $W=B\cap C$, every edge of $F$ leaving $W$ crosses $\{A,B\}$ or $\{C,V(G)\setminus C\}$, which implies $c_F(W)\le c_F(A)+c_F(C)\le 2r-2$ by~\eqref{eqn:sel_two_cuts}. On the other hand, since $b_0,b_1\in W$ and $b_0b_1\notin E(F)$, we have $e_F(W)\le |W|(|W|-1)/2-1$, and so
\begin{align*}
    c_F(W)=r|W|-2e_F(W)\ge |W|(r-|W|+1)+2\ge 2r,
\end{align*}
where the last inequality holds since the middle expression is concave in $|W|$ and equals $2r$ at $|W|=2$ and at $|W|=r-1$. This contradiction shows that $c_{F'}(C)\ge c_F(C)$ in this case as well, and hence in every case, contrary to our assumption.
\end{proof}

\subsection{Alternating paths}\label{subsec:altpaths}

We first prove Lemma~\ref{lem:switch_exists} when $n/2-r$ is bounded by a constant, in the following form.

\begin{lemma}\label{lem:bounded_deficit}
Let $0<1/n \ll 1/\rho\le1$.
Let $G$ be an $n$-vertex graph with $\delta(G)\ge n/2$, and let $r:={\rm reg}(G)=n/2-\rho$.
Then every deficient cut of every $r$-factor of $G$ admits a switch.
\end{lemma}

The idea is as follows. Let $\{A,B\}$ be a deficient cut of an $r$-factor $F$ with $|A|\le|B|$, and suppose that it has no switch. We build alternating paths (Definition~\ref{def:altpath}) through the vertices of $A$ that send no edge of $F$ across the cut. Lemma~\ref{lem:capacity} gives a counting inequality for every alternating path. If $|A|=|B|$, these inequalities bound $r$ in terms of $\rho$, contrary to $1/n\ll1/\rho$ (Section~\ref{subsec:balanced_cuts}). If $|A|<|B|$, they imply that $G$ has a regular spanning subgraph of degree larger than $r={\rm reg}(G)$ (Section~\ref{subsec:unbalanced_cuts}).

\begin{definition}[Notation for a deficient cut]\label{def:configuration}
Let $G$ be an $n$-vertex graph with $\delta(G)\ge n/2$, let $F$ be an $r$-factor of $G$, and let $\{A,B\}$ be a deficient cut of $F$ with $|A|\le|B|$.
Let $\rho:=n/2-r$. We write $|A|=r+x$, $|B|=r+y$ and $c:=c_F(A)$. Thus $x\le y$ and $x+y=n-2r=2\rho$. For a vertex $v$, let $p(v) := d_{F[A,B]}(v)$, the number of edges of $F$ crossing the cut $\{A,B\}$ that are incident with $v$.
Let
\[
    A^0:=\{a\in A:p(a)=0\},\quad B^0:=\{b\in B:p(b)=0\},\quad f:=\lfloor\rho\rfloor\quad\text{and}\quad d:=\lceil\rho\rceil-x+1,
\]
so that $f+\lceil\rho\rceil=2\rho$. Here $d$ is chosen so that each vertex of $A$ has at least $d$ neighbors in $B$ in the graph $G$ (Lemma~\ref{lem:config_basic}~\ref{basic:free}).
\end{definition}

If $n$ is even, then $f=\lceil\rho\rceil=\rho$. If $n$ is odd, then $\rho$ is a half-integer and $\lceil\rho\rceil=f+1$. Note that $\sum_{a\in A}p(a)=\sum_{b\in B}p(b)=c$. As the cut is deficient, both parts have at least $r+1$ vertices, and so $x,y\ge1$ and $\rho=(x+y)/2\ge1$. Since $x+y=2\rho=f+\lceil\rho\rceil$ and $d=\lceil\rho\rceil-x+1$, we have
\begin{equation}\label{eqn:config_d}
    y=f+d-1,\qquad x=y=\rho=f \text{ and } d=1 \text{ if } |A|=|B|,\qquad d\ge2 \text{ if } |A|<|B|.
\end{equation}
Indeed, if $|A|<|B|$, then $x<\rho\le\lceil\rho\rceil$, and so $d\ge2$.

\begin{lemma}\label{lem:config_basic}
In the setting of Definition~\ref{def:configuration}, let $X\in\{A,B\}$, and let $X^0$ be $A^0$ or $B^0$, respectively. Then the following hold.
\begin{enumerate}[label=\textup{(K\arabic*)}]
    \item\label{basic:zero} Every $v\in X$ satisfies $d_F(v,X^0)\ge r-c\ge2$. In particular, $A^0$ and $B^0$ are nonempty.
    \item\label{basic:free} Every vertex has at least $\lceil\rho\rceil$ free neighbors, and every $a\in A$ satisfies $d_G(a,B)\ge d$. In particular, every vertex of $A^0$ has at least $d$ free neighbors in $B$.
    \item\label{basic:nonnbr} Every $v\in X$ is non-adjacent in $F$ to exactly $|X|-r-1+p(v)$ vertices of $X\setminus\{v\}$.
\end{enumerate}
\end{lemma}
\begin{proof}
Let $v\in X$. Then $v$ has exactly $r-p(v)$ neighbors in $F$ inside $X$, and so it is non-adjacent in $F$ to $|X|-1-(r-p(v))$ vertices of $X\setminus\{v\}$, which gives~\ref{basic:nonnbr}. As $\sum_{u\in X}p(u)=c$, at most $c-p(v)$ of the neighbors of $v$ in $F$ inside $X$ have positive $p$, so $d_F(v,X^0)\ge(r-p(v))-(c-p(v))=r-c\ge2$, which gives~\ref{basic:zero}.
For~\ref{basic:free}, every vertex $v$ satisfies $d_G(v)\ge\lceil n/2\rceil=r+\lceil\rho\rceil$, and so $d_{G-F}(v)\ge\lceil\rho\rceil$. Every $a\in A$ has at most $|A|-1=r+x-1$ neighbors in $A$, and so $d_G(a,B)\ge d$. These edges are free if $a\in A^0$.
\end{proof}

\begin{definition}[Alternating paths]\label{def:altpath}
In the setting of Definition~\ref{def:configuration}, 
an~\emph{alternating path} is a path $b_0a_0a_1b_1$ with $a_0,a_1\in A$ and $b_0,b_1\in B$ such that $a_0a_1\in E(F)$, $a_0b_0,a_1b_1$ are free edges, and at least one of $a_0,a_1$ lies in $A^0$. We also say that $a_0,a_1,b_0,b_1$ form an alternating path. An~\emph{alternating path for $(B,A)$} is defined in the same way with the roles of $A$ and $B$ exchanged, with $B^0$ in place of $A^0$.
\end{definition}

An alternating path has all edges of a four-switch (Figure~\ref{fig:switches}(a)) except possibly $b_0b_1$. The following lemma is the main counting step of this section. Roughly speaking, it shows that without switches the two ends of every alternating path are incident with many edges of $F$ crossing the cut, unless the cut already has almost $r$ edges of $F$.

\begin{lemma}\label{lem:capacity}
In the setting of Definition~\ref{def:configuration}, suppose that the cut has no switch. Let $a_0,a_1,b_0,b_1$ form an alternating path, and let
\begin{gather*}
    N_0:=N_F(b_0)\cap B,\quad N_1:=N_F(b_1)\cap B,\quad W:=N_0\cap N_1,\\
    Z:=B\setminus(N_0\cup N_1),\quad z:=|Z|,\quad P:=p(b_0)+p(b_1).
\end{gather*}
Then the following hold.
\begin{enumerate}[label=\textup{(Q\arabic*)}]
    \item\label{cap:basic} $b_0b_1\notin E(F)$, $b_0,b_1\in Z$, $|W|=r-y-P+z$, and $z\le y+\min\{p(b_0),p(b_1)\}$.
    \item\label{cap:W} Every $w\in W$ has at least $d$ free neighbors in $B$, and all of them lie in $Z\setminus\{b_0,b_1\}$.
    \item\label{cap:count} Every $v\in Z\setminus\{b_0,b_1\}$ has at most $y-3+p(v)$ free neighbors in $W$, and $b_0,b_1$ have no free neighbors in $W$. Together with~\ref{cap:W}, this yields
    \begin{align}\label{eqn:sel_capacity}
        d|W|\le e_{G-F}(W,Z)\le (z-2)(y-3)+c-P-\sum_{v\in N_0\cup N_1}p(v).
    \end{align}

\end{enumerate}
\end{lemma}

\begin{figure}[tbp]
\centering
\begin{tikzpicture}[x=0.85cm,y=0.85cm,font=\small]
\tikzset{
  fg/F/.style={draw=darkblue,line width=.9pt},
  fg/free/.style={draw=cerisepink,dashed,line width=.9pt},
  fg/other/.style={draw=black!50,densely dotted,line width=.8pt},
  fg/set/.style={draw=black!55,fill=darkblue,fill opacity=.07}
}
  \draw[fhfig/shore] (0,0) rectangle (2.4,4);
  \draw[fhfig/shore] (3.2,0) rectangle (11.4,4);
  \node at (1.2,4.3) {$A$};
  \node at (7.3,4.3) {$B$};

  \draw[fg/set] (7.0,2.55) ellipse (1.9cm and 1.0cm);
  \draw[fg/set] (7.0,1.45) ellipse (1.9cm and 1.0cm);
  \node at (8.4,2.9) {$N_0$};
  \node at (8.4,1.1) {$N_1$};
  \node at (5.75,2.0) {$W$};
  \node at (10.9,3.55) {$Z$};

  \coordinate (a0) at (1.4,3.0);
  \coordinate (a1) at (1.4,1.0);
  \coordinate (b0) at (4.1,3.3);
  \coordinate (b1) at (4.1,0.7);
  \coordinate (x1) at (6.1,2.75);
  \coordinate (x2) at (7.6,3.1);
  \coordinate (y1) at (6.1,1.25);
  \coordinate (y2) at (7.6,0.9);
  \coordinate (w)  at (7.2,2.0);
  \coordinate (z1) at (10.2,2.65);
  \coordinate (z2) at (10.2,1.35);
  \coordinate (z3) at (10.6,0.5);

  \draw[fg/F] (a0)--(a1);
  \draw[fg/free] (a0)--(b0);
  \draw[fg/free] (a1)--(b1);
  \foreach \v in {x1,x2,w} { \draw[fg/F] (b0)--(\v); }
  \foreach \v in {y1,y2,w} { \draw[fg/F] (b1)--(\v); }
  \draw[fg/free] (w)--(z1);
  \draw[fg/free] (w)--(z2);
  \draw[fg/other] (w)--(x2);

  \foreach \p in {a0,a1,b0,b1,x1,x2,y1,y2,w,z1,z2,z3} {
    \node[fhfig/vertex] at (\p) {};
  }
  \node[anchor=east] at (a0) {$a_0$};
  \node[anchor=east] at (a1) {$a_1$};
  \node[anchor=south east] at (b0) {$b_0$};
  \node[anchor=north east] at (b1) {$b_1$};
  \node[anchor=north,yshift=-1pt] at (w) {$w$};
  \node[anchor=south west,inner sep=1.5pt] at (x2) {$v$};
\end{tikzpicture}
\caption{An alternating path formed by $a_0,a_1,b_0,b_1$ and the sets of Lemma~\ref{lem:capacity}. The unshaded part of $B$ is $Z$. If the dotted pair $wv$ were free, then $b_0v$ and $b_1w$ would play the roles of $b_0b_2$ and $b_1b_3$ in a six-switch (Figure~\ref{fig:switches}(b)).}
\label{fig:altpath}
\end{figure}
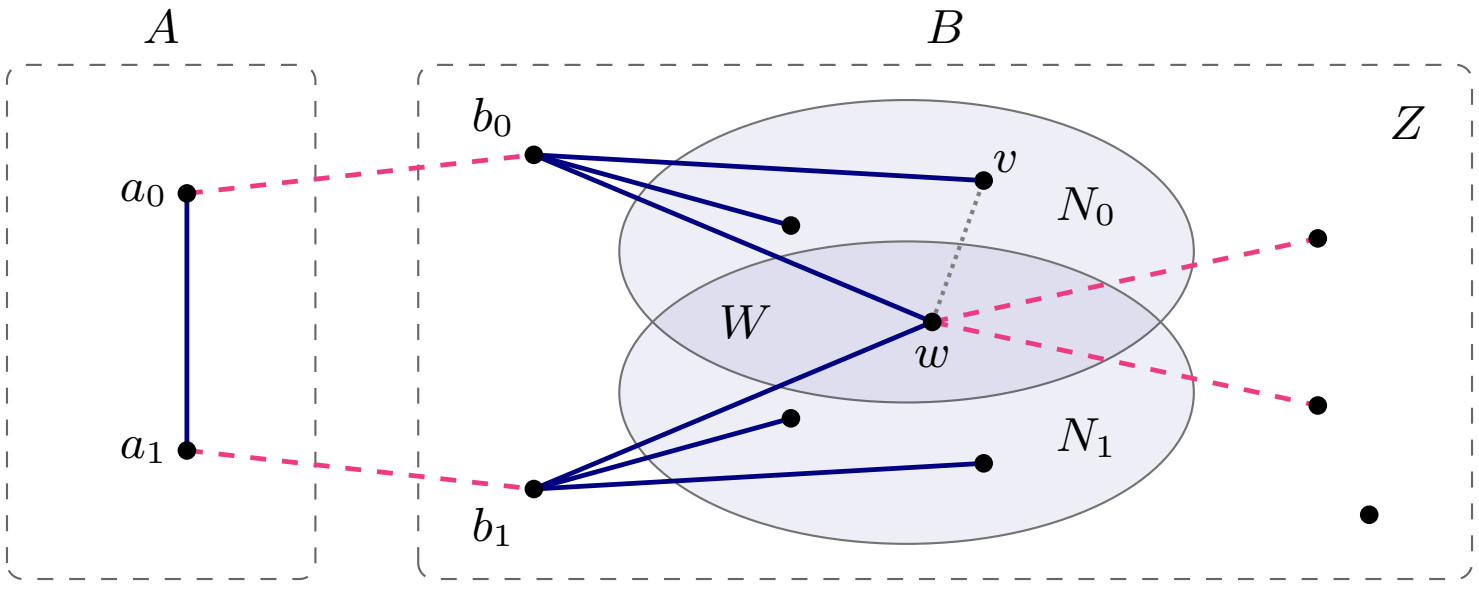
\begin{proof}
First, $b_0b_1\notin E(F)$, as otherwise $a_0,a_1,b_0,b_1$ form a four-switch. Hence $b_0\notin N_1$ and $b_1\notin N_0$, and so $b_0,b_1\in Z$. We have $|N_0|=r-p(b_0)$, $|N_1|=r-p(b_1)$ and $|N_0\cup N_1|=|B|-z=r+y-z$, which yields $|W|=|N_0|+|N_1|-|N_0\cup N_1|=r-y-P+z$. Moreover, $z\le |B|-|N_0|=y+p(b_0)$, and similarly $z\le y+p(b_1)$. This proves~\ref{cap:basic}. 

For~\ref{cap:W}, we first show that every $w\in W$ has at least $d$ free neighbors in $B$. By Definition~\ref{def:altpath} and by symmetry in $0$ and $1$, we may assume that $a_0\in A^0$. Fix $w\in W$. For any $u\in N_{G-F}(w)\cap A$, we have $u \notin N_F(a_0)$, since otherwise removing $a_0u,b_0w$ and adding $a_0b_0,uw$ is a four-switch. Similarly, $u\notin N_F(a_1)$, and in particular $u\ne a_0$ as $a_0\in N_F(a_1)$. Thus every free neighbor of $w$ in $A$ lies in $A\setminus\{a_0\}$ and is not adjacent to $a_0$ in $F$. By Lemma~\ref{lem:config_basic}~\ref{basic:nonnbr}, there are exactly $x-1+p(a_0)=x-1$ such vertices.
Hence $d_{G-F}(w,A)\le x-1$, and therefore $d_{G-F}(w,B)\ge \lceil\rho\rceil-(x-1)=d\ge1$ by Lemma~\ref{lem:config_basic}~\ref{basic:free} and~\eqref{eqn:config_d}.

Next, we show that every free neighbor $v\in B$ of $w$ lies in $Z\setminus\{b_0,b_1\}$. If $v\in N_0$, then removing $a_0a_1,b_0v,b_1w$ and adding $a_0b_0,a_1b_1,vw$ is a six-switch with $v,w$ in the roles of $b_2,b_3$ (Figure~\ref{fig:altpath}), since all six vertices are distinct and $b_0b_1\notin E(F)$. Similarly, $v\notin N_1$. Thus $v\in Z$, and $v\notin\{b_0,b_1\}$ since $w\in N_F(b_0)\cap N_F(b_1)$. This proves~\ref{cap:W}.

For~\ref{cap:count}, we count the free edges between $W$ and $Z$ from both sides. By~\ref{cap:W}, each vertex in $W$ has at least $d$ free neighbors in $Z\setminus \{b_0,b_1\}$, and so $d|W|\le e_{G-F}(W,Z)$. Now let $v\in Z\setminus\{b_0,b_1\}$. By Lemma~\ref{lem:config_basic}~\ref{basic:nonnbr}, there are exactly $y-1+p(v)$ vertices of $B\setminus\{v\}$ which are not adjacent to $v$ in $F$, and two of them are $b_0,b_1\notin W$, since $v\in Z$. Thus $v$ has at most $y-3+p(v)$ free neighbors in $W$. Moreover, $b_0$ and $b_1$ have no free neighbors in $W=N_0\cap N_1$. Since $B$ is the disjoint union of $N_0\cup N_1$ and $Z$, and $\sum_{v\in B}p(v)=c$, we obtain
\begin{align*}
    e_{G-F}(W,Z)\le\sum_{v\in Z\setminus\{b_0,b_1\}}\big(y-3+p(v)\big)=(z-2)(y-3)+c-P-\sum_{v\in N_0\cup N_1}p(v),
\end{align*}
which proves~\ref{cap:count}.
\end{proof}

\subsection{The case \texorpdfstring{$|A|=|B|$}{|A|=|B|}}\label{subsec:balanced_cuts}
 
In this subsection, we show that a deficient cut with $|A|=|B|$ admits a switch if $r$ is large in terms of $\rho = n/2 - r$. If the cut has no switch, then we find an alternating path $b_0a_0a_1b_1$ with $a_0,a_1\in A^0$ or an alternating path $a_0b_0b_1a_1$ for $(B,A)$ with $b_0,b_1\in B^0$ (Claim~\ref{cl:all_zero}). We use it to bound $r-c_F(A)$ and the numbers of vertices of $A\setminus A^0$ and of $B\setminus B^0$ in terms of $\rho$. Every edge of $F$ crossing the cut joins a vertex of $A\setminus A^0$ and a vertex of $B\setminus B^0$, so this also bounds $c_F(A)$, and hence $r$, in terms of $\rho$.

\lateproof{Lemma~\ref{lem:bounded_deficit} for cuts with $|A|=|B|$}
Let $\{A,B\}$ be a deficient cut of an $r$-factor $F$ of $G$ with $|A|=|B|$, and suppose to the contrary that the cut has no switch. By~\eqref{eqn:config_d}, $\rho$ is an integer, $x=y=f=\rho$ and $d=1$.

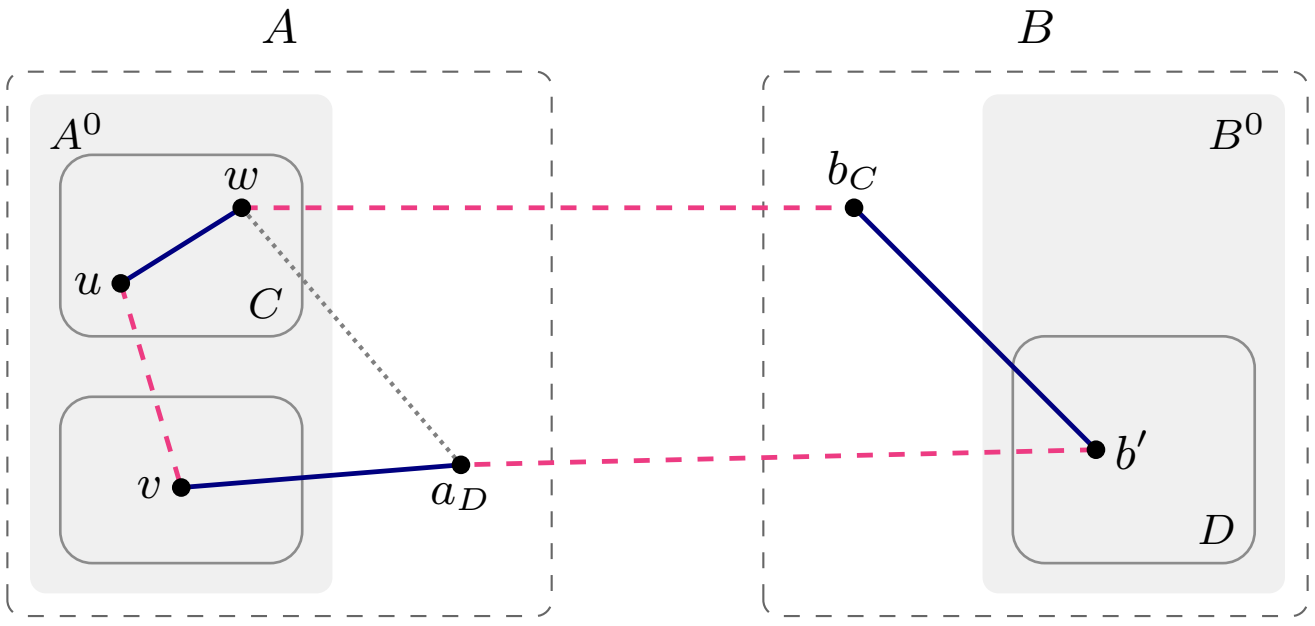
\begin{figure}[tbp]
\centering
\begin{tikzpicture}[x=1cm,y=1cm,font=\small]
\tikzset{
  bs/F/.style={draw=darkblue,line width=.9pt},
  bs/free/.style={draw=cerisepink,dashed,line width=.9pt},
  bs/non/.style={draw=black!50,densely dotted,line width=.8pt},
  bs/zero/.style={fill=black!6,draw=none,rounded corners=3pt},
  bs/comp/.style={draw=black!45,line width=.5pt,rounded corners=6pt}
}
  \draw[fhfig/shore] (0,0) rectangle (3.6,3.6);
  \draw[fhfig/shore] (5.0,0) rectangle (8.6,3.6);
  \node at (1.8,3.9) {$A$};
  \node at (6.8,3.9) {$B$};
  \fill[bs/zero] (0.15,0.15) rectangle (2.15,3.45);
  \fill[bs/zero] (6.45,0.15) rectangle (8.45,3.45);
  \node[font=\footnotesize,anchor=north west] at (0.15,3.45) {$A^0$};
  \node[font=\footnotesize,anchor=north east] at (8.45,3.45) {$B^0$};
  \draw[bs/comp] (0.35,1.85) rectangle (1.95,3.05);
  \node[font=\footnotesize,anchor=south east] at (1.95,1.85) {$C$};
  \draw[bs/comp] (0.35,0.35) rectangle (1.95,1.45);
  \draw[bs/comp] (6.65,0.35) rectangle (8.25,1.85);
  \node[font=\footnotesize,anchor=south east] at (8.25,0.35) {$D$};
  \coordinate (w) at (1.55,2.7);
  \coordinate (u) at (0.75,2.2);
  \coordinate (v) at (1.15,0.85);
  \coordinate (aD) at (3.0,1.0);
  \coordinate (bC) at (5.6,2.7);
  \coordinate (bp) at (7.2,1.1);
  \draw[bs/non] (w)--(aD);
  \draw[bs/F] (w)--(u);
  \draw[bs/F] (bC)--(bp);
  \draw[bs/F] (aD)--(v);
  \draw[bs/free] (w)--(bC);
  \draw[bs/free] (bp)--(aD);
  \draw[bs/free] (u)--(v);
  \foreach \p in {w,u,v,aD,bC,bp} {\node[fhfig/vertex] at (\p) {};}
  \node[anchor=south] at (w) {$w$};
  \node[anchor=east] at (u) {$u$};
  \node[anchor=east] at (v) {$v$};
  \node[anchor=north] at (aD) {$a_D$};
  \node[anchor=south] at (bC) {$b_C$};
  \node[anchor=west] at (bp) {$b'$};
\end{tikzpicture}
\caption{The six-switch in the proof of Claim~\ref{cl:all_zero}. It removes the edges $wu$, $b_Cb'$ and $a_Dv$ of $F$ (solid) and adds the free edges $wb_C$, $b'a_D$ and $uv$ (dashed). The dotted pair $wa_D$ is not an edge of $F$.}
\label{fig:balanced-switch}
\end{figure}

\begin{claim}\label{cl:all_zero}
There exists an alternating path $b_0a_0a_1b_1$ with $a_0,a_1\in A^0$ or an alternating path $a_0b_0b_1a_1$ for $(B,A)$ with $b_0,b_1\in B^0$.
\end{claim}
\claimproof
Suppose not. We first show that all vertices of a component of $F[A^0]$ have exactly one free neighbor in $B$, the same vertex of $B\setminus B^0$, and similarly for $F[B^0]$. Then we find a switch. As $|A|=|B|$, both parts have exactly $n/2$ vertices, and so every vertex has a neighbor in the other part in the graph $G$. In particular, every vertex of $A^0\cup B^0$ has a free neighbor in the other part.

Let $aa'$ be an edge of $F[A^0]$. If $u$ and $v$ are distinct free neighbors in $B$ of $a$ and $a'$, respectively, then $a,a',u,v$ form an alternating path with $a,a'\in A^0$. Since $a$ and $a'$ have free neighbors in $B$ and there is no such alternating path, they have exactly one free neighbor in $B$, and it is the same vertex. Every vertex of $A^0$ lies on an edge of $F[A^0]$ by Lemma~\ref{lem:config_basic}~\ref{basic:zero}. Thus, for each component $C$ of $F[A^0]$, all vertices of $C$ have the same unique free neighbor in $B$, which we denote by $b_C$. Similarly, for each component $D$ of $F[B^0]$, all vertices of $D$ have the same unique free neighbor in $A$, which we denote by $a_D$.

Each component of $F[A^0]$ or of $F[B^0]$ has minimum degree at least two by Lemma~\ref{lem:config_basic}~\ref{basic:zero}, and so it has at least three vertices. For each component $C$ of $F[A^0]$, the vertex $b_C$ has at least $|C|\ge 3$ free neighbors in $A$, while every vertex of $B^0$ has only one. Hence $p(b_C)>0$, and similarly $p(a_D)>0$ for every component $D$ of $F[B^0]$.

Two vertices of $A^0$ in distinct components of $F[A^0]$ are joined by a free edge. Indeed, let $a\in A^0$. Then $a$ is non-adjacent in $F$ to exactly $\rho-1$ vertices of $A\setminus\{a\}$ by Lemma~\ref{lem:config_basic}~\ref{basic:nonnbr}. Moreover, $a$ has at least $\lceil\rho\rceil=\rho$ free neighbors by Lemma~\ref{lem:config_basic}~\ref{basic:free}, and only one of them lies in $B$. Hence all of these $\rho-1$ vertices are free neighbors of $a$, and they include all vertices of $A^0$ outside the component of $F[A^0]$ containing $a$.

Fix a component $C$ of $F[A^0]$ and a vertex $w\in C$. By Lemma~\ref{lem:config_basic}~\ref{basic:zero}, the vertex $b_C$ has a neighbor $b'\in B^0$ in $F$. Let $D$ be the component of $F[B^0]$ containing $b'$, so $b'a_D$ is a free edge. Similarly, the vertex $a_D$ has a neighbor $v\in A^0$ in $F$. The walk $wb_Cb'a_Dv$ starts with a free edge and alternates between free edges and edges of $F$ (Figure~\ref{fig:balanced-switch}). We use this walk to find a switch. The switch is a four-switch if $v\in C$ or $wa_D\in E(F)$, and a six-switch otherwise. If $v\in C$, then $vb_C$ is a free edge, and so removing $a_Dv,b_Cb'$ and adding $vb_C,a_Db'$ is a four-switch. Here the four vertices are distinct since $p(a_D),p(b_C)>0$, $v\in A^0$ and $b'\in B^0$. Thus $v\notin C$.

Moreover, $wa_D\notin E(F)$ (note that $w\ne a_D$ as $p(a_D)>0$), since otherwise removing $wa_D,b_Cb'$ and adding $wb_C,a_Db'$ is a four-switch. Let $u$ be a neighbor of $w$ in $F[A^0]$, so $u\in C$. As $v\in A^0\setminus C$, the vertices $u$ and $v$ lie in distinct components of $F[A^0]$, and so $uv$ is a free edge. Now we remove $b_Cb',wu,a_Dv$ and add $b_Cw,b'a_D,uv$. This is a six-switch with $A$ and $B$ exchanged (Figure~\ref{fig:switches}(b) with $a_0=b_C$, $a_1=b'$, $b_0=w$, $b_1=a_D$, $b_2=u$ and $b_3=v$), since $wa_D\notin E(F)$ and the six vertices are distinct, a contradiction.
\endclaimproof

By Claim~\ref{cl:all_zero} and symmetry, we may assume that there exists an alternating path formed by $a_0,a_1,b_0,b_1$ with $a_0,a_1\in A^0$. Let $m_A:=|A\setminus A^0|$ and $m_B:=|B\setminus B^0|$.

We first bound $r-c$ and $m_B$ in terms of the ends of an alternating path. For any alternating path, let $N_0$, $N_1$, $W$, $Z$, $z$ and $P$ be as in Lemma~\ref{lem:capacity}, and let $P_{01}:=\sum_{v\in N_0\cup N_1}p(v)$. Since $d=1$ and $|W|=r-\rho-P+z$ by~\ref{cap:basic}, inequality~\eqref{eqn:sel_capacity} gives
\begin{align}\label{eqn:sel_balanced}
    P_{01}&\le -(r-\rho-P+z)+(z-2)(\rho-3)+c-P= c-r-\rho+6+(\rho-4)z.
\end{align}
Every vertex of $B\setminus B^0$ lies either in $N_0\cup N_1$, where it contributes at least one to $P_{01}$, or in $Z$. Thus $m_B\le P_{01}+z$. Together with~\eqref{eqn:sel_balanced} and $z\le\rho+\min\{p(b_0),p(b_1)\}$ from Lemma~\ref{lem:capacity}~\ref{cap:basic}, this gives
\begin{align}\label{eqn:sel_balanced_count}
    (r-c)+m_B\le 6-\rho+(\rho-3)z\le 6+\rho z\le 6+\rho\big(\rho+\min\{p(b_0),p(b_1)\}\big)
\end{align}
for every alternating path. Since $|A|=|B|$, interchanging $A$ and $B$ preserves the hypotheses of Definition~\ref{def:configuration} and leaves $x=y=\rho$ and $d=1$ unchanged. Thus~\eqref{eqn:sel_balanced_count} also holds with the roles of $A$ and $B$ exchanged. In particular, if an end of an alternating path lies in $B^0$, then $m_B\le6+\rho^2$, and if an end of an alternating path for $(B,A)$ lies in $A^0$, then $m_A\le6+\rho^2$.

We next show that $m_A\le6+\rho^2$ by finding an alternating path for $(B,A)$ with an end in $A^0$. For $i\in\{0,1\}$, by Lemma~\ref{lem:config_basic}~\ref{basic:zero}, we can choose a neighbor $b_i'\in B^0$ of $b_i$ in $F$. Since $|A|=|B|$, the vertex $b_i'$ has a free neighbor in $A$. If some $b_i'$ has a free neighbor $u\in A$ with $u\ne a_i$, then $a_ib_ib_i'u$ is an alternating path for $(B,A)$ with end $a_i\in A^0$, and so $m_A\le6+\rho^2$.

Thus we may assume that, for each $i\in\{0,1\}$, the vertex $a_i$ is the unique free neighbor of $b_i'$ in $A$. In this case, we bound $m_B$ to show that $B^0$ is large, and then find the alternating path for $(B,A)$ through a vertex of $B^0$ adjacent in $F$ to $b_0'$ and $b_1'$. As $a_0\ne a_1$, we have $b_0'\ne b_1'$, and $a_0,a_1,b_0',b_1'$ form an alternating path whose ends lie in $B^0$, which implies $m_B\le6+\rho^2$. By Lemma~\ref{lem:config_basic}~\ref{basic:nonnbr}, each $b_i'$ is non-adjacent in $F$ to exactly $\rho-1$ vertices of $B\setminus\{b_i'\}$. Since $|B^0|=r+\rho-m_B>2\rho$ as $m_B\le6+\rho^2$ and $1/n\ll1/\rho$, the vertices $b_0'$ and $b_1'$ have a common neighbor $w\in B^0$ in $F$. Since $|A|=|B|$, the vertex $w$ has a free neighbor $u\in A$, and we choose $i\in\{0,1\}$ with $u\ne a_i$. Then $a_ib_i'wu$ is an alternating path for $(B,A)$ with end $a_i\in A^0$, and so $m_A\le6+\rho^2$.

Finally, we apply~\eqref{eqn:sel_balanced_count} to the alternating path formed by $a_0,a_1,b_0,b_1$. Every vertex of $N_F(b_0)\cap A$ lies in $A\setminus A^0$, so $p(b_0)\le m_A\le6+\rho^2$. As $\rho\ge1$, we obtain $r-c\le6+\rho(6+\rho+\rho^2)\le14\rho^3$ and $m_B\le14\rho^3$. Every edge of $F$ crossing the cut joins a vertex of $A\setminus A^0$ and a vertex of $B\setminus B^0$, so $c\le m_Am_B\le7\rho^2\cdot14\rho^3$. Hence
\[
    r=(r-c)+c\le14\rho^3+98\rho^5,
\]
which contradicts $r=n/2-\rho$ and $1/n\ll1/\rho$. This completes the proof.
\endproof

\subsection{The case \texorpdfstring{$|A|<|B|$}{|A|<|B|}}\label{subsec:unbalanced_cuts}
 
We prove Lemma~\ref{lem:bounded_deficit} for cuts with $|A|<|B|$ by contradiction.
Suppose that a deficient cut $\{A,B\}$ with $|A|<|B|$ has no switch.
Then every free edge crossing the cut is incident with one of two vertices $g,h\in B$ (Lemma~\ref{lem:one_pair}). We then show that $n$ is even and that moving $g$ to $A$ gives two sets of $n/2$ vertices, each of which misses at most $f-3$ pairs of vertices in $G$. Lemma~\ref{lem:completion} then gives a regular spanning subgraph of $G$ whose degree is larger than $r$, which contradicts the maximality of $r$.

In the setting of Definition~\ref{def:configuration}, let $\cQ$ be the graph on $B$ whose edges are the pairs $b_0b_1$ of ends of alternating paths $b_0a_0a_1b_1$.

We first state a consequence of Lemma~\ref{lem:capacity} for cuts with $|A|<|B|$. Recall that $f=\lfloor\rho\rfloor$, and let $\mu:=\max\{f-4,0\}$. For $f\le 4$, we have $\mu=0$, and since $c\le r-2$, the following corollary says that the two ends of every edge of $\cQ$ are together incident with almost all edges of $F$ crossing the cut. In this case, $\cQ$ has no triangle, since the three vertices of a triangle would be incident with about $3r/2>c$ such edges. Lemma~\ref{lem:triangle_free} shows that $\cQ$ has no triangle for every $f$. We use this to show that all vertices of $A^0$ have the same two free neighbors in $B$, which gives Lemma~\ref{lem:one_pair}.

\begin{corollary}\label{cor:pair_weight}
In the setting of Definition~\ref{def:configuration}, suppose that $|A|<|B|$ and that the cut has no switch. Then every edge $uv$ of $\cQ$ satisfies
\begin{align}\label{eqn:sel_pair_weight}
    p(u)+p(v)+\mu\min\{p(u),p(v)\}\ge r-8\rho^2.
\end{align}
\end{corollary}
\begin{proof}
As $uv\in E(\cQ)$, we can choose $a_0,a_1\in A$ such that $a_0,a_1,u,v$ form an alternating path. Let $z$ and $P=p(u)+p(v)$ be as in Lemma~\ref{lem:capacity}. Let $m:=\min\{p(u),p(v)\}$. By Lemma~\ref{lem:capacity}~\ref{cap:basic} and~\eqref{eqn:sel_capacity}, we have $d(r-y-P+z)\le (z-2)(y-3)+c-P$. Since $y-3-d=f-4$ by~\eqref{eqn:config_d}, this is equivalent to
\begin{equation}\label{eqn:pw1}
    d(r-y)-(d-1)P\le (f-4)z+c-2(y-3).
\end{equation}
By Lemma~\ref{lem:capacity}~\ref{cap:basic}, we have $0\le z\le y+m$, and so $(f-4)z\le\mu(y+m)$, since $\mu=f-4$ if $f\ge 4$ and $(f-4)z\le 0$ otherwise. Together with $c\le r-2$, we obtain
\begin{align*}
    (d-1)P+\mu m &\ge d(r-y)-(f-4)z - c + 2(y-3) + \mu m\\ 
    &\ge (d-1)r-(d+\mu-2)y-4\ge (d-1)r-8\rho^2,
\end{align*}
where the first inequality follows by~\eqref{eqn:pw1}, and the last inequality follows from $0\le d+\mu-2<2\rho$, $0<y<2\rho$, and $(d+\mu-2)y+4<4\rho^2+4\le8\rho^2$.
Since $|A|<|B|$, we have $d-1\ge 1$ by~\eqref{eqn:config_d}, and so $(d-1)(P+\mu m)\ge (d-1)P+\mu m\ge (d-1)(r-8\rho^2)$, which gives~\eqref{eqn:sel_pair_weight}.
\end{proof}

\begin{lemma}\label{lem:triangle_free}
Let $0 < 1/n \ll 1/\rho \le 1$.
In the setting of Definition~\ref{def:configuration}, suppose that $|A|<|B|$ and that the cut has no switch. Then $\cQ$ has no triangle.
\end{lemma}
\begin{proof}
Note that $d\ge 2$ by~\eqref{eqn:config_d}, and that $y\le 2\rho$ and $\mu\le f\le 2\rho$.

Suppose to the contrary that $\cQ$ contains a triangle with vertex set $\Delta=\{s_1,s_2,s_3\}$, and let $P_\Delta:=p(s_1)+p(s_2)+p(s_3)$ and $\overline{P}:=\sum_{v\in B\setminus \Delta}p(v)=c-P_\Delta$. We first show that $f\ge 5$ and that at most $16\rho^2$ vertices of $B\setminus\Delta$ have a free neighbor in $A$. Then we double count the free edges between the vertices of $B$ with at least two neighbors in $\Delta$ in the graph $F$ and those of $B\setminus\Delta$ with none.

We sum~\eqref{eqn:sel_pair_weight} over the three edges of the triangle. Each vertex of $\Delta$ lies in two of these edges, and each minimum term is at most the average of its two terms, so the three minimum terms add up to at most $P_\Delta$. Thus $(2+\mu)P_\Delta\ge 3r-24\rho^2$. If $\mu=0$, then $2P_\Delta\ge 3r-24\rho^2>2r$ as $1/n\ll 1/\rho$, which contradicts $P_\Delta\le c<r$. Hence $\mu\ge 1$, and so $f=\mu+4\ge 5$.

\needspace{4\baselineskip}
\begin{claim}\label{cl:J0}
At most $16\rho^2$ vertices of $B\setminus\Delta$ have a free neighbor in $A$.
\end{claim}
\claimproof
We first show that every vertex $v\in B\setminus\Delta$ incident with an edge of $\cQ$ satisfies $p(v)\ge r/(16\rho^2)$. Let $uv$ be an edge of $\cQ$ with $v\notin\Delta$, and choose an edge $s_is_j$ of the triangle with $u\notin\{s_i,s_j\}$. Since $\min\{p(s_i),p(s_j)\}\le (p(s_i)+p(s_j))/2$, \eqref{eqn:sel_pair_weight} for the edge $s_is_j$ gives $(2+\mu)(p(s_i)+p(s_j))\ge 2r-16\rho^2$. As $2+\mu\le 4\rho$ and $1/n\ll 1/\rho$, this yields $p(s_i)+p(s_j)\ge r/(4\rho)$. The vertices $u,v,s_i,s_j$ are distinct, so $p(u)+p(v)\le c-p(s_i)-p(s_j)\le r-r/(4\rho)$. By~\eqref{eqn:sel_pair_weight} and $\min\{p(u),p(v)\}\le p(v)$, we obtain
\begin{equation*}
    \mu p(v)\ge r-p(u)-p(v)-8\rho^2\ge \frac{r}{4\rho}-8\rho^2\ge \frac{r}{8\rho},
\end{equation*}
and so $p(v)\ge r/(8\rho\mu)\ge r/(16\rho^2)$, as $1\le\mu\le 2\rho$. Since these values $p(v)$ add up to at most $c<r$, at most $16\rho^2$ vertices of $B\setminus\Delta$ are incident with edges of $\cQ$.

It remains to show that every vertex $b\in B$ with a free neighbor $a\in A$ is incident with an edge of $\cQ$. The vertex $a$ has a neighbor $a'\in A^0$ in $F$ by Lemma~\ref{lem:config_basic}~\ref{basic:zero}, and $a'$ has a free neighbor $b'\ne b$ in $B$, since it has at least $d\ge 2$ free neighbors in $B$ by Lemma~\ref{lem:config_basic}~\ref{basic:free}. As $a'\in A^0$, the vertices $a',a,b',b$ form an alternating path, and so $b'b\in E(\cQ)$.
\endclaimproof

For $i\in\{0,1,2,3\}$, let $k_i$ be the number of vertices $w\in B$ with $|N_F(w)\cap\Delta|=i$. We next show that $k_3$ is at least about $2k_0$. By Lemma~\ref{lem:capacity}~\ref{cap:basic}, no edge of $\cQ$ belongs to $F$. Hence $\Delta$ is an independent set of $F$, and so $k_0\ge 3$. We have
\begin{align*}
    k_0+k_1+k_2+k_3=|B|=r+y\quad\text{and}\quad k_1+2k_2+3k_3=\sum_{i=1}^3\big(r-p(s_i)\big)=3r-P_\Delta=3r-c+\overline{P}.
\end{align*}
Subtracting the second identity from three times the first, we obtain
\begin{align*}
    c=3k_0+2k_1+k_2-3y+\overline{P}.
\end{align*}
Together with $c\le r-2=k_0+k_1+k_2+k_3-y-2$, this gives
\begin{align}\label{eqn:sel_n3}
    k_3\ge 2k_0+k_1+\overline{P}-2y+2.
\end{align}

\begin{claim}\label{cl:exclusion}
Let $w\in B$ with $|N_F(w)\cap\Delta|\ge 2$. Then $N_F(v)\cap\Delta=\varnothing$ for every free neighbor $v\in B$ of $w$.
\end{claim}
\claimproof
Suppose that a free neighbor $v\in B$ of $w$ is adjacent in $F$ to $s_j\in \Delta$. Choose $s_i\in N_F(w)\cap \Delta$ with $s_i\ne s_j$, and, as $s_is_j\in E(\cQ)$, choose $a_0,a_1\in A$ such that $a_0,a_1,s_i,s_j$ form an alternating path. Since $\Delta$ is independent in $F$, we have $v,w\notin\Delta$ and $s_is_j\notin E(F)$. Then removing $a_0a_1,s_iw,s_jv$ and adding $a_0s_i,a_1s_j,wv$ is a six-switch (Figure~\ref{fig:switches}(b) with $b_0=s_i$, $b_1=s_j$, $b_2=w$ and $b_3=v$), a contradiction.
\endclaimproof

Let
\begin{align*}
    B_{\ge 2}:=\{w\in B:|N_F(w)\cap\Delta|\ge 2\}\quad\text{and}\quad B_{=0}:=\{v\in B\setminus\Delta:N_F(v)\cap\Delta=\varnothing\}.
\end{align*}
Then $|B_{\ge 2}|=k_2+k_3$. Moreover, $B_{\ge 2}\cap\Delta=\varnothing$ and $|B_{=0}|=k_0-3$ since $\Delta$ is an independent set of $F$. By~\eqref{eqn:sel_n3}, $B_{\ge 2}$ is at least about twice as large as $B_{=0}$. By Claims~\ref{cl:J0} and~\ref{cl:exclusion}, almost every vertex of $B_{\ge 2}$ has at least $f-1$ free neighbors in $B_{=0}$. On the other hand, each $v\in B_{=0}$ has at most $y-4+p(v)$ free neighbors in $B_{\ge 2}$, where $y-4\le 2f-4<2(f-1)$, and the terms $p(v)$ add up to at most $\overline{P}$, which also appears in~\eqref{eqn:sel_n3}. Hence the double count of the free edges between $B_{\ge 2}$ and $B_{=0}$ gives a contradiction. Let $e^*$ be the number of these edges.

We first bound $e^*$ from below by counting the free neighbors in $B_{=0}$ of the vertices of $B_{\ge 2}$. By Claim~\ref{cl:J0}, all but at most $16\rho^2$ vertices of $B_{\ge 2}$ have no free neighbor in $A$. Let $w\in B_{\ge 2}$ be such a vertex. Then $w$ has at least $\lceil\rho\rceil\ge f$ free neighbors in $B$ by Lemma~\ref{lem:config_basic}~\ref{basic:free}, and those outside $\Delta$ lie in $B_{=0}$ by Claim~\ref{cl:exclusion}. Moreover, since $|N_F(w)\cap\Delta|\ge 2$, at most one of its free neighbors lies in $\Delta$, and none of them lies in $\Delta$ if $|N_F(w)\cap\Delta|=3$. Hence $w$ has at least $f-1$ free neighbors in $B_{=0}$, and at least $f$ if $|N_F(w)\cap\Delta|=3$. Since each of the at most $16\rho^2$ vertices of $B_{\ge 2}$ with a free neighbor in $A$ contributes at most $f$ to $(f-1)k_2+fk_3$, we obtain
\begin{align*}
    e^*\ge (f-1)k_2+fk_3-16f\rho^2.
\end{align*}

We next bound $e^*$ from above by counting the free neighbors in $B_{\ge 2}$ of the vertices of $B_{=0}$. Let $v\in B_{=0}$, and recall from Lemma~\ref{lem:config_basic}~\ref{basic:nonnbr} that exactly $y-1+p(v)$ vertices of $B\setminus\{v\}$ are not adjacent to $v$ in $F$. Every free neighbor of $v$ in $B$ is one of them. Three of them are the vertices of $\Delta$, which do not lie in $B_{\ge 2}$. Thus $v$ has at most $y-4+p(v)$ free neighbors in $B_{\ge 2}$. Summing over all $v\in B_{=0}$ and using $B_{=0}\cap\Delta=\varnothing$, we obtain
\begin{align*}
    e^*\le\sum_{v\in B_{=0}}\big(y-4+p(v)\big)\le (y-4)(k_0-3)+\overline{P}.
\end{align*}

Comparing the two bounds on $e^*$, we obtain
\begin{align}\label{eqn:sel_double_count}
    (f-1)k_2+fk_3\le (y-4)(k_0-3)+\overline{P}+16f\rho^2.
\end{align}
Bounding $k_3$ from below by~\eqref{eqn:sel_n3} on the left-hand side, we obtain
\begin{align*}
    (2f-y+4)k_0+fk_1+(f-1)k_2+(f-1)\overline{P}\le 2f(y-1)-3(y-4)+16f\rho^2.
\end{align*}
Note that $2f-y+4=f-d+5\ge 4$, since $d\le\lceil\rho\rceil\le f+1$. Since all coefficients on the left-hand side are positive and $y,f \le 2\rho$, each of $k_0,k_1,k_2,\overline{P}$ is bounded by a constant depending only on $\rho$, and then~\eqref{eqn:sel_double_count} shows that $k_3$ is also bounded by such a constant. This contradicts $k_0+k_1+k_2+k_3=r+y$ and $1/n\ll 1/\rho$.
\end{proof}

\begin{lemma}\label{lem:one_pair}
Let $0 < 1/n \ll 1/\rho \le 1$.
In the setting of Definition~\ref{def:configuration}, suppose that $|A|<|B|$ and that the cut has no switch.
Then $d=2$, and there exist distinct $g,h\in B$ such that $gh\in E(\cQ)$ and every free edge between $A$ and $B$ is incident with $g$ or $h$.
\end{lemma}
\begin{proof}
The graph $\cQ$ has no triangle by Lemma~\ref{lem:triangle_free}, and $d\ge 2$ by~\eqref{eqn:config_d}. Moreover, $x\le 2\rho$ and $\mu\le f\le 2\rho$. We first show that all vertices of $A^0$ have the same two free neighbors in $B$ (Claims~\ref{cl:labels} and~\ref{cl:one_label}). Then every free edge between $A$ and $B$ is incident with one of these two vertices, as otherwise $\cQ$ has a triangle. For $a\in A^0$, let $L(a)$ be the set of free neighbors of $a$ in $B$, so $|L(a)|\ge d\ge 2$ by Lemma~\ref{lem:config_basic}~\ref{basic:free}.

\begin{claim}\label{cl:labels}
For every edge $aa'$ of $F[A^0]$, we have $L(a)=L(a')$ and $|L(a)|=2$. In particular, $d=2$.
\end{claim}
\claimproof
For all distinct $u\in L(a)$ and $v\in L(a')$, the vertices $a,a',u,v$ form an alternating path, and so $uv\in E(\cQ)$.
 
Suppose first that $L(a)\cap L(a')=\varnothing$. We find a triangle in $\cQ$ using a common neighbor of $a$ and $a'$ in $F$ which has a free neighbor in $B$. All $r$ neighbors in $F$ of $a$ and of $a'$ lie in $A$ as $a,a'\in A^0$, and so $a$ and $a'$ have at least $2r-|A|=r-x$ common neighbors in $F$. Every vertex $w\in A$ with no free neighbor in $B$ satisfies $p(w)=d_G(w,B)\ge d\ge 2$ by Lemma~\ref{lem:config_basic}~\ref{basic:free}, so at most $c/2<r/2<r-x$ vertices of $A$ have no free neighbor in $B$. Thus there exist a common neighbor $a^*$ of $a,a'$ in $F$ and a free neighbor $b^*$ of $a^*$ in $B$. Choose $u\in L(a)\setminus\{b^*\}$ and $v\in L(a')\setminus\{b^*\}$. The alternating paths $uaa'v$, $uaa^*b^*$ and $va'a^*b^*$ give the edges $uv,ub^*,vb^*$ of $\cQ$. This is a triangle in $\cQ$, a contradiction.
 
Thus $L(a)\cap L(a')$ contains a vertex $g$. If there exist $u\in L(a)\setminus\{g\}$ and $v\in L(a')\setminus\{g\}$ with $u\ne v$, then $uv,ug,gv$ form a triangle in $\cQ$, a contradiction. Since $|L(a)|,|L(a')|\ge 2$, both $L(a)\setminus\{g\}$ and $L(a')\setminus\{g\}$ are nonempty, and so they consist of the same single vertex. Hence $L(a)=L(a')$ and $|L(a)|=2$. Finally, $2=|L(a)|\ge d\ge 2$ gives $d=2$, since $F[A^0]$ has an edge by Lemma~\ref{lem:config_basic}~\ref{basic:zero}.
\endclaimproof

Each component of $F[A^0]$ has an edge by Lemma~\ref{lem:config_basic}~\ref{basic:zero}.
Thus, the set $L(a)$ is the same for all vertices $a$ of a component $C$ of $F[A^0]$ by Claim~\ref{cl:labels}, and we denote it by $L(C)$.
Every such set $L(C)=\{g,h\}$ satisfies $gh\in E(\cQ)$, as shown in the proof of Claim~\ref{cl:labels}.
 
\begin{claim}\label{cl:one_label}
All components $C$ of $F[A^0]$ have the same set $L(C)$.
\end{claim}
\claimproof
Suppose to the contrary that two components $C_1,C_2$ of $F[A^0]$ satisfy $L(C_1)\ne L(C_2)$. We show that $L(C_1)$ and $L(C_2)$ share a vertex $g$ with $p(g)\le 3x$.
Then~\eqref{eqn:sel_pair_weight} shows that the other vertices of $L(C_1)$ and $L(C_2)$ are incident with more than $c$ edges of $F$ crossing the cut, a contradiction.

First, we show that $A^0$ is small and that almost all vertices $a\in A\setminus A^0$ satisfy $p(a)=1$. Every vertex $a\in A^0$ is non-adjacent in $F$ to exactly $x-1$ vertices of $A\setminus\{a\}$ by Lemma~\ref{lem:config_basic}~\ref{basic:nonnbr}, including all vertices of $A^0$ outside the component of $F[A^0]$ containing $a$. Hence each component of $F[A^0]$ has at least $|A^0|-x+1$ vertices. The components $C_1$ and $C_2$ are disjoint, which implies $|A^0|\le 2x-2$, and the number $m_A$ of vertices of $A\setminus A^0$ satisfies $m_A=r+x-|A^0|\ge r-x+2$. The values $p(a)$ of these $m_A$ vertices are positive integers whose sum is $c\le r-2$, so at most $c-m_A\le x-4$ vertices $a\in A$ satisfy $p(a)\ge 2$.

Fix $a_1\in C_1$ and $a_2\in C_2$.
Since $a_1,a_2\in A^0$, each $a_i$ is non-adjacent in $F$ to exactly $x-1$ vertices of $A\setminus\{a_i\}$ by Lemma~\ref{lem:config_basic}~\ref{basic:nonnbr}.
Thus at most $2x-2$ vertices of $A\setminus A^0$
are non-adjacent in $F$ to $a_1$ or $a_2$.
Hence, at least
\[
    m_A-(2x-2)-(c-m_A)\ge r-4x+8>0
\]
vertices $a\in A\setminus A^0$ satisfy $p(a)=1$ and $aa_1,aa_2\in E(F)$. Let $a$ be such a vertex. Since $a$ has at least $d=2$ neighbors in $B$ in the graph $G$ and $p(a)=1$, it has a free neighbor $b\in B$. Write $L(C_1)=\{u_1,u_2\}$. If $b\notin L(C_1)$, then the edges $u_1u_2,u_1b,u_2b$ form a triangle in $\cQ$, since $a_1,a,u_i,b$ form an alternating path. Thus $b\in L(C_1)$, and similarly $b\in L(C_2)$. Since $L(C_1)\ne L(C_2)$, we have $L(C_1)\cap L(C_2)=\{g\}$ for some $g$, and $b=g$.

As $a$ was arbitrary, every vertex $a$ satisfying $p(a)=1$ and $aa_1,aa_2\in E(F)$ is a free neighbor of $g$, and hence not a neighbor of $g$ in $F$. Thus every neighbor of $g$ in $A$ in the graph $F$ is a vertex of $A\setminus A^0$ which is either non-adjacent in $F$ to $a_1$ or $a_2$, or satisfies $p(a)\ge 2$. This gives
\begin{align*}
    p(g)\le 2x-2+c-m_A\le 3x-6.
\end{align*}
Let $L(C_1)=\{g,h_1\}$ and $L(C_2)=\{g,h_2\}$, where $h_1\ne h_2$. By~\eqref{eqn:sel_pair_weight} and $\min\{p(g),p(h_i)\}\le p(g)$, we obtain $p(h_i)\ge r-8\rho^2-(1+\mu)p(g)\ge r-8\rho^2-3(1+\mu)x$ for each $i\in\{1,2\}$, which implies $p(h_1)+p(h_2)>r>c$ as $1/n\ll 1/\rho$, a contradiction.
\endclaimproof
 
Let $\{g,h\}$ be the common set $L(C)$ of the components $C$ of $F[A^0]$ given by Claim~\ref{cl:one_label}, and recall that $gh\in E(\cQ)$. Let $ab$ be a free edge with $a\in A$ and $b\in B$. The vertex $a$ has a neighbor $a'\in A^0$ in $F$ by Lemma~\ref{lem:config_basic}~\ref{basic:zero}, and so $L(a')=\{g,h\}$. If $b\notin\{g,h\}$, then $a',a,g,b$ and $a',a,h,b$ form alternating paths, and so $gb,hb\in E(\cQ)$. Together with $gh$, these pairs form a triangle in $\cQ$, a contradiction. Thus $b\in\{g,h\}$. This completes the proof.
\end{proof}

\lateproof{Lemma~\ref{lem:bounded_deficit} for cuts with $|A|<|B|$}
Let $\{A,B\}$ be a deficient cut of an $r$-factor $F$ of $G$ with $|A|<|B|$, and suppose to the contrary that the cut has no switch. Lemma~\ref{lem:one_pair} gives $d=2$ and distinct $g,h\in B$ with $gh\in E(\cQ)$ such that every free edge between $A$ and $B$ is incident with $g$ or $h$. By~\eqref{eqn:config_d}, we have $y=f+1$ and $x=\lceil\rho\rceil-1$, where $f=\lfloor\rho\rfloor$. Let $c^*$ be the number of edges of $F$ crossing the cut that are incident with neither $g$ nor $h$, so $c^*=\sum_{v\in B\setminus\{g,h\}}p(v)=c-p(g)-p(h)$. Recall that $c\le r-2$. We show that $G$ looks like the example of Figure~\ref{fig:example}. More precisely, $n$ is even, and each of $A\cup\{g\}$ and $B\setminus\{g\}$ is a set of $n/2$ vertices in which at most $c^*\le f-3$ pairs are non-adjacent in $G$.

We first show that $n$ is even. Suppose to the contrary that $n$ is odd. Then $\rho=f+1/2$ and $|B|=r+f+1=\lceil n/2\rceil$. Let $v\in B\setminus\{g,h\}$. The vertex $v$ has a neighbor in $A$ in the graph $G$, as $d_G(v)\ge\lceil n/2\rceil>|B\setminus\{v\}|$. This edge is not free since $v\notin\{g,h\}$, and so $p(v)\ge 1$. Summing over all such $v$, we obtain $c\ge c^*\ge |B|-2=r+f-1>c$, a contradiction. Hence $n$ is even, and $\rho=f$, $x=f-1$ and $y=f+1$.

We next show that $c^*\le f-3$. As $gh\in E(\cQ)$, we can choose $a_0,a_1\in A$ such that $a_0,a_1,g,h$ form an alternating path. Let $W$, $Z$ and $z$ be as in Lemma~\ref{lem:capacity}, so $W=N_F(g)\cap N_F(h)\cap B$, $Z=B\setminus(N_F(g)\cup N_F(h))$, and $z = |Z|$.
By Lemma~\ref{lem:capacity}~\ref{cap:basic}, we have $z\ge 2$ and $|W|=r-c+c^*-y+z$. Let $w\in W$. As $w\notin\{g,h\}$, the vertex $w$ has no free neighbor in $A$, and so all of its free neighbors lie in $Z$ by Lemma~\ref{lem:capacity}~\ref{cap:W}. By Lemma~\ref{lem:config_basic}~\ref{basic:free}, there are at least $\lceil\rho\rceil=f$ of them. Together with the upper bound on $e_{G-F}(W,Z)$ in~\eqref{eqn:sel_capacity}, where $c-p(g)-p(h)=c^*$, this gives
\begin{align*}
    f(r-c+c^*-y+z)= f|W|\le e_{G-F}(W,Z)\le (z-2)(y-3)+c^*.
\end{align*}
As $y=f+1$ and $r-c,z\ge 2$, we have
\[
    (f-1)c^*\le f(f-1)-f(r-c)-2z+4\le f(f-3).
\]
Since $c^*\ge 0$ and $f=x+1\ge 2$, this yields $f(f-3)\ge 0$, and so $f\ge 3$. Thus $c^*\le f(f-3)/(f-1)<f-2$, and hence $c^*\le f-3$.

Let $A_g:=A\cup\{g\}$, $B_g:=B\setminus\{g\}$ and $N:=n/2$. Moving $g$ to $A$ gives two sets of size $N$, since $|A_g|=|A|+1=r+f=N$ and $|B_g|=|B|-1=r+f=N$, and each of them contains exactly one of $g$ and $h$. We claim that at most $c^*$ pairs of vertices of $X$ are non-adjacent in $G$ for each $X\in\{A_g,B_g\}$. Let $F^*:=F[A,B\setminus\{g,h\}]$, so $e(F^*)=c^*$. Since every free edge between $A$ and $B$ is incident with $g$ or $h$, every edge of $G$ between $A$ and $B\setminus\{g,h\}$ belongs to $F^*$. Fix $X\in\{A_g,B_g\}$, and let $u$ be the vertex of $\{g,h\}$ outside $X$. Let $v\in X\setminus\{g,h\}$. Then every edge of $G$ between $v$ and $V(G)\setminus X$, except possibly $vu$, belongs to $F^*$. As $|X|=N$ and $\delta(G)\ge N$, it follows that
\begin{equation*}
	|X|-1-d_G(v,X) \le d_G(v,V(G)\setminus X)-1 \le d_{F^*}(v).
\end{equation*}
Thus $v$ is non-adjacent in $G$ to at most $d_{F^*}(v)$ vertices of $X\setminus\{v\}$. Every pair of vertices of $X$ contains a vertex of $X\setminus\{g,h\}$, and the degrees in $F^*$ of the vertices of $X\setminus\{g,h\}$ sum to $e(F^*)=c^*$. Hence $G[X]$ misses at most $c^*$ pairs.

Choose $q\in\{f-3,f-2\}$ such that $Nq$ is even. Then $0\le c^*\le f-3\le q$, and $N\ge 5q+3$ since $1/n\ll 1/\rho$. By Lemma~\ref{lem:completion}, the graph of pairs missing in $G[A_g]$ is contained in a $q$-regular graph $J$ on $A_g$. Then the complement of $J$ in the complete graph on $A_g$ is an $(N-1-q)$-regular spanning subgraph of $G[A_g]$. Similarly, $G[B_g]$ has an $(N-1-q)$-regular spanning subgraph. The union of these two subgraphs is an $(N-1-q)$-factor of $G$, and $N-1-q=r+f-1-q>r$. This contradicts $r={\rm reg}(G)$.
\endproof

\subsection{Using the Tutte pair: proof of Lemma~\ref{lem:switch_exists}}\label{subsec:every_deficit}

In this subsection, we remove the assumption that $\rho$ is bounded in Lemma~\ref{lem:bounded_deficit} by using a Tutte pair of $G$, and complete the proof of Lemma~\ref{lem:switch_exists}. Let $r={\rm reg}(G)$. Then $G$ has an $r$-factor and no $(r+2)$-factor, so $G$ has an $r$-Tutte pair $(S,T)$ by Corollary~\ref{cor:tutte_certificate}. Recall that $s=|S|$, $t=|T|$ and $U=V(G)\setminus(S\cup T)$. Recall also that, for every $r$-factor $F$ of $G$, the number $\Lambda<2n$ counts the ends in $S$ of edges of $F$ not going to $T$ and the ends in $T$ of free edges not going to $S$.

Let $F$ be an $r$-factor of $G$, and let $\{A,B\}$ be a deficient cut of $F$. We no longer assume $|A|\le|B|$. Lemma~\ref{lem:config_basic}~\ref{basic:nonnbr} still applies, since its proof does not use this assumption.
We write $|A|=r+x$, $|B|=r+y$, $c:=c_F(A)$, and $p(v)$ as in Definition~\ref{def:configuration}. Then $x+y=2\rho$, and $x,y\ge 1$ by~\eqref{eqn:cut_identity}. For $X\in\{A,B\}$, we write $S_X:=S\cap X$, $s_X:=|S_X|$, $T_X:=T\cap X$ and $t_X:=|T_X|$, and we let $X'$ denote the other part.

Every vertex of $T$ has at least $\rho$ free neighbors, while by~\eqref{eqn:certificate}, fewer than $2n$ free edges join $T$ to $T\cup U$. If $\rho t$ is much larger than $n$, it follows that most free edges from $T$ go to $S$.

Let $M_X$ be the number of pairs $(u,v)\in S_X\times T_X$ with $uv\notin E(F)$, and let $\ell_X:=e_{G-F}(T_X,T\cup U)+M_X$. In words, $\ell_X$ bounds the number of pairs $(v,w)$ with $v\in T_X$, $vw$ free and $w\notin S_{X'}$. Every vertex $v\in T_X$ has at least $\lceil\rho\rceil$ free neighbors, since $d_{G-F}(v)\ge\rho$ is an integer, and each of them lies in $T\cup U$, in $S_X$, or in $S_{X'}$. The number of free neighbors of $v$ in $T\cup U$ is $d_{G-F}(v,T\cup U)$, and the number of free neighbors of $v$ in $S_X$ is at most $|S_X\setminus N_F(v)|$, since they are not adjacent to $v$ in $F$. Since $\sum_{v\in T_X}|S_X\setminus N_F(v)|=M_X$ and $d_{G-F}(v,S_{X'})\le s_{X'}$, summing over all $v\in T_X$ gives
\begin{align}\label{eqn:sel_TA}
    \sum_{v\in T_X}\min\{\lceil\rho\rceil,d_{G-F}(v,S_{X'})\}\ge \lceil\rho\rceil t_X-\ell_X,\quad\text{and so}\quad (\rho-s_{X'})t_X\le \ell_X.
\end{align}
We also need the following bound on $M_X$. By Lemma~\ref{lem:config_basic}~\ref{basic:nonnbr}, every $v\in S_X$ is non-adjacent in $F$ to exactly $|X|-r-1+p(v)$ vertices of $X\setminus\{v\}$. Since $|X|-r\le x+y=2\rho$, we obtain
\begin{align}\label{eqn:sel_MX}
    M_X\le (|X|-r-1)s_X+\sum_{v\in S_X}p(v)\le 2\rho s+c.
\end{align}

\lateproof{Lemma~\ref{lem:switch_exists}}
Suppose that the lemma fails. Then for each $i\in\mathbb{N}$, there exist a graph $G_i$ on $n_i\ge i$ vertices with $\delta(G_i)\ge n_i/2$ such that $r_i:={\rm reg}(G_i)$ satisfies $r_i\ge(1/2-1/i)n_i$, and an $r_i$-factor of $G_i$ with a deficient cut which admits no switch. Let $\rho_i:=n_i/2-r_i$, so $\rho_i\le n_i/i$. Moreover, $\rho_i\ge 1$ since both parts of the cut have at least $r_i+1$ vertices by~\eqref{eqn:cut_identity}. Hence $\rho_i/n_i\to 0$ and $r_i\to\infty$.

Suppose first that $(\rho_i)$ has a bounded subsequence. Since $n_i\to\infty$ and $\rho_i\ge1$, we can apply Lemma~\ref{lem:bounded_deficit} to $G_i$ for every sufficiently large $i$ in this subsequence, and so this deficient cut admits a switch, a contradiction. Hence $\rho_i\to\infty$.

In the rest of the proof, we suppress the index $i$, and all asymptotic notation refers to $i\to\infty$. Thus $\rho\to\infty$ and $\rho=o(n)$. We use the notation introduced above for this factor $F$, this cut $\{A,B\}$ and an $r$-Tutte pair $(S,T)$ of $G$. By exchanging $A$ and $B$ if necessary, we may assume that $t_A\ge t_B$. Recall that $c\le r-2<n$ and $\Lambda<2n$. We derive a contradiction by showing in four steps that $s+t=o(n)$. Since $F[A]$ and $F[B]$ each miss only $o(n^2)$ edges while fewer than $n$ edges of $F$ lie inside $S$, we have $s=o(n)$. The absence of four-switches then gives $t_B=o(n)$. As $c+\Lambda<3n$, only $O(1)$ vertices of $S$ then lie in $B$, and these are too few to receive the free edges from $T_A$ unless $t_A=o(n)$.

\needspace{4\baselineskip}
\begin{step}
$s=o(n)$.
\end{step}
Every $v\in S_A$ has exactly $r-p(v)$ neighbors in $A$ in the graph $F$, and at most $|A\setminus S_A|=r+x-s_A$ of them lie outside $S_A$. Thus $d_F(v,S_A)\ge s_A-x-p(v)$. Summing over $v\in S_A$ and using~\eqref{eqn:certificate}, we obtain
\begin{align*}
    s_A(s_A-x)-c\le 2e_F(S_A)\le 2e_F(S)\le\Lambda<2n.
\end{align*}
Hence $(s_A-x)^2<3n$ if $s_A>x$, and so $s_A<x+\sqrt{3n}$ in any case. Similarly, $s_B<y+\sqrt{3n}$. Since $x+y=2\rho=o(n)$, we obtain $s=o(n)$.

\needspace{4\baselineskip}
\begin{step}
$t_B=o(n)$.
\end{step}
We choose free edges between $S_A$ and $T_B$ and free edges between $S_B$ and $T_A$, and we bound the number of pairs of chosen edges, one of each kind, from below and from above. There are only $M:=M_A+M_B$ pairs in $S_A\times T_A$ or $S_B\times T_B$ which are not edges of $F$, and the absence of four-switches bounds the number of pairs of chosen edges from above in terms of $M$. By~\eqref{eqn:sel_MX} and Step~1, we have $M\le 4\rho s+2c=o(\rho n)$, where we use $\rho\to\infty$ and $c<n$. Comparing the two bounds, we show that $\rho t_B\le\Lambda+2M=o(\rho n)$.

Let $k:=\lceil\rho\rceil$. We choose at most $k$ edges at each vertex of $T$, so that the end in $T$ of each pair counted by $M$ lies in at most $k$ chosen edges. For each $v\in T_B$, we choose $\min\{k,d_{G-F}(v,S_A)\}$ free edges between $v$ and $S_A$. Similarly, for each $v'\in T_A$, we choose $\min\{k,d_{G-F}(v',S_B)\}$ free edges between $v'$ and $S_B$. Let $\xi_1$ and $\xi_2$ be the numbers of chosen edges of these two kinds. By~\eqref{eqn:sel_TA}, we have $\xi_1\ge kt_B-\ell_B$ and $\xi_2\ge kt_A-\ell_A$.

We now bound $\xi_1\xi_2$ from above. Let $uv$ and $u'v'$ be chosen edges with $u\in S_A$, $v\in T_B$, $u'\in S_B$ and $v'\in T_A$. Then $uv'\notin E(F)$ or $u'v\notin E(F)$, since otherwise removing $uv',u'v$ and adding $uv,u'v'$ is a four-switch. Consider a pair $(u,v')\in S_A\times T_A$ with $uv'\notin E(F)$. At most $t_B$ chosen edges contain $u$, and at most $k$ chosen edges contain $v'$. Hence at most $kt_B$ pairs consist of a chosen edge at $u$ and a chosen edge at $v'$. Similarly, each pair in $S_B\times T_B$ which is not an edge of $F$ accounts for at most $kt_A$ pairs of chosen edges. Hence, as $t_A\ge t_B$, we obtain
\begin{align*}
    \xi_1\xi_2\le k(t_BM_A+t_AM_B)\le kt_AM.
\end{align*}
We may assume that $t_A>0$, as otherwise $t_B=0$. By the choice of the edges, $\xi_1\le kt_B$ and $\xi_2\le kt_A$. Together with the lower bounds $\xi_1\ge kt_B-\ell_B$ and $\xi_2\ge kt_A-\ell_A$, this gives
\begin{equation*}
    k^2t_At_B-\xi_1\xi_2=kt_A(kt_B-\xi_1)+\xi_1(kt_A-\xi_2)\le kt_A\ell_B+kt_B\ell_A.
\end{equation*}
Together with $\xi_1\xi_2\le kt_AM$, dividing by $kt_A$ and using $t_B\le t_A$, we obtain $\rho t_B\le kt_B\le M+\ell_B+\ell_At_B/t_A\le \ell_A+\ell_B+M$. Moreover, $\ell_A+\ell_B=e_{G-F}(T,T\cup U)+M=2e_{G-F}(T)+e_{G-F}(T,U)+M\le\Lambda+M$ by~\eqref{eqn:certificate}. Together with $M\le 4\rho s+2c$ and Step~1, we obtain
\begin{align*}
    \rho t_B\le\Lambda+2M\le\Lambda+8\rho s+4c\le 6n+o(\rho n)=o(\rho n),
\end{align*}
and so $t_B=o(n)$.

\needspace{4\baselineskip}
\begin{step}
$s_B=O(1)$.
\end{step}
Every $v\in S_B$ has $r$ neighbors in $F$. At most $t_B$ of them lie in $T_B$, exactly $p(v)$ of them lie in $A$, and the others lie in $S\cup U$. Thus
\begin{align*}
    s_B(r-t_B)\le\sum_{v\in S_B}p(v)+\sum_{v\in S}d_F(v,S\cup U)\le c+\Lambda<3n,
\end{align*}
where we used~\eqref{eqn:certificate}. We have $r-t_B\ge n/2-o(n)$ by Step~2, and so $s_B=O(1)$.

\needspace{4\baselineskip}
\begin{step}
$t_A=o(n)$.
\end{step}
We have $(\rho-s_B)t_A\le \ell_A$ by~\eqref{eqn:sel_TA}. Moreover, by~\eqref{eqn:certificate},~\eqref{eqn:sel_MX} and Step~1, we have
\begin{align*}
    \ell_A=e_{G-F}(T_A,T\cup U)+M_A\le\Lambda+2\rho s+c\le 3n+o(\rho n)=o(\rho n).
\end{align*} As $\rho\to\infty$ and $s_B=O(1)$ by Step~3, this implies $t_A=o(n)$.

By Steps~1, 2 and 4, we have $s+t=o(n)$.
On the other hand, $n/2-r=\rho\ge5$ for all sufficiently large $i$, so Corollary~\ref{cor:tutte_certificate} gives $s+t\ge n/4$, a contradiction.
\endproof

\section{Hamilton decompositions for degree near or above \texorpdfstring{$n/2$}{n/2}}\label{sec:framework}

For a Dirac graph $G$ with $r={\rm reg}(G)\ge(1/2-\eta)n$, the $r$-factor supplied by Theorem~\ref{thm:selection} is not necessarily a robust expander.
However, we can still obtain the required decomposition using its edge-connectivity, as the following lemma shows.

\begin{lemma}\label{lem:nearhalf-regular-decomposition}
Let $0<1/n\ll\eta\ll1$. Then every $(r-1)$-edge-connected $r$-regular graph $F$ on $n$ vertices with $r\ge(1/2-\eta)n$ admits an edge-decomposition into $\lfloor r/2\rfloor$ Hamilton cycles and, if $r$ is odd, one perfect matching.
\end{lemma}

A theorem of K\"uhn, Lapinskas and Osthus (Theorem~\ref{thm:trichotomy}) shows that $F$ is either almost bipartite, a robust expander, or close to two disjoint cliques.
If $F$ is almost bipartite, the decomposition follows from Theorem~\ref{thm:almost_bipartite_ham_decomp}, after removing a perfect matching when $r$ is odd.
If $F$ is a robust expander, it follows from Lemma~\ref{lem:odd_reduction}.
In the rest of this section, we consider the two-cliques case.

We split each part of a sparse cut into a large core and a small exceptional set, and write $V_0$ for the union of the two exceptional sets. After covering the edges inside each of the two exceptional sets by a few Hamilton cycles (Lemma~\ref{lem:fh-cleaning}), we set aside a graph $R$ (Lemma~\ref{lem:fh-reservoir-from-pool}), decompose the remaining edges outside the cores into path systems (Lemma~\ref{lem:nearhalf-allocation}) and extend them to Hamilton cycles using edges inside the cores. The degrees of $R$ are chosen so that these cycles leave a regular graph inside each core, and $R$ together with these two graphs has a Hamilton decomposition (Figure~\ref{fig:nh-proof-overview} in Section~\ref{subsec:nearhalf-proof}).

For $r\ge n-2\lfloor n/4\rfloor-1$, the two-cliques case follows from~\cite[Theorem~1.3.3]{cklot2016}, since every cut of $F$ has at least $r-1$ edges, and at least $r$ when $r$ is even by~\eqref{eqn:cut_identity}. However, this degree threshold is at least $\lfloor n/2\rfloor-1$, so the theorem does not cover our full range $r\ge(1/2-\eta)n$.
We therefore adapt the proof in~\cite[Sections~2.6--2.10]{cklot2016}, replacing the three results that rely on the stronger degree bound, and two further uses of this bound in~\cite[Section~2.10]{cklot2016}, as follows. The other uses of the degree bound in these sections need only a weaker bound, which we check in the proof of Lemma~\ref{lem:nearhalf-regular-decomposition}.
\begin{itemize}
    \item Lemma~\ref{lem:nh-framework} replaces~\cite[Proposition~2.2.5]{cklot2016}. It also yields an even-regular graph of degree $2\lfloor r/2\rfloor$ with at least $2\lfloor r/2\rfloor$ crossing edges, replacing the use of~\cite[Proposition~2.2.1(ii)]{cklot2016}.

    \item Lemma~\ref{lem:fh-cleaning} replaces~\cite[Lemma~2.6.3]{cklot2016}. Together with Lemma~\ref{lem:nh-framework}, it provides the required bound on the second-largest number of crossing edges at a vertex, replacing the use of~\cite[Lemma~2.7.1(ii)]{cklot2016}.

    \item Lemma~\ref{lem:nearhalf-allocation} replaces~\cite[Lemma~2.7.4]{cklot2016}.
\end{itemize}

\subsection{Frameworks and Hamilton exceptional systems}

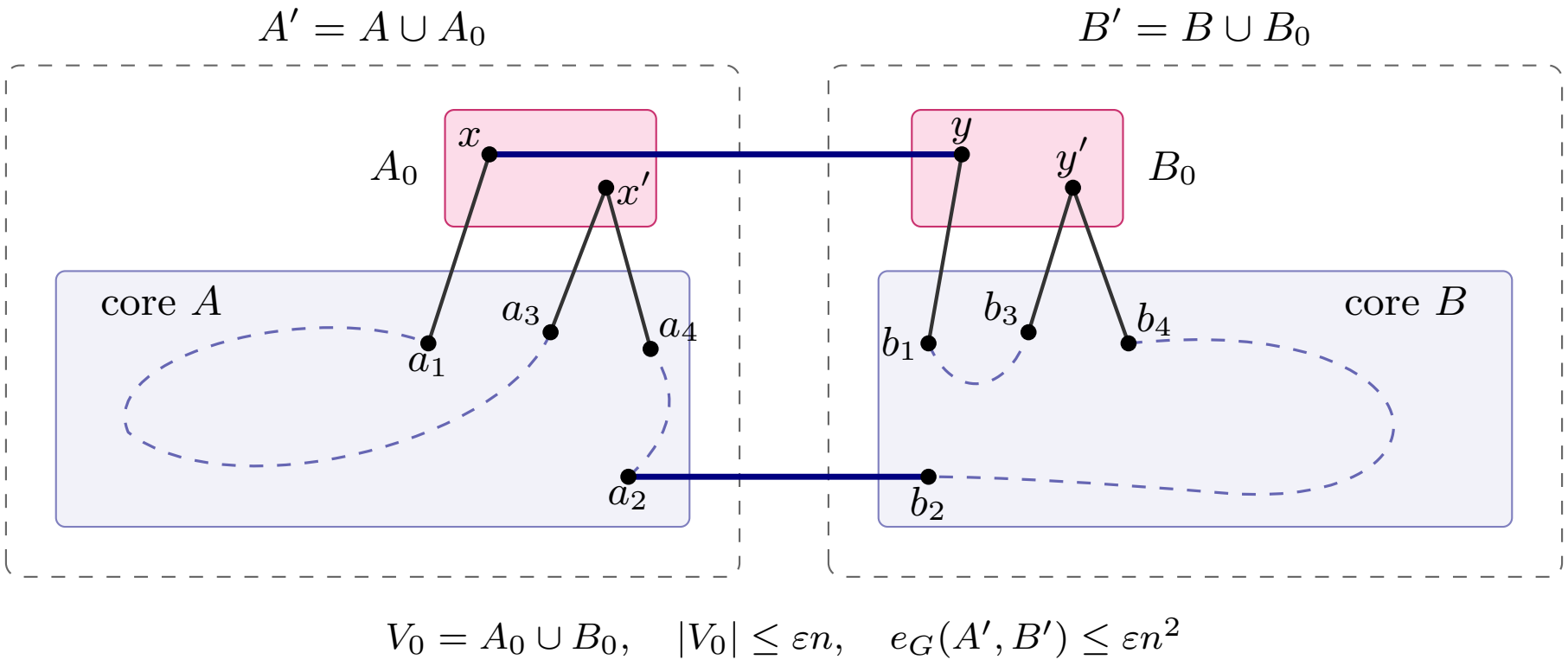
\begin{figure}[tbp]
\centering
\begin{tikzpicture}[x=0.85cm,y=0.85cm,font=\small]
\tikzset{
  hes/edge/.style={draw=black!80,line width=.8pt},
  hes/core/.style={draw=darkblue!60,dashed,line width=.6pt}
}
  \draw[fhfig/shore] (0,0) rectangle (6.6,4.6);
  \draw[fhfig/shore] (7.4,0) rectangle (14,4.6);
  \node at (3.3,4.95) {$A'=A\cup A_0$};
  \node at (10.7,4.95) {$B'=B\cup B_0$};

  \draw[fhfig/core]      (0.45,0.45) rectangle (6.15,2.75);
  \draw[fhfig/core]      (7.85,0.45) rectangle (13.55,2.75);
  \draw[fhfig/exception] (3.95,3.15) rectangle (5.85,4.2);
  \draw[fhfig/exception] (8.15,3.15) rectangle (10.05,4.2);
  \node at (3.5,3.68) {$A_0$};
  \node at (10.5,3.68) {$B_0$};
  \node at (1.4,2.48) {core $A$};
  \node at (12.6,2.48) {core $B$};

  \coordinate (x)  at (4.35,3.8);
  \coordinate (xp) at (5.4,3.5);
  \coordinate (y)  at (8.6,3.8);
  \coordinate (yp) at (9.6,3.5);
  \coordinate (a1) at (3.8,2.1);
  \coordinate (a3) at (4.9,2.2);
  \coordinate (a4) at (5.8,2.05);
  \coordinate (a2) at (5.6,0.9);
  \coordinate (b1) at (8.3,2.1);
  \coordinate (b2) at (8.3,0.9);
  \coordinate (b3) at (9.2,2.2);
  \coordinate (b4) at (10.1,2.1);

  \draw[hes/core] (a3) .. controls (4.5,1.2) and (2.0,0.6) .. (1.1,1.3)
                       .. controls (0.8,2.0) and (2.8,2.5) .. (a1);
  \draw[hes/core] (a2) .. controls (6.05,1.3) and (6.05,1.7) .. (a4);
  \draw[hes/core] (b1) .. controls (8.5,1.6) and (9.0,1.6) .. (b3);
  \draw[hes/core] (b4) .. controls (13.0,2.4) and (13.2,0.6) .. (11.0,0.75)
                       .. controls (9.8,0.85) and (8.9,0.9) .. (b2);

  \draw[hes/edge] (a1)--(x);
  \draw[hes/edge] (y)--(b1);
  \draw[hes/edge] (a3)--(xp)--(a4);
  \draw[hes/edge] (b3)--(yp)--(b4);
  \draw[fhfig/crossing,line width=1.3pt] (x)--(y);
  \draw[fhfig/crossing,line width=1.3pt] (a2)--(b2);

  \foreach \p in {x,xp,y,yp,a1,a2,a3,a4,b1,b2,b3,b4} {
    \node[fhfig/vertex] at (\p) {};
  }
  \node[anchor=south east,inner sep=1.5pt] at (x)  {$x$};
  \node[anchor=west,inner sep=2pt]         at (xp) {$x'$};
  \node[anchor=south,inner sep=2pt]        at (y)  {$y$};
  \node[anchor=south,inner sep=2pt]        at (yp) {$y'$};
  \node[anchor=north,inner sep=2pt]        at (a1) {$a_1$};
  \node[anchor=south east,inner sep=1.5pt] at (a3) {$a_3$};
  \node[anchor=south west,inner sep=1.5pt] at (a4) {$a_4$};
  \node[anchor=north,inner sep=2pt]        at (a2) {$a_2$};
  \node[anchor=east,inner sep=2pt]         at (b1) {$b_1$};
  \node[anchor=north,inner sep=2pt]        at (b2) {$b_2$};
  \node[anchor=south east,inner sep=1.5pt] at (b3) {$b_3$};
  \node[anchor=south west,inner sep=1.5pt] at (b4) {$b_4$};

  \node[fhfig/note] at (7,-0.55)
    {$V_0=A_0\cup B_0,\quad
      |V_0|\le\varepsilon n,\quad
      e_G(A',B')\le\varepsilon n^2$};
\end{tikzpicture}
\caption{An $(\varepsilon,K)$-framework with cores $A$, $B$ and exceptional sets $A_0$, $B_0$, and a Hamilton exceptional system $J$ in it (solid, crossing edges bold). The dashed paths inside the cores extend $J$ to a Hamilton cycle.}
\label{fig:fh-framework}
\end{figure}

We use several notions of Csaba, K\"uhn, Lo, Osthus and Treglown~\cite[Sections~2.2.2, 2.3, 2.4 and~2.8.2]{cklot2016}. A \emph{framework} splits the vertex set into two cores and two small exceptional sets so that few edges join the two sides (Figure~\ref{fig:fh-framework}). A \emph{Hamilton exceptional system} is a path system which covers the exceptional vertices and which we extend to a Hamilton cycle by adding edges inside the cores. To extend many of these systems at once, we use \emph{schemes} and \emph{exceptional schemes}, which describe how the edges inside and outside the cores are spread over clusters of equal size (Section~\ref{subsec:fh-schemes}).

Whenever a vertex set is partitioned into $A,A_0,B,B_0$, we write $A':=A\cup A_0$, $B':=B\cup B_0$ and $V_0:=A_0\cup B_0$.

\begin{definition}[Frameworks]
Let $G$ be a graph on $n$ vertices with a vertex partition $V(G)=A\cup A_0\cup B\cup B_0$.
We call an edge joining $A'$ and $B'$ a~\emph{crossing edge}, and for a graph $J$ and a vertex $v$ we write $d^\times_J(v):=d_{J[A',B']}(v)$ for the~\emph{crossing degree} of $v$ in $J$.
For $\varepsilon \in (0,1)$ and $K \in \mathbb{N}$, we say that $(G,A,A_0,B,B_0)$ is an~\emph{$(\varepsilon, K)$-framework} if the following hold.
\begin{enumerate}[label=\textup{(FR-\Roman*)}]
    \item $e_G(A',B') \leq \varepsilon n^2$.

    \item $|A|=|B|$ is divisible by $K$, $|A_0| \geq |B_0|$, and $|A_0| + |B_0| \leq \varepsilon n$.

    \item $d^\times_G(v) < \varepsilon n$ for all $v \in A\cup B$.
\end{enumerate}
We call $A$ and $B$ the~\emph{cores}, and their vertices the~\emph{core vertices}. We call $A_0$ and $B_0$ the~\emph{exceptional sets}, and the vertices of $V_0$ the~\emph{exceptional vertices}.
\end{definition}

\needspace{14\baselineskip}
\begin{definition}[Hamilton exceptional systems]\label{def:fh-hes}
Let $A,A_0,B,B_0$ partition a set $V$ of $n$ vertices, with $|A|=|B|$.
A~\emph{Hamilton exceptional system with parameter $\varepsilon_0$} (abbreviated HES) is a path system $J$ satisfying the following.
\begin{enumerate}[label=\textup{(H\arabic*)}]
    \item $V_0\subseteq V(J) \subseteq V$, $d_J(v)=2$ for all $v\in V_0$, and $d_J(u)\le1$ for all $u\notin V_0$.

    \item $e_J(A)=e_J(B)=0$.
    \item The number of maximal paths with one endpoint in $A$ and
    the other in $B$, which we call \emph{$AB$-paths}, is positive, even, and at most $\sqrt{\varepsilon_0}n$.
\end{enumerate}
\end{definition}
Note that a Hamilton cycle obtained from $J$ by adding only edges inside the cores passes from one core to the other only along the $AB$-paths of $J$. Hence the number of $AB$-paths must be positive and even for such an extension, as~(H3) requires.

The following lemma extends a small number of HES to Hamilton cycles. We use it in the proof of Lemma~\ref{lem:fh-cleaning} and in Step~5 of the proof of Lemma~\ref{lem:nearhalf-regular-decomposition}.

\begin{lemma}[Csaba, K\"uhn, Lo, Osthus and Treglown~{\cite[Lemma~2.6.2]{cklot2016}}]\label{lem:fh-hamilton-extension}
Let $0 < 1/n \ll \varepsilon_0 \le \lambda \ll 1$ with $n,\lambda n\in\mathbb N$.
Let $(G,A,A_0,B,B_0)$ be an $(\varepsilon_0,1)$-framework satisfying $\delta(G[A]),\delta(G[B])\geq 4|A|/5$.

Let $J_1,\ldots,J_{\lambda n}$ be pairwise edge-disjoint HES with parameter $\varepsilon_0$ for the partition $A,A_0,B,B_0$ that are edge-disjoint from $G$. Then there are pairwise edge-disjoint Hamilton cycles $C_1,\ldots,C_{\lambda n}$ such that $J_i\subseteq C_i$ and $E(C_i)\setminus E(J_i)\subseteq E(G[A])\dot\cup E(G[B])$ for all $i \in [\lambda n]$.
\end{lemma}

\subsection{Partitions and schemes}\label{subsec:fh-schemes}

We divide each core into equal-sized clusters in order to distribute
the HES evenly among the pairs consisting of a cluster in $A$ and a cluster in $B$.

\begin{definition}[Partitions]\label{def:partitions}
A~\emph{$(K,m,\varepsilon_0)$-partition} $\mathcal P$ of an $n$-vertex set $V$ is a partition
\[
    V=A_0\cup B_0\cup A_1\cup\dots\cup A_K\cup B_1\cup\dots\cup B_K
\]
such that $|A_i|=|B_i|=m$ for every $i\in[K]$ and $|A_0\cup B_0|\le\varepsilon_0 n$, where $A_0$ and $B_0$ may be empty.
We call the sets $A_i,B_i$ with $i\in[K]$ the~\emph{clusters} of $\mathcal P$, and we write
\[
    A:=A_1\cup\dots\cup A_K\quad\text{and}\quad B:=B_1\cup\dots\cup B_K.
\]
For $i,j\in[K]$, an HES $J$ for the partition $V=A\dot\cup A_0\dot\cup B\dot\cup B_0$ is~\emph{$(i,j)$-localized} with respect to $\mathcal P$ if $V(J)\subseteq V_0\cup A_i\cup B_j$.
\end{definition}

\begin{definition}[Schemes]\label{def:schemes}
Let $\mathcal P$ be a $(K,m,\varepsilon_0)$-partition of a set $V$. In this definition, the conditions are required for every choice of $\{X,Y\}=\{A,B\}$ and $Z\in\{A,B\}$.
For a graph $G$ with $V(G)=A\cup B$, the pair $(G,\mathcal P)$ is a~\emph{$(K,m,\varepsilon_0,\varepsilon)$-scheme} if $e_G(A,B)=0$ and $d_G(v,X_i)\ge(1-\varepsilon)m$ for every $v\in X$ and every $i\in[K]$.
For a graph $G$ with $V(G)=V$, the pair $(G,\mathcal P)$ is a~\emph{$(K,m,\varepsilon_0,\varepsilon)$-exceptional scheme} if the following hold.
\begin{enumerate}[label=\textup{(ESch\arabic*)}]
    \item $e_G(A)=e_G(B)=0$.

    \item $d_G(v,Y')<\varepsilon_0n$ for every $v\in X$.

    \item $d_G(v,X_i)=(d_G(v,X)\pm\varepsilon n)/K$ for every $v\in V$ and every $i\in[K]$.

    \item For every $i,j\in[K]$,
    \begin{align*}
        e_G(Z_0,X_i)=\frac{e_G(Z_0,X)\pm\varepsilon\max\{e_G(Z_0,X),n\}}K,\qquad e_G(A_i,B_j)=\frac{e_G(A,B)\pm\varepsilon\max\{e_G(A,B),n\}}{K^2}.
    \end{align*}
\end{enumerate}
\end{definition}

\needspace{8\baselineskip}
We use the following lemma to choose the partitions and obtain the schemes in Steps~2 and~4 of the proof of Lemma~\ref{lem:nearhalf-regular-decomposition}, and to estimate degrees in Step~5.

\begin{lemma}[Csaba, K\"uhn, Lo, Osthus and Treglown~{\cite[Lemma~2.4.2]{cklot2016}}]
\label{lem:fh-scheme-construction}
Let $n,K,m\in\mathbb N$ and suppose that $0<1/n\ll\varepsilon_0\ll1/K\ll1$, $\varepsilon_0\ll\varepsilon_1\le\varepsilon_2\ll1$ and $1/n\ll\mu\ll\varepsilon_2$.
Let $G$ be a graph on $n$ vertices with
$\delta(G)\ge(1-\mu)n/2$, and suppose that $(G,A,A_0,B,B_0)$ is an $(\varepsilon_0,K)$-framework with $|A|=|B|=Km$.
Then there is a $(K,m,\varepsilon_0)$-partition $\mathcal P$ of $V(G)$ into $A_0$, $B_0$ and clusters $A_1,\ldots,A_K,B_1,\ldots,B_K$ with $A=A_1\cup\dots\cup A_K$ and $B=B_1\cup\dots\cup B_K$ such that
$(G[A]\cup G[B],\mathcal P)$ is a $(K,m,\varepsilon_0,\varepsilon_2)$-scheme and
$(G-G[A]-G[B],\mathcal P)$ is a $(K,m,\varepsilon_0,\varepsilon_1)$-exceptional scheme.
Moreover, for every $v\in V(G)$, $X\in\{A,B\}$ and $i\in[K]$, we have
\begin{equation}\label{eq:fh-partition-degrees}
d_G(v,X_i)=\frac{d_G(v,X)\pm\varepsilon_0n}{K}.
\end{equation}
\end{lemma}

By the following lemma, HES that are distributed equally among the pairs of clusters can be extended to edge-disjoint Hamilton cycles.
Note that in the lemma the number of systems is less than half the degree of a core vertex inside its core, so these Hamilton cycles do not use all edges inside the cores.

\begin{lemma}[Csaba, K\"uhn, Lo, Osthus and Treglown~{\cite[Lemma~2.5.4]{cklot2016}}]
\label{lem:fh-approximate-decomposition}
Let $n,K,m\in\mathbb N$, where $K$ is odd, and suppose that $0<1/n\ll\varepsilon_0\ll1/K\ll\omega\ll1$ and $0\le\mu\ll1$.
Let $G$ be a graph on $n$ vertices, let $\mathcal P$ be a $(K,m,\varepsilon_0)$-partition of $V(G)$, and let $\mathcal J$ be a family of pairwise edge-disjoint HES with parameter $\varepsilon_0$ in $G$. Suppose that the following hold.
\begin{enumerate}[label=\textup{(E\arabic*)}]
    \item\label{fh:ad-degrees} $d_G(v,X_i)=(1-4\mu\pm4/K)m$ for every $X\in\{A,B\}$, $v\in X$ and $i\in[K]$.
    \item\label{fh:ad-number} $|\mathcal J|\le(1/4-\mu-\omega)n$.
    \item\label{fh:ad-localized} $\mathcal J$ has a partition into families $\mathcal J_{ij}$, for $i,j\in[K]$, each consisting of $|\mathcal J|/K^2$ systems that are $(i,j)$-localized with respect to $\mathcal P$.
\end{enumerate}
Then $G$ contains pairwise edge-disjoint Hamilton cycles
$\{ C_J : J \in \mathcal{J} \}$ such that $J\subseteq C_J$ for each $J \in \mathcal{J}$.
\end{lemma}

\subsection{Removing the edges inside \texorpdfstring{$A_0$}{A\_0} and \texorpdfstring{$B_0$}{B\_0}}

Lemma~\ref{lem:nearhalf-allocation} assumes that the edges inside $A_0$ and inside $B_0$ have already been removed, so we first cover them by a small number of Hamilton cycles.
The following lemma replaces~\cite[Lemma~2.6.3]{cklot2016}, which assumes $D\ge n-2\lfloor n/4\rfloor-1$.

\begin{lemma}\label{lem:fh-cleaning}
Let $0 < 1/n \ll \varepsilon_0 \ll 1$, and let $D\in\mathbb{N}$ and $s \in 2\mathbb{N}$ satisfy $D \geq 5n/12$ and $5\varepsilon_0 n\le s\le10\varepsilon_0 n$.

Let $L$ be a $D$-regular graph on $n$ vertices, and let $(L,A,A_0,B,B_0)$ be an
$(\varepsilon_0,1)$-framework.

Suppose that $e_L(A',B')\ge D$ and $\Delta(L[A',B'])\le D/2$, and let $w_1,w_2$ be distinct vertices of largest and second-largest crossing degree in $L$, respectively, chosen arbitrarily among ties. Assume that
\begin{equation}\label{eqn:w1w2_bound}
 w_1w_2\in E(L[A'])\cup E(L[B'])
 \quad\Longrightarrow\quad d^\times_L(w_2)\le D/2-1.
\end{equation}
Then there is an $s$-regular spanning subgraph $R_0\subseteq L$
with a decomposition into $s/2$ Hamilton cycles such that the following hold.
\begin{enumerate}[label=\textup{(C\arabic*)}]
    \item\label{eq:fh-clean-internal}
    $L[A_0]\cup L[B_0]\subseteq R_0$.

    \item\label{eq:fh-clean-cut}
    $e_{R_0}(A',B')=s$.

    \item\label{eq:fh-clean-caps}
    $d^\times_{L-R_0}(w_i) \leq (D-s)/2$ for $i \in \{1,2 \}$.
\end{enumerate}
\end{lemma}

By~\ref{eq:fh-clean-caps}, after the removal of $R_0$, $w_1$ and $w_2$ have at most as many crossing edges as there are Hamilton cycles still to be found (Figure~\ref{fig:fh-hub}).
We prove Lemma~\ref{lem:fh-cleaning} in Appendix~\ref{app:cleaning}.

\subsection{Decomposing the edges outside the cores}

In the next lemma, we decompose the remaining edges outside the cores into HES. We apply it twice in the proof of Lemma~\ref{lem:nearhalf-regular-decomposition}, with the same regular graph but with different deleted subgraphs and cluster partitions.
The lemma distinguishes two cases according to the following definition from~\cite[Section~2.7.1]{cklot2016}.

\begin{definition}[Critical graphs]\label{def:fh-critical}
Let $G$ be a graph with $V(G) = A' \dot\cup B'$, and let $D \in \mathbb{N}$.
We say that $G$ is~\emph{critical with respect to $A',B',D$} if $\Delta(G[A',B']) \geq 11D/40$ and every subgraph $G' \subseteq G[A',B']$ with $\Delta(G') \leq 11D/40$ has at most $41D/40$ edges.
\end{definition}

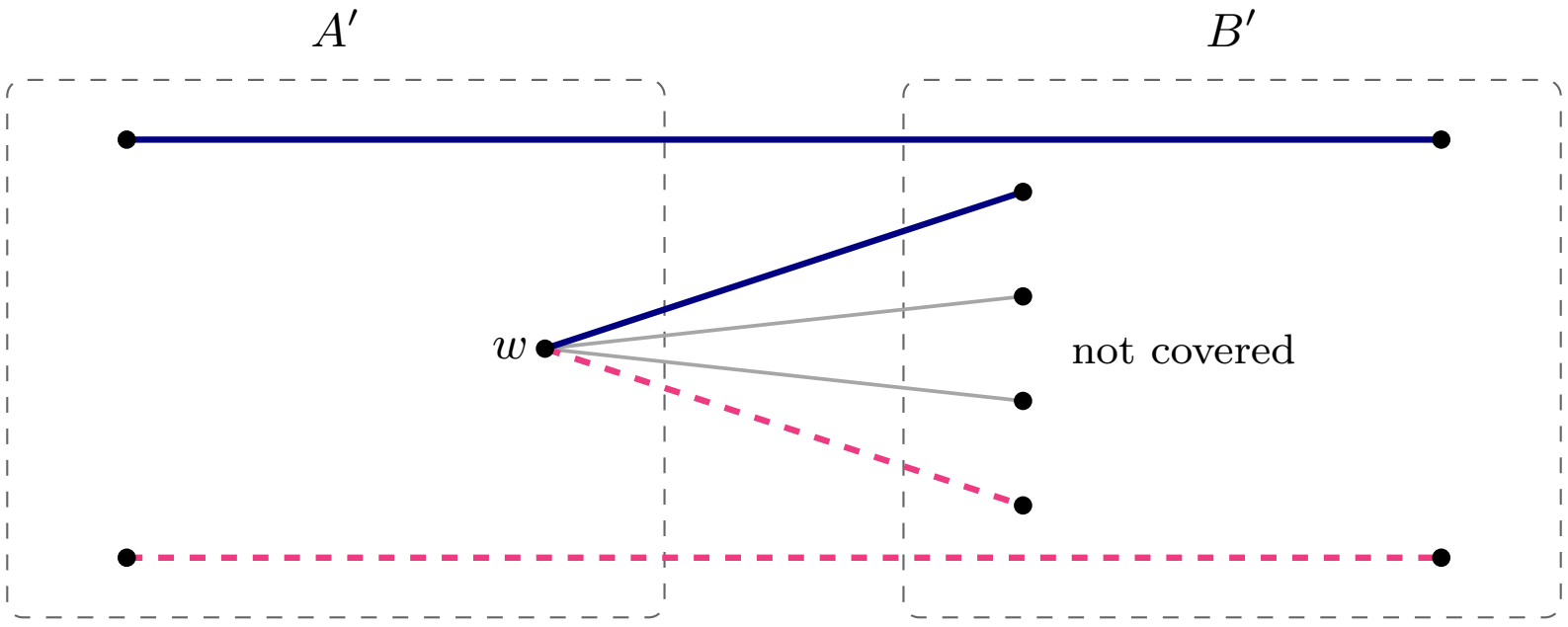
\begin{figure}[tbp]
\centering
\begin{tikzpicture}[x=1cm,y=1cm,font=\small]
\tikzset{
  hub/one/.style={draw=darkblue,line width=1.2pt},
  hub/two/.style={draw=cerisepink,dashed,line width=1.2pt},
  hub/left/.style={draw=black!35,line width=.7pt}
}
  \draw[fhfig/shore] (0,0) rectangle (4.4,3.6);
  \draw[fhfig/shore] (6.0,0) rectangle (10.4,3.6);
  \node at (2.2,3.95) {$A'$};
  \node at (8.2,3.95) {$B'$};
  \coordinate (w) at (3.6,1.8);
  \foreach \i/\y in {1/0.75,2/1.45,3/2.15,4/2.85} {\coordinate (v\i) at (6.8,\y);}
  \coordinate (p1) at (0.8,3.2);
  \coordinate (q1) at (9.6,3.2);
  \coordinate (p2) at (0.8,0.4);
  \coordinate (q2) at (9.6,0.4);
  \draw[hub/left] (w)--(v2);
  \draw[hub/left] (w)--(v3);
  \draw[hub/one] (w)--(v4);
  \draw[hub/one] (p1)--(q1);
  \draw[hub/two] (w)--(v1);
  \draw[hub/two] (p2)--(q2);
  \foreach \p in {w,v1,v2,v3,v4,p1,q1,p2,q2} {\node[fhfig/vertex] at (\p) {};}
  \node[anchor=east,inner sep=3pt] at (w) {$w$};
  \node[fhfig/note,anchor=west] at (7.0,1.8) {not covered};
\end{tikzpicture}
\caption{A vertex $w$ of large crossing degree; only crossing edges are drawn. A Hamilton cycle with only two crossing edges uses at most one of them at $w$. If the two cycles still to be found have only two crossing edges each (solid and dashed), the two grey crossing edges at $w$ remain uncovered.}
\label{fig:fh-hub}
\end{figure}

Roughly speaking, $G$ is critical if some vertex has large crossing degree and, apart from the edges at a small number of vertices of large crossing degree, there are at most about $D$ crossing edges. Figure~\ref{fig:fh-hub} shows why a vertex of large crossing degree needs care in this case, and~\ref{eq:nearhalf-allocation-caps} below bounds the crossing degrees of $w_1$ and $w_2$ by the number $(D-s)/2$ of HES in the decomposition.

\begin{lemma}\label{lem:nearhalf-allocation}
Suppose that $0<1/n\ll\varepsilon_0\ll\varepsilon\ll\lambda,1/K,\sigma\ll 1$.
Let $G$ be a $D$-regular graph on $n$ vertices, where $D\ge n/3$, and let $\mathcal P$ be a $(K,m,\varepsilon_0)$-partition of $V(G)$.
Let $s$ be an integer with $0\le s\le\sigma D$, let $G_0\subseteq G$, and let $G^\diamond:=G-G[A]-G[B]-G_0$ be the graph of the edges of $G-G_0$ outside the cores.
Let $w_1$ and $w_2$ be distinct vertices of largest and second-largest crossing degree in $G$, chosen arbitrarily among ties.
Suppose that the following hold.
\begin{enumerate}[label=\textup{(G\arabic*)}]
    \item\label{fh:alloc-cut} $D\le e_G(A',B')\le\varepsilon_0n^2$ and $\Delta(G[A',B'])\le D/2$.
    \item\label{fh:alloc-deleted} $G[A_0]\cup G[B_0]\subseteq G_0$, $d_{G_0}(v)=s$ for all $v \in V_0$, and $e_{G_0}(A',B')\le s$.
    \item\label{fh:alloc-scheme} $(G^\diamond,\mathcal P)$ is a $(K,m,\varepsilon_0,\varepsilon)$-exceptional scheme, and $e_{G^\diamond}(A',B')$ is even.
    \item\label{fh:alloc-divisible} $(D-s)/(400K^2)$ and $\lambda n/K^2$ are integers.
    \item\label{eq:nearhalf-allocation-caps} If $G$ is critical with respect to $A',B',D$, then $d^\times_{G^\diamond}(w_1),d^\times_{G^\diamond}(w_2)\le(D-s)/2$.
\end{enumerate}
Then $G^\diamond$ has a decomposition into HES with parameter $\varepsilon_0$, partitioned into families $\mathcal J_0$ and $\mathcal J_{ij}$ for $i,j\in[K]$, such that the following hold.
\begin{enumerate}[label=\textup{(\roman*)}]
    \item\label{fh:alloc-sizes} $|\mathcal J_0|=\lambda n$ and $|\mathcal J_{ij}|=(D-s-2\lambda n)/(2K^2)$, and every member of $\mathcal J_{ij}$ is $(i,j)$-localized.
    \item\label{fh:alloc-two} Each $\mathcal J_{ij}$ has a subfamily $\mathcal Q_{ij}$ of size $\lambda n/K^2$ such that $e_J(A',B')=2$ for every $J\in\mathcal Q_{ij}$.
    \item\label{fh:alloc-critical} If $G$ is critical, then every $J\in\mathcal Q_{ij}$ satisfies $d^\times_J(w)=1$ for each $w \in \{w_1 , w_2 \}$ with $d^\times_G(w)\ge 11D/40$.
\end{enumerate}
\end{lemma}
\begin{proof}
Suppose first that $G$ is not critical. We have $D\ge n/3$,
$(D-s)/(2K^2)\in\mathbb N$, and $s/n\le\sigma$, which is
sufficiently small. Thus, applying~\cite[Lemma~2.7.3]{cklot2016} with
$s/n$ in place of its parameter $\phi$, we obtain a decomposition of $G^\diamond$ into $(D-s)/2$ HES with parameter $\varepsilon_0$. For every $(i,j)$, we can choose $(D-s-2\lambda n)/(2K^2)$ of them which are $(i,j)$-localized, including $\lambda n/K^2$ with $e_J(A',B')=2$.
Each HES is $(i,j)$-localized for at most one pair $(i,j)$, as it has vertices in both $A$ and $B$ by (H3). Hence these systems form the families $\mathcal J_{ij}$ and $\mathcal Q_{ij}$, and the remaining $\lambda n$ systems form $\mathcal J_0$.

Suppose now that $G$ is critical. The corresponding result for critical graphs is~\cite[Lemma~2.7.4]{cklot2016}, which assumes $D\ge n-2\lfloor n/4\rfloor-1$, while we assume only $D\ge n/3$. We prove this case in Appendix~\ref{sec:critical-allocation}.
\end{proof}

\subsection{A robustly decomposable graph}
In this subsection, we construct the graph $R$, which absorbs the regular graphs left inside the cores and plays the role of the robustly decomposable graphs in~\cite{cklot2016}.
To construct $R$, we use the HES with exactly two crossing edges provided by Lemma~\ref{lem:nearhalf-allocation} and an undirected version of the robust decomposition lemma given by Csaba, K\"uhn, Lo, Osthus and Treglown~\cite{cklot2016} (Corollary~\ref{cor:fh-robust-decomposition}).

Let $\mathcal P$ be a $(K,m,\varepsilon_0)$-partition, and let $\ell\in\mathbb N$ divide $m$. Partitioning each cluster $A_i$ into sets $A_{i,1},\ldots,A_{i,\ell}$ of size $m/\ell$, and each cluster $B_i$ into sets $B_{i,1},\ldots,B_{i,\ell}$ of size $m/\ell$, we obtain a $(K\ell,m/\ell,\varepsilon_0)$-partition $\mathcal P'$ with parts $A_0$, $B_0$, $A_{i,h}$ and $B_{i,h}$, which we call an~\emph{$\ell$-refinement} of $\mathcal P$.

We prove the following lemma in Appendix~\ref{sec:reservoir-proof}.

\begin{lemma}\label{lem:fh-reservoir-from-pool}
Suppose that $0<1/m\ll\varepsilon_0,\varepsilon\ll\gamma \ll 1/K \ll 1/\ell \ll \beta\ll1/g \ll 1$, and let $K,\ell,g,m,a,p$ be positive integers with $g \geq 2$.
Let $\mathcal P$ be a $(K,m,\varepsilon_0)$-partition of a vertex set $V$, let $\mathcal P'$ be an $\ell$-refinement of $\mathcal P$, with clusters $A_{i,h},B_{i,h}$, and let $U$ be a graph. For every $(i,h),(j,h')\in[K]\times[\ell]$, let $\mathcal Q_{(i,h),(j,h')}$ be a family of $p$ HES with parameter $\varepsilon_0$.
Suppose that the following hold.
\begin{enumerate}[label=\textup{(T\arabic*)}]
    \item\label{fh:res-numbers} $42g(g-1)\,\ell!\mid K$, $4g\mid m$, $a\le\gamma m$ and $K\ell^2p\ge2\beta m$.
    \item\label{fh:res-scheme} $(U,\mathcal P')$ is a $(K\ell,m/\ell,\varepsilon_0,\varepsilon)$-scheme.
    \item\label{fh:res-systems} Every system in $\mathcal Q_{(i,h),(j,h')}$ has all its vertices in $V_0\cup A_{i,h}\cup B_{j,h'}$ and exactly two crossing edges, and all these systems are pairwise edge-disjoint.
\end{enumerate}
Then for some even integer $b\le 80\beta m$ with $a\mid b$, there is a spanning graph $R$ on $V$, contained in the union of $U$ and the given systems, such that the following hold.

\begin{enumerate}[label=\textup{(\roman*)}]
    \item $e_R(A',B')=b$, $d_R(v) = b$ for all $v \in V_0$, and $d_R(u)=b-2a$ for all $u \in A \cup B$.

    \item For any $2a$-regular graphs $H_A$ on $A$ and $H_B$ on $B$ whose union is edge-disjoint from $R$, the graph $R\cup H_A\cup H_B$ has a decomposition into $b/2$ Hamilton cycles.

    \item $d^\times_R(v)=b/2$ for every vertex $v$ such that $d^\times_J(v)=1$ for all the given systems $J$.
\end{enumerate}
\end{lemma}

We use~(iii) only in the critical case, to check the assumption~\ref{eq:nearhalf-allocation-caps} in the second application of Lemma~\ref{lem:nearhalf-allocation} (Step~4 of the proof of Lemma~\ref{lem:nearhalf-regular-decomposition}).

\subsection{Choosing the framework}\label{subsec:nh-framework}

In the two-cliques case, we first choose the cores and the exceptional sets and, if $r$ is odd, a perfect matching whose removal leaves an even-regular graph to which Lemma~\ref{lem:fh-cleaning} applies.

\begin{lemma}\label{lem:nh-framework}
Let $K_0\in\mathbb N$ and $0<1/n\ll\eta\ll\varepsilon_0\ll1/K_0$. Let $F$ be an $(r-1)$-edge-connected $r$-regular graph on $n$ vertices, where $r\ge(1/2-\eta)n$, and let $D:=2\lfloor r/2\rfloor$. Suppose that some $V_1\subseteq V(F)$ with $|V_1|=\lfloor n/2\rfloor$ satisfies $e_F(V_1,V(F)\setminus V_1)\le\varepsilon_0^3 n^2$.
Then there are a partition $V(F)=A\cup A_0\cup B\cup B_0$, distinct vertices $w_1,w_2$, and a matching $M$ of $F$, empty if $r$ is even and perfect if $r$ is odd, such that $L:=F-M$ satisfies the following.
\begin{enumerate}[label=\textup{(\roman*)}]
    \item\label{nh-fw:framework} $L$ is $D$-regular, and $(L,A,A_0,B,B_0)$ is an $(\varepsilon_0,K_0)$-framework.
    \item\label{nh-fw:cut} $D\le e_L(A',B')\le\varepsilon_0^3n^2$ and $\Delta(L[A',B'])\le D/2$.
    \item\label{nh-fw:top} $w_1$ and $w_2$ are vertices of largest and second-largest crossing degree in $L$, and $d^\times_L(w_2)\le D/2-1$ if $w_1w_2\in E(L[A'])\cup E(L[B'])$.
\end{enumerate}
\end{lemma}

\begin{proof}
We first bound the crossing degrees by choosing a cut that cannot be improved by moving one vertex, or two adjacent vertices, to the other part.
Among all partitions $V(F)=A'\dot\cup B'$ with $|A'|,|B'|\ge n/3$, choose one minimizing $c:=e_F(A',B')$.
We have $c\ge r-1$ since $F$ is $(r-1)$-edge-connected, and $c\le\varepsilon_0^3 n^2$ by the choice of $V_1$.

Let $u:=\min\{|A'|,|B'|\}$.
By~\eqref{eqn:cut_identity}, $u(r-u+1)\le c$, and $u\ge n/3$ yields
\begin{equation*}
    u\ge r+1-3\varepsilon_0^3 n,\qquad \bigl||A'|-|B'|\bigr|\le(2\eta+6\varepsilon_0^3)n.
\end{equation*}

In particular, $u>n/3+2$. If we move one or two vertices to the opposite part, then both parts still have at least $n/3$ vertices.
Moving a vertex $v$ changes the number of crossing edges by $r-2d^\times_F(v)$, while moving adjacent vertices $x,y$ in the same part changes it by $2r-2d^\times_F(x)-2d^\times_F(y)-2$, as the edge $xy$ stays inside a part.
Both changes are nonnegative by the choice of the partition. Thus
\begin{equation}\label{eq:two-cliques-local-minimum}
\begin{aligned}
    d^\times_F(v)&\le\lfloor r/2\rfloor &&\text{for every }v\in V(F),\\
    d^\times_F(x)+d^\times_F(y)&\le r-1 &&\text{if }xy\in E(F[A'])\cup E(F[B']).
\end{aligned}
\end{equation}

Next we choose two cores of equal size divisible by $K_0$ that avoid all vertices of large crossing degree.
Let $Z:=\{v:d^\times_F(v)\ge\varepsilon_0n\}$.
Since the sum of all crossing degrees is $2c$, we have $|Z|\le2\varepsilon_0^2n$.
Let $N$ be the largest multiple of $K_0$ not exceeding $\min\{|A'\setminus Z|,|B'\setminus Z|\}$.
Choose $A\subseteq A'\setminus Z$ and $B\subseteq B'\setminus Z$ with $|A|=|B|=N$, and let
\begin{equation*}
    A_0:=A'\setminus A,\qquad B_0:=B'\setminus B, \qquad V_0:=A_0\cup B_0.
\end{equation*}

Interchanging the parts if necessary, we may assume that $|A_0|\ge|B_0|$.
We have $N\ge u-|Z|-K_0$ by the definition of $N$, and hence
\begin{equation*}
    |V_0|=n-2N \le\bigl||A'|-|B'|\bigr|+2|Z|+2K_0 \le(2\eta+6\varepsilon_0^3+4\varepsilon_0^2)n+2K_0 \le\varepsilon_0n.
\end{equation*}
In particular, $N=(n-|V_0|)/2\ge n/3$.

Every vertex of $A\cup B$ has crossing degree less than $\varepsilon_0n$. Since $c\le\varepsilon_0^3 n^2\le\varepsilon_0n^2$, the tuple $(F,A,A_0,B,B_0)$ is an $(\varepsilon_0,K_0)$-framework.
Fix distinct vertices $w_1,w_2$ of largest and second-largest crossing degree in $F$, respectively, choosing arbitrarily among ties.

Finally, we choose a matching $M$ such that Lemma~\ref{lem:fh-cleaning} applies to $F-M$.
If $r$ is even, let $M:=\varnothing$, so that $D=r$.
Since $c$ is even by~\eqref{eqn:cut_identity}, the bound $c\ge r-1$ implies $c\ge r=D$. If $w_1w_2\in E(F[A'])\cup E(F[B'])$, then~\eqref{eq:two-cliques-local-minimum} gives $2d^\times_F(w_2)\le r-1$, and therefore $d^\times_F(w_2)\le D/2-1$.

Now suppose that $r$ is odd, so that $D=r-1$.

\begin{claim}
$F$ has a perfect matching $M$ that contains the edge $w_1w_2$ if $w_1w_2\in E(F[A'])\cup E(F[B'])$. The matching uses at most one crossing edge, and any such edge avoids $w_1$ and $w_2$.
\end{claim}
\claimproof
Let $M_0$ consist of the edge $w_1w_2$ if $w_1w_2\in E(F[A'])\cup E(F[B'])$, and let $M_0$ be empty otherwise.
Since $F$ is odd-regular, $n$ is even, so $|A'|$ and $|B'|$ have the same parity.

If both $|A'|$ and $|B'|$ are odd, then $c$ is odd by~\eqref{eqn:cut_identity}, and hence $c\ge r$.
In this case, since $r$ is odd, the first inequality in~\eqref{eq:two-cliques-local-minimum} gives $d^\times_F(w_1),d^\times_F(w_2)\le(r-1)/2$.
Thus $d^\times_F(w_1)+d^\times_F(w_2)\le r-1<c$, so there is a crossing edge incident to neither $w_1$ nor $w_2$.
We add one such edge to $M_0$.
If both $|A'|$ and $|B'|$ are even, we leave $M_0$ unchanged.
In either case, $M_0$ is a matching with at most two edges and
\begin{equation}\label{eq:two-cliques-prescribed-matching}
    e_{M_0}(A',B')\equiv|A'|\pmod2,\qquad c-e_{M_0}(A',B')\ge r-1=D.
\end{equation}

We extend $M_0$ to a perfect matching by adding edges within the parts $A'$ and $B'$.
By~\eqref{eq:two-cliques-local-minimum}, every vertex of $A_0$ not covered by $M_0$ has at least $(r+1)/2-|V_0|$ neighbors in $A$, and the analogous bound holds for vertices of $B_0$ and their neighbors in $B$.
We match these exceptional vertices greedily to distinct uncovered vertices of their respective cores.
At each step, at most $|V_0|+4$ core vertices are already covered, and $(r+1)/2-2|V_0|-4>0$, so we can always find a suitable edge.

Let $A^*$ and $B^*$ be the sets of uncovered vertices in $A$ and in $B$. Both $|A^*|$ and $|B^*|$ are even. Indeed, by~\eqref{eq:two-cliques-prescribed-matching}, $M_0$ leaves an even number of uncovered vertices in each part, every subsequently chosen edge covers two vertices in the same part, and all exceptional vertices are now covered.
A vertex of $A$ has at most $\varepsilon_0n$ neighbors in $B'$ and at most $|V_0|$ neighbors in $A_0$. Similarly, a vertex of $B$ has at most $\varepsilon_0n$ neighbors in $A'$ and at most $|V_0|$ neighbors in $B_0$. Since at most $|V_0|+4$ core vertices have been covered,
\begin{equation*}
    \delta(F[A^*]),\delta(F[B^*]) \ge r-\varepsilon_0n-2|V_0|-4 > n/4\ge\max\{|A^*|,|B^*|\}/2.
\end{equation*}

Both $A^*$ and $B^*$ have at least $N-|V_0|-4\ge3$ vertices.
Dirac's theorem therefore yields a Hamilton cycle in each of $F[A^*]$ and $F[B^*]$.
As both graphs have even order, these cycles contain perfect matchings. Together with the edges already chosen, they form a perfect matching $M$ of $F$.
The only possible crossing edge of $M$ is the edge added to $M_0$, which is incident to neither $w_1$ nor $w_2$.
\endclaimproof

In both parity cases, let $L:=F-M$.
Then $L$ is $D$-regular, and $(L,A,A_0,B,B_0)$ is an $(\varepsilon_0,K_0)$-framework, which proves~\ref{nh-fw:framework}.
For~\ref{nh-fw:cut}, we have $e_L(A',B')\le c\le\varepsilon_0^3n^2$. Moreover, $e_L(A',B')\ge D$, by $c\ge D$ if $r$ is even and by~\eqref{eq:two-cliques-prescribed-matching} if $r$ is odd, as $M_0$ contains every crossing edge of $M$. As $\lfloor r/2\rfloor=D/2$, the first inequality in~\eqref{eq:two-cliques-local-minimum} gives $\Delta(L[A',B'])\le D/2$.
For~\ref{nh-fw:top}, removing $M$ leaves the crossing degrees of $w_1,w_2$ unchanged and can only decrease those of the other vertices, so $w_1,w_2$ still have largest and second-largest crossing degree in $L$.
For even $r$, the bound on $d^\times_L(w_2)$ is the bound $d^\times_F(w_2)\le D/2-1$ shown above, since $L=F$. For odd $r$, it holds vacuously, since any edge $w_1w_2$ within one of the parts $A'$ and $B'$ belongs to $M$ and is absent from $L$.
\end{proof}

\subsection{Proof of Lemma~\ref{lem:nearhalf-regular-decomposition}}\label{subsec:nearhalf-proof}

After choosing the constants, we first deal with alternatives~\textup{(i)} and~\textup{(iii)} of Theorem~\ref{thm:trichotomy}, where $F$ is almost bipartite or a robust expander, and then with alternative~\textup{(ii)}, the two-cliques case. In this case, we choose a framework by Lemma~\ref{lem:nh-framework} and then follow Steps~1--6, which Figure~\ref{fig:nh-proof-overview} shows.

\begin{proof}
Let $\zeta>0$ be the constant from Theorem~\ref{thm:almost_bipartite_ham_decomp}, and choose $\tau>0$ sufficiently small for Lemma~\ref{lem:odd_reduction}.
Choose $k,t,\ell,g\in\mathbb N$ and positive constants such that
\begin{equation}\label{eq:nh-constant-hierarchy}
0<1/n\ll\eta\ll\nu\ll\varepsilon_0\ll\varepsilon\ll1/t\ll\gamma\ll1/k\ll1/\ell\ll\beta\ll1/g\ll\tau,\zeta,1.
\end{equation}

Here $k$ and $\ell$ determine the clusters in Steps~2 and~3, and $t$ the clusters in Steps~4 and~5.
The constant $\beta$ bounds the degrees of $R_0$ and of $R$ through $s+b\le\beta D$, $\gamma$ determines the integer $a$ of $R$, and $\nu$, $\tau$ and $\zeta$ are used only for Theorem~\ref{thm:trichotomy} and its alternatives~\textup{(i)} and~\textup{(iii)}.
We choose $k$ to be a multiple of $42g(g-1)\,\ell!$, as Lemma~\ref{lem:fh-reservoir-from-pool} requires, and $t$ to be odd, as Lemma~\ref{lem:fh-approximate-decomposition} requires. Let $K_0:=4gk\ell t$.
We choose $\varepsilon$ and $\varepsilon_0$ so that Lemma~\ref{lem:nearhalf-allocation} applies with $\sigma=\beta$, with $(K,\lambda)=(k\ell,\lambda_1)$ for every $\lambda_1$ between $\beta$ and $2\beta$, and with $(K,\lambda)=(t,\lambda_2)$ for every $\lambda_2$ between $1/(100t^2)$ and $1/(50t^2)$.

Let $F$ be an $(r-1)$-edge-connected $r$-regular graph on $n$ vertices, where $r\ge(1/2-\eta)n$, and let $D:=2\lfloor r/2\rfloor$. Then $D$ is even and $D\ge(1/2-2\eta)n$.
We apply Theorem~\ref{thm:trichotomy} to $F$ with $\eta$ and $\varepsilon_0^3$ in place of $\kappa$ and $\varepsilon$, respectively. Then one of alternatives~\textup{(i)}--\textup{(iii)} holds.

Suppose first that alternative~\textup{(i)} holds. Choose $V_1\subseteq V(F)$ with $|V_1|=\lfloor n/2\rfloor$ and $e_F(V_1)\le\varepsilon_0^3 n^2$, and let $V_2:=V(F)\setminus V_1$.
If $r$ is even, let $M:=\varnothing$. If $r$ is odd, then $F$ has a perfect matching $M$ by Lemma~\ref{lem:no_pm}, since $r+2>n/3$.
In either case, let $L:=F-M$.
Then $L$ is $D$-regular. Moreover,
\begin{equation*}
    e_L(V_1)\le\varepsilon_0^3 n^2,\qquad
    e_L(V_2)\le e_F(V_2) \overset{\eqref{eqn:cut_identity}}{=} e_F(V_1)+(|V_2|-|V_1|)r/2 \le \varepsilon_0^3 n^2+n/2.
\end{equation*}
Since $\eta,\varepsilon_0,1/n\ll\zeta$, we have $D\ge(1/2-\zeta)n$ and $e_L(V_1),e_L(V_2)\le\zeta n^2$.
By Theorem~\ref{thm:almost_bipartite_ham_decomp}, $L$ has a Hamilton decomposition, and together with $M$ when $r$ is odd, this is the required decomposition of $F$.

Suppose next that alternative~\textup{(iii)} holds, so that $F$ is a robust $(\nu,\tau)$-expander.
Since $r\ge n/5$, we obtain the required decomposition of $F$ by Lemma~\ref{lem:odd_reduction}.

Therefore, it remains to consider alternative~\textup{(ii)}, the two-cliques case.
In this case, there is a set $V_1\subseteq V(F)$ such that $|V_1|=\lfloor n/2\rfloor$ and $e_F(V_1,V(F)\setminus V_1)\le\varepsilon_0^3 n^2$.
By~\eqref{eq:nh-constant-hierarchy} and the choice of $K_0$, we can apply Lemma~\ref{lem:nh-framework}, and we obtain a partition $V(F)=A\cup A_0\cup B\cup B_0$, vertices $w_1,w_2$ and a matching $M$ satisfying~\ref{nh-fw:framework}--\ref{nh-fw:top} for $L:=F-M$.
Let $N:=|A|=|B|$. As $|V_0|\le\varepsilon_0n$, we have $N=(n-|V_0|)/2\ge n/3$.
It remains to construct a Hamilton decomposition of $L$.
Throughout the construction, the sets $A,A_0,B,B_0$ and the vertices $w_1,w_2$ remain fixed.

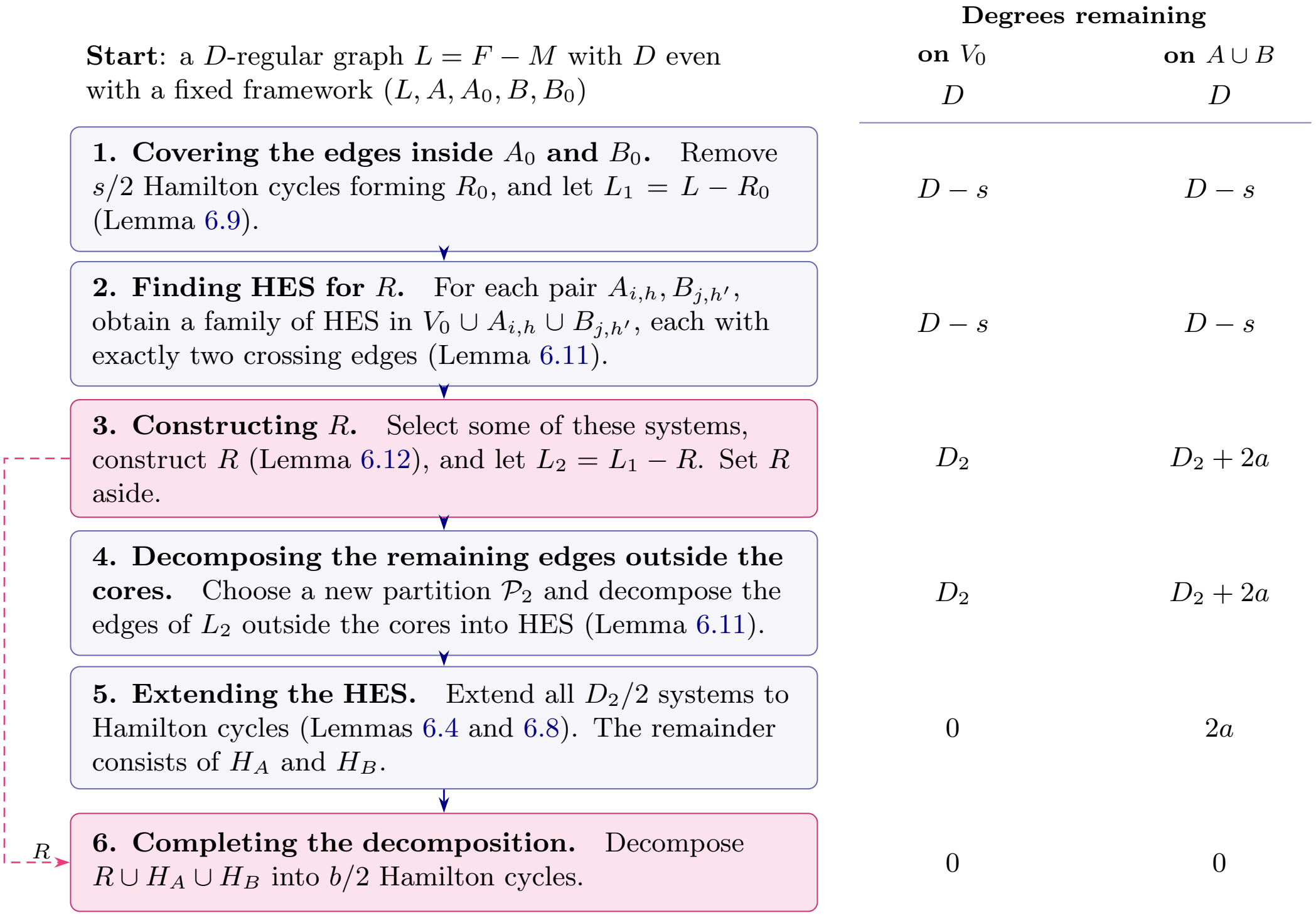
\begin{figure}[htbp]
\centering
\resizebox{0.85\textwidth}{!}{%
\begin{tikzpicture}[x=1cm,y=1cm]
\tikzset{
  nh/step/.style={
    fhfig/box,
    text width=8.05cm,minimum height=1.12cm,
    inner xsep=7pt,inner ysep=5pt,
    align=left,font=\small
  },
  nh/emph/.style={nh/step,fhfig/reservoir},
  nh/arrow/.style={fhfig/arrow},
  nh/number/.style={font=\small},
  nh/header/.style={font=\footnotesize\bfseries}
}

\node[anchor=west,align=left,font=\small]
  at (.06,0.4) {
  {\bf Start}: a $D$-regular graph $L=F-M$ with $D$ even\\
  with a fixed framework $(L,A,A_0,B,B_0)$
};
\node[nh/header] at (11.6,1.07)
  {Degrees remaining};
\node[nh/header] at (10.1,.64) {on $V_0$};
\node[nh/header] at (13.15,.64) {on $A\cup B$};

\node[nh/number] at (10.1,.18) {$D$};
\node[nh/number] at (13.15,.18) {$D$};
\draw[darkblue!50,line width=.4pt]
  (9.03,-.14)--(14.2,-.14);

\node[nh/step] (n1) at (4.28,-.90) {
  \textbf{1. Covering the edges inside $A_0$ and $B_0$.}\quad
  Remove $s/2$ Hamilton cycles forming $R_0$,
  and let $L_1=L-R_0$ (Lemma~\ref{lem:fh-cleaning}).
};

\node[nh/step] (n2) at (4.28,-2.44) {
  \textbf{2. Finding HES for $R$.}\quad
  For each pair $A_{i,h},B_{j,h'}$, obtain
  a family of HES in $V_0\cup A_{i,h}\cup B_{j,h'}$,
  each with exactly two crossing edges
  (Lemma~\ref{lem:nearhalf-allocation}).
};

\node[nh/emph] (n3) at (4.28,-3.98) {
  \textbf{3. Constructing $R$.}\quad
  Select some of these systems, construct $R$ (Lemma~\ref{lem:fh-reservoir-from-pool}),
  and let $L_2=L_1-R$. Set $R$ aside.
};

\node[nh/step] (n4) at (4.28,-5.52) {
  \textbf{4. Decomposing the remaining edges outside the cores.}\quad
  Choose a new partition $\mathcal P_2$ and decompose
  the edges of $L_2$ outside the cores into HES (Lemma~\ref{lem:nearhalf-allocation}).
};

\node[nh/step] (n5) at (4.28,-7.06) {
  \textbf{5. Extending the HES.}\quad
  Extend all $D_2/2$ systems to Hamilton cycles (Lemmas~\ref{lem:fh-hamilton-extension} and~\ref{lem:fh-approximate-decomposition}).
  The remainder consists of $H_A$ and $H_B$.
};

\node[nh/emph] (n6) at (4.28,-8.60) {
  \textbf{6. Completing the decomposition.}\quad
  Decompose $R\cup H_A\cup H_B$ into $b/2$
  Hamilton cycles.
};

\foreach \from/\to in {n1/n2,n2/n3,n3/n4,n4/n5}{
    \draw[nh/arrow] (\from.south)--(\to.north);
}
\draw[nh/arrow] (n5.south)--(n6.north);

\draw[nh/arrow,densely dashed,draw=cerisepink]
    (n3.west) -- ++(-.75,0)
    |- node[pos=.78,above,sloped,font=\scriptsize,fill=white,inner sep=1pt] {$R$} (n6.west);

\foreach \y/\x/\z in {
  -.90/$D-s$/$D-s$,
  -2.44/$D-s$/$D-s$,
  -3.98/$D_2$/$D_2+2a$,
  -5.52/$D_2$/$D_2+2a$,
  -7.06/$0$/$2a$,
  -8.60/$0$/$0$%
}{
  \node[nh/number] at (10.1,\y) {\x};
  \node[nh/number] at (13.15,\y) {\z};
}

\node[
  anchor=north west,
  text width=14.05cm,
  font=\footnotesize,
  align=left
] at (.08,-9.36) {
  Here $D_2:=D-s-b$. The graph $R$ has degree $b$ at every vertex of $V_0$ and degree $b-2a$ at every vertex of $A\cup B$.
  The degrees displayed in Steps~3--5 refer to $L_2=L_1-R$ and the graphs obtained from $L_2$ by removing Hamilton cycles.
  After Step~5, the vertices of $V_0$ have degree zero and $H_A$ and $H_B$ are $2a$-regular, so Step~6 can use them together with $R$ by Lemma~\ref{lem:fh-reservoir-from-pool}~\textup{(ii)}.
  Steps~1, 5 and 6 contribute $s/2$, $D_2/2$ and $b/2$ Hamilton cycles, respectively, giving $D/2$ in total.
};

\end{tikzpicture}%
}
\caption{The steps of the proof of Lemma~\ref{lem:nearhalf-regular-decomposition} in the two-cliques case, with the degrees remaining after each step. The graph $R$ is built in Step~3 and used in Step~6 (dashed arrow).}
\label{fig:nh-proof-overview}
\end{figure}

\smallskip\noindent
\textbf{Step 1: Covering the edges inside $A_0$ and $B_0$.}

Let
\begin{equation*}
    m_1:=N/k\qquad\text{and}\qquad q_0:=400k^2\ell^2t^2.
\end{equation*}
We will choose $s$ with $q_0\mid D-s$, and in Step~3 we will obtain $b$ with $q_0\mid b$. Then $400k^2\ell^2$ divides $D-s$ and $400t^2$ divides $D-s-b$, as the two applications of Lemma~\ref{lem:nearhalf-allocation} require.
We now choose an integer $s$ such that
\begin{equation*}
    s\equiv D\pmod{q_0},\qquad 5\varepsilon_0n\le s\le10\varepsilon_0n.
\end{equation*}
Such a choice is possible since $5\varepsilon_0n\ge q_0$.
Moreover, $s$ is even, since $D$ and $q_0$ are even, and $s\le10\varepsilon_0n\le\beta D$.

We can apply Lemma~\ref{lem:fh-cleaning} with this choice of $s$ by Lemma~\ref{lem:nh-framework}~\ref{nh-fw:framework}--\ref{nh-fw:top} and $D\ge5n/12$.
Let $R_0$ be the resulting $s$-regular spanning subgraph, with its decomposition into $s/2$ Hamilton cycles, and let $L_1:=L-R_0$.
Then $L_1$ is $(D-s)$-regular, has no edge inside $A_0$ or inside $B_0$, and satisfies
\begin{equation}\label{eq:nh-clean-caps}
    d^\times_{L_1}(w_i)\le(D-s)/2\qquad(i=1,2).
\end{equation}
\smallskip\noindent
\textbf{Step 2: Finding HES for $R$.}

In this step, we apply Lemma~\ref{lem:nearhalf-allocation} for the first time and obtain HES with exactly two crossing edges, from which we build $R$.
We discard the other systems, since in Step~4 we again decompose all edges of $L_1$ outside the cores that $R$ does not use.
Since $k\ell\mid K_0$ and $L_1\subseteq L$, the tuple $(L_1,A,A_0,B,B_0)$ is an $(\varepsilon_0,k\ell)$-framework. Moreover,
\begin{equation*}
    \delta(L_1)=D-s \ge(1/2-2\eta-10\varepsilon_0)n\ge(1-25\varepsilon_0)n/2.
\end{equation*}
Applying Lemma~\ref{lem:fh-scheme-construction} to $L_1$ with $K=k\ell$, $\mu=25\varepsilon_0$ and $\varepsilon_1=\varepsilon_2=\varepsilon$, we obtain a $(k\ell,m_1/\ell,\varepsilon_0)$-partition $\mathcal P_1'$.
Let $U:=L_1[A]\cup L_1[B]$. Then the pairs $(U,\mathcal P_1')$ and $(L_1-U,\mathcal P_1')$ are a scheme and an exceptional scheme, both with parameters $(k\ell,m_1/\ell,\varepsilon_0,\varepsilon)$.

Grouping the clusters of $\mathcal P_1'$ in each core into $k$ groups of $\ell$ clusters, we obtain a $(k,m_1,\varepsilon_0)$-partition $\mathcal P_1$ with clusters $A_i,B_i$ such that $\mathcal P_1'$, with clusters $A_{i,h},B_{i,h}$, is an $\ell$-refinement of $\mathcal P_1$.

Choose $\lambda_1$ such that
\begin{equation*}
    \beta\le\lambda_1\le2\beta,\qquad
    p:=\frac{\lambda_1n}{k^2\ell^2}\in\mathbb N.
\end{equation*}
Such a choice is possible since $\beta n/(k^2\ell^2)\ge1$.
We next apply Lemma~\ref{lem:nearhalf-allocation} with $L,R_0,\mathcal P_1'$ playing the roles of $G,G_0,\mathcal P$, respectively, and with $(K,\lambda)=(k\ell,\lambda_1)$.
Here $G^\diamond=L-L[A]-L[B]-R_0=L_1-U$, so $(G^\diamond,\mathcal P_1')$ is an exceptional scheme.
Condition~\ref{fh:alloc-deleted} holds by Lemma~\ref{lem:fh-cleaning}~\ref{eq:fh-clean-internal} and~\ref{eq:fh-clean-cut}, as $R_0$ is $s$-regular.
Conditions~\ref{fh:alloc-cut} and~\ref{eq:nearhalf-allocation-caps} follow from Lemma~\ref{lem:nh-framework}~\ref{nh-fw:cut}, \ref{nh-fw:top} and~\eqref{eq:nh-clean-caps}, and~\ref{fh:alloc-divisible} and $s\le\beta D$ from the choices of $s$ and $\lambda_1$. For~\ref{fh:alloc-scheme}, it remains to note that $e_{L_1-U}(A',B')=e_{L_1}(A',B')$ is even, since $L_1$ is $(D-s)$-regular with $D-s$ even.

Hence, for each pair of clusters $A_{i,h},B_{j,h'}$ of $\mathcal P_1'$, we obtain a family $\mathcal Q_{(i,h),(j,h')}$ of $p$ HES with all their vertices in $V_0\cup A_{i,h}\cup B_{j,h'}$, each with exactly two crossing edges.
All these systems are pairwise edge-disjoint subgraphs of $L_1-U$.
If $L$ is critical with respect to $A',B',D$, then each of these systems $J$ satisfies $d^\times_J(w)=1$ for every $w\in\{w_1,w_2\}$ with $d^\times_L(w)\ge11D/40$ by Lemma~\ref{lem:nearhalf-allocation}~\ref{fh:alloc-critical}.

\smallskip\noindent
\textbf{Step 3: Constructing $R$.}

Let $a\in q_0\mathbb N$ satisfy
\begin{equation}\label{eq:nh-reserve-parameters}
    \gamma m_1/2\le a\le\gamma m_1.
\end{equation}
This interval contains a multiple of $q_0$, since its length is $\gamma m_1/2\ge\gamma n/(6k)\ge q_0$.

We apply Lemma~\ref{lem:fh-reservoir-from-pool} to the graph $U$, the $(k,m_1,\varepsilon_0)$-partition $\mathcal P_1$, its $\ell$-refinement $\mathcal P_1'$, and the families of Step~2, with $(K,m)=(k,m_1)$.
By Step~2, conditions~\ref{fh:res-scheme} and~\ref{fh:res-systems} hold.
The required hierarchy follows from~\eqref{eq:nh-constant-hierarchy}, using $m_1\ge n/(3k)$ to bound $1/m_1$.
In~\ref{fh:res-numbers}, the divisibility conditions hold by the choice of $k$ and since $K_0\mid N$, $a\le\gamma m_1$ holds by~\eqref{eq:nh-reserve-parameters}, and, as $2km_1=2N\le n$,
\begin{equation*}
    k\ell^2p = \lambda_1n/k \ge \beta n/k \ge2\beta m_1.
\end{equation*}

Thus we obtain an even integer $b$ and a spanning graph $R\subseteq L_1$ such that
\begin{equation}\label{eq:nh-reserve-degrees}
    e_R(A',B')=b,\qquad d_R(v)=b \quad (v\in V_0),\qquad d_R(v)=b-2a \quad (v\in A\cup B).
\end{equation}

Since $a$ is a multiple of $q_0$, the lemma yields $q_0\mid a\mid b$.
Moreover, $b\le80\beta m_1\le40\beta n/k$ and $s\le10\varepsilon_0n$.
Since $\varepsilon_0\ll\beta$ and $1/k\ll1$ by~\eqref{eq:nh-constant-hierarchy}, we obtain
\begin{equation}\label{eq:nh-small-deletions}
    s+b \le\beta n / 4 \le \beta D.
\end{equation}
In the critical case, Step~4 requires $d^\times_{L_1-R}(w)\le(D-s-b)/2$ for $w\in\{w_1,w_2\}$, whereas~\eqref{eq:nh-clean-caps} gives only $d^\times_{L_1}(w)\le(D-s)/2$. This is why the systems of Step~2 have crossing degree one at $w$ if $d^\times_L(w)\ge11D/40$: then $R$ has $b/2$ of its $b$ crossing edges at $w$.

\smallskip\noindent
\textbf{Step 4: Decomposing the remaining edges outside the cores.}

Let $L_2:=L_1-R$, $D_2:=D-s-b$, and $L_2^\diamond:=L_2-L_2[A]-L_2[B]$.
Since $L_1$ is $(D-s)$-regular, \eqref{eq:nh-reserve-degrees} implies that every vertex of $V_0$ has degree $D_2$ in $L_2$ and every vertex of $A\cup B$ has degree $D_2+2a$.

We decompose $L_2^\diamond$ into HES by a second application of Lemma~\ref{lem:nearhalf-allocation}, for which we first choose a new partition of $A$ and $B$. In Step~5 we apply Lemma~\ref{lem:fh-approximate-decomposition} with $\omega=\gamma/(6k)$, and for this we need an odd number $K$ of clusters in each core with $1/K\ll\omega$. Neither $\mathcal P_1$ nor $\mathcal P_1'$ has this property, since $k$ is a multiple of $42g(g-1)\,\ell!$ and hence even. By~\eqref{eq:nh-small-deletions},
\begin{equation}\label{eq:nh-residual-minimum-degree}
    \delta(L_2)\ge D_2=D-s-b \ge(1/2-2\eta-\beta/4)n\ge(1-\beta)n/2.
\end{equation}
Since $L_2\subseteq L$ and $t\mid K_0$, the tuple $(L_2,A,A_0,B,B_0)$ is an $(\varepsilon_0,t)$-framework, and $|A|=|B|=tm_2$ for $m_2:=N/t$.
Since $\beta\ll1/g$ by~\eqref{eq:nh-constant-hierarchy}, Lemma~\ref{lem:fh-scheme-construction}, applied to $L_2$ with $(K,\mu,\varepsilon_1,\varepsilon_2)=(t,\beta,\varepsilon,1/g)$, yields a $(t,m_2,\varepsilon_0)$-partition $\mathcal P_2$ for which $(L_2^\diamond,\mathcal P_2)$ is a $(t,m_2,\varepsilon_0,\varepsilon)$-exceptional scheme.
The partition also satisfies~\eqref{eq:fh-partition-degrees}.
From this point onward, $A_i,B_i$ denote the clusters of $\mathcal P_2$.

We apply Lemma~\ref{lem:nearhalf-allocation} again to $L$, now with
\begin{equation*}
    (G_0,\mathcal P,K,\lambda)=(R_0\cup R,\mathcal P_2,t,\lambda_2),\qquad \lambda_2:=(t^2/n)\lceil n/(100t^4)\rceil,
\end{equation*}
and with $s+b$ in place of $s$.
We have $\lambda_2n/t^2\in\mathbb N$ and $1/(100t^2)\le\lambda_2\le1/(50t^2)$, as $n\ge100t^4$.
Now $G^\diamond$ is $L-L[A]-L[B]-(R_0\cup R)=L_2-L_2[A]-L_2[B]=L_2^\diamond$, and $(L_2^\diamond,\mathcal P_2)$ is an exceptional scheme.
Since $R_0$ and $R$ are edge-disjoint, we have $d_{R_0\cup R}(v)=s+b$ for all $v \in V_0$, and $e_{R_0\cup R}(A',B')=s+b$.
The graph $R_0\cup R$ also contains $L[A_0]\cup L[B_0]$, and $s+b\le\beta D$ by~\eqref{eq:nh-small-deletions}.
We also have $D_2/(400t^2)\in\mathbb N$, as $400t^2$ divides $q_0$, which divides $D-s$ and $b$.
Since $D_2$ is even, every vertex of $L_2$ has even degree, so $e_{L_2^\diamond}(A',B')=e_{L_2}(A',B')$ is even.

It remains to check~\ref{eq:nearhalf-allocation-caps} when $L$ is critical with respect to $A',B',D$.
As $L_2^\diamond$ and $L_2$ have the same crossing edges, it suffices to show that $d^\times_{L_2}(w)\le D_2/2$ for $w\in\{w_1,w_2\}$, the vertices of largest and second-largest crossing degree in $L$.

If $d^\times_L(w)\ge11D/40$, then, by the first application of Lemma~\ref{lem:nearhalf-allocation},
every system in the families of Step~2 has crossing degree one at $w$. Hence $d^\times_R(w)=b/2$ by Lemma~\ref{lem:fh-reservoir-from-pool}~\textup{(iii)}.
Combining this with~\eqref{eq:nh-clean-caps}, we obtain
\begin{equation*}
    d^\times_{L_2}(w) \le(D-s)/2-b/2=D_2/2.
\end{equation*}

If $d^\times_L(w)<11D/40$, then
\begin{equation*}
    d^\times_{L_2}(w)\le d^\times_L(w) < 11D/40 < D_2/2,
\end{equation*}
where the last inequality follows from $s+b\le\beta D$ and $\beta\ll1$.
Thus~\ref{eq:nearhalf-allocation-caps} holds, and Lemma~\ref{lem:nearhalf-allocation} gives a decomposition of $L_2^\diamond$ into HES with parameter $\varepsilon_0$.
These form families $\mathcal J_0$ and $\mathcal J_{ij}$, for $(i,j)\in[t]^2$, satisfying
\begin{equation*}
    |\mathcal J_0|=\lambda_2n,\qquad
    |\mathcal J_{ij}|=\frac{D_2-2\lambda_2n}{2t^2},
\end{equation*}
with every member of $\mathcal J_{ij}$ $(i,j)$-localized with respect to $\mathcal P_2$.

\smallskip\noindent
\textbf{Step 5: Extending the HES.}

We first extend the systems in $\mathcal J_0$ by Lemma~\ref{lem:fh-hamilton-extension}, which needs an $(\varepsilon_0,1)$-framework edge-disjoint from these systems with minimum degree at least $4N/5$ inside each core.
The graph $L_2-L_2^\diamond$ has edge set $E(L_2[A])\cup E(L_2[B])$.
Thus $(L_2-L_2^\diamond,A,A_0,B,B_0)$ is an $(\varepsilon_0,1)$-framework, and $L_2-L_2^\diamond$ is edge-disjoint from every system in $\mathcal J_0$.
Every core vertex has degree $D_2+2a$ in $L_2$ and at most $2\varepsilon_0n$ neighbors outside its own core, so
\begin{equation*}
    \delta(L_2[A]),\delta(L_2[B]) \ge D_2+2a-2\varepsilon_0n > 2n/5 \ge 4N/5.
\end{equation*}
Hence we can apply Lemma~\ref{lem:fh-hamilton-extension} to $L_2-L_2^\diamond$ with $\lambda=\lambda_2$, and we obtain pairwise edge-disjoint Hamilton cycles $C_J\subseteq L_2$ with $J\subseteq C_J$, where $E(C_J)\setminus E(J)\subseteq E(L_2[A])\cup E(L_2[B])$ for each $J\in\mathcal J_0$. Let
\begin{equation*}
    C_0:=\bigcup_{J\in\mathcal J_0}C_J,\qquad
    L_3:=L_2-C_0,\qquad \mathcal{J}:=\bigcup_{(i,j)\in[t]^2}\mathcal J_{ij}.
\end{equation*}
Every member of $\mathcal J$ is edge-disjoint from the systems in $\mathcal J_0$ and has no edge within either core.
Hence each member of $\mathcal J$ is still a subgraph of $L_3$. Moreover,
\begin{equation*}
    |\mathcal J|=D_2/2-\lambda_2n,\qquad |\mathcal J_{ij}|=|\mathcal J|/t^2.
\end{equation*}

We next extend the systems in $\mathcal J$ by Lemma~\ref{lem:fh-approximate-decomposition}.
Let $\mu_2:=1/4-(D_2+2a)/(4N)$, so we have $(1-4\mu_2)m_2=(D_2+2a)/t$. The lemma needs $0\le\mu_2\ll1$ and conditions~\ref{fh:ad-degrees}--\ref{fh:ad-localized}.

In $L$, every vertex of $A$ has at most $N-1$ neighbors in $A$, at most $|V_0|\le\varepsilon_0n$ in $A_0$ and fewer than $\varepsilon_0n$ in $B'$ by Lemma~\ref{lem:nh-framework}~\ref{nh-fw:framework}, so $D<N+2\varepsilon_0n$.
Since $b-2a=d_R(v)\ge0$ for $v\in A\cup B$ and $s\ge5\varepsilon_0n$, we have
\begin{equation*}
    D_2+2a=D-s-b+2a\le D-s<N.
\end{equation*}
Hence $\mu_2>0$.
Using $N\le n/2$ and~\eqref{eq:nh-residual-minimum-degree}, 
\begin{equation*}
    \mu_2 = \frac{1}{4} - \frac{D_2+2a}{4N} \le \frac{1}{4}-\frac{D_2}{4N} \le \frac{1}{4}-\frac{1-\beta}{4} = \frac{\beta}{4},
\end{equation*}
so $\mu_2\ll 1$, as Lemma~\ref{lem:fh-approximate-decomposition} requires.

Fix $v\in A$ and $i\in[t]$.
Recall that $v$ has degree $D_2+2a$ in $L_2$ and at most $2\varepsilon_0 n$ neighbors outside $A$. By~\eqref{eq:fh-partition-degrees},
\begin{equation*}
    |d_{L_2}(v,A_i)-(D_2+2a)/t|\le 3\varepsilon_0n/t.
\end{equation*}
The graph $C_0$ is the union of $\lambda_2n$ edge-disjoint Hamilton cycles, so $v$ is incident with exactly $2\lambda_2n$ edges of $C_0$. By the choice of $\mu_2$, it follows that
\begin{equation*}
    |d_{L_3}(v,A_i)-(1-4\mu_2)m_2| \le 3\varepsilon_0n/t + 2\lambda_2n < 4m_2/t.
\end{equation*}
The last inequality uses $m_2\ge n/(3t)$, $\lambda_2\le1/(50t^2)$ and $\varepsilon_0\ll1/t$.
The same argument applies to every $v\in B$, and so~\ref{fh:ad-degrees} holds.
Finally, $(1/4-\mu_2)2N=D_2/2+a$ by the choice of $\mu_2$, $2N\le n$, and $a\ge\gamma m_1/2\ge\gamma n/(6k)$. Hence 
\begin{equation*}
    |\mathcal J|\le D_2/2=(1/4-\mu_2)2N-a \le(1/4-\mu_2-\gamma/(6k))n,
\end{equation*}
which is~\ref{fh:ad-number} with $\omega=\gamma/(6k)$.
The members of $\mathcal J$ are pairwise edge-disjoint HES in $L_3$,~\ref{fh:ad-localized} holds as the localized families $\mathcal J_{ij}$ have equal size, and $t$ is odd. We can therefore apply Lemma~\ref{lem:fh-approximate-decomposition} to $L_3$, $\mathcal P_2$ and $\mathcal J$ with $K=t$, $\mu=\mu_2$ and $\omega=\gamma/(6k)$, and we extend all members of $\mathcal J$ to pairwise edge-disjoint Hamilton cycles in $L_3$.

Together with the cycles in $C_0$, these give $D_2/2$ edge-disjoint Hamilton cycles in $L_2$. They cover every edge of $L_2^\diamond$, since the systems in $\mathcal J_0\cup\mathcal J$ decompose $L_2^\diamond$, so every remaining edge lies inside $A$ or inside $B$.
Each vertex of $V_0$ had degree $D_2$ in $L_2$, and each core vertex had degree $D_2+2a$.
After removing the cycles, the remaining graph therefore consists of isolated vertices in $V_0$ and two $2a$-regular graphs $H_A$ on $A$ and $H_B$ on $B$.

\smallskip\noindent
\textbf{Step 6: Completing the decomposition.}

The union $H_A\cup H_B$ is a subgraph of $L_2=L_1-R$, so it is edge-disjoint from $R$.
By Lemma~\ref{lem:fh-reservoir-from-pool}~\textup{(ii)}, $R\cup H_A\cup H_B$ has a decomposition into $b/2$ Hamilton cycles.

Adding the $s/2$ cycles of $R_0$ and the $D_2/2$ cycles removed from $L_2$ to these $b/2$ cycles, we obtain a decomposition of $L$ into $s/2+D_2/2+b/2=D/2$ Hamilton cycles.
This completes the proof, since $L=F$ if $r$ is even, and $F$ is the edge-disjoint union of $L$ and $M$ if $r$ is odd.
\end{proof}

\section{Proof of Theorem~\ref{thm:packing_ham}}\label{sec:proof_mainthm}

\lateproof{Theorem~\ref{thm:packing_ham}}
Choose $\eta>0$ small enough for both Theorem~\ref{thm:selection} and Lemma~\ref{lem:nearhalf-regular-decomposition}. Let $G$ be a graph on $n$ vertices with $\delta(G)\ge n/2$, where $n$ is sufficiently large, and let $r:={\rm reg}(G)$.
If $r\le(1/2-\eta)n$, then $G$ satisfies the conclusion of Theorem~\ref{thm:packing_ham} by Lemma~\ref{lem:small_degree}.
Otherwise, Theorem~\ref{thm:selection} gives an $(r-1)$-edge-connected $r$-factor of $G$. By Lemma~\ref{lem:nearhalf-regular-decomposition}, this factor has a decomposition into $\lfloor r/2\rfloor$ Hamilton cycles and, if $r$ is odd, one perfect matching.
\endproof

\section{Graphs of large minimum degree}\label{subsec:large_degree}

If $\delta(G)\ge(1+\varepsilon)n/2$ for a fixed $\varepsilon>0$, then the argument of the interior case (Lemma~\ref{lem:interior}) gives the following.

\begin{theorem}\label{thm:large_degree}
Let $0<1/n\ll\nu\ll\tau\ll\varepsilon<1$, and let $G$ be a graph on $n$ vertices with $\delta(G)\ge(1+\varepsilon)n/2$. If $G$ has an $r$-factor but no $(r+2)$-factor, then every $r$-factor of $G$ is a robust $(\nu,\tau)$-expander.
\end{theorem}

\lateproof{Theorem~\ref{thm:large_degree}}
Let $c:=(1+\varepsilon)/2$. We argue by contradiction with a sequence of graphs. We pass to limits and show that they satisfy the inequalities of the interior case, so that Lemma~\ref{lem:interior} applies with this $c$. We first note two facts. Let $G$ be a graph on $n$ vertices with $\delta(G)\ge cn$, let $r\le cn-5$ be such that $G$ has an $r$-factor but no $(r+2)$-factor, and let $(S,T)$ be an $r$-Tutte pair of $G$, which exists by Corollary~\ref{cor:tutte_certificate}. The first term on the right-hand side of~\eqref{eqn:dirac_identity} is at least $(c-1/2)nt$, and so
\begin{align*}
    (cn-r)t+(r-t)s\le\Lambda<2n.
\end{align*}
Moreover, the same argument as for the last claim of Corollary~\ref{cor:tutte_certificate}, with $cn$ in place of $n/2$, shows that $s+t\ge n/4$.

Now fix $\tau\ll\varepsilon$. Suppose for a contradiction that there is no $\nu>0$ such that, for all sufficiently large $n$, the conclusion of the theorem holds with this $\nu$ and $\tau$. This is precisely the negation of what we need to prove for this fixed $\tau$, since a robust $(\nu,\tau)$-expander is a robust $(\nu',\tau)$-expander for every $0<\nu'\le\nu$. 
Hence, for each integer $i\ge1/\tau$, there are a graph $G_i$ on $n_i\ge i$ vertices with $\delta(G_i)\ge cn_i$ and an integer $r_i$ such that $G_i$ has no $(r_i+2)$-factor and has an $r_i$-factor $F_i$ which is not a robust $(1/i,\tau)$-expander.
We first show that $r_i<(c-\varepsilon/4)n_i$ for all large $i$. By~\cite[Lemma~3.8]{KO2014}, if $0<\nu\le\tau\le\kappa<1$ and $\kappa\ge2\nu/\tau$, then every graph on $n$ vertices with minimum degree at least $(1/2+\kappa)n$ is a robust $(\nu,\tau)$-expander. For all large $i$, the parameters $\kappa=\varepsilon/4$ and $\nu=1/i$ satisfy these conditions, as $\varepsilon/4\ge\max\{\tau,2/(i\tau)\}$. Since the $r_i$-regular graph $F_i$ is not a robust $(1/i,\tau)$-expander, we obtain $r_i<(1/2+\varepsilon/4)n_i=(c-\varepsilon/4)n_i$ for all large $i$. After discarding finitely many terms, we may assume that $r_i<(c-\varepsilon/4)n_i$ and $r_i\le cn_i-5$ for all $i$.

Let $(S_i,T_i)$ be an $r_i$-Tutte pair of $G_i$. By passing to a subsequence, we may assume that $r_i/n_i\to\theta$, $|S_i|/n_i\to a$ and $|T_i|/n_i\to b$. Then $\theta\le c-\varepsilon/4$. By the two facts above and $|S_i|<|T_i|$, we have $b\ge1/8$, $a\le b$, $a+b\le1$, and
\begin{align}\label{eqn:c_limit}
    (c-\theta)b\le(b-\theta)a.
\end{align}
The left-hand side of~\eqref{eqn:c_limit} is positive, and so $a>0$. Rearranging~\eqref{eqn:c_limit}, we obtain $(a+\theta-1/2)b-\theta a\ge(c-1/2)b>0$. In particular, $a+\theta-1/2>0$, and so, as in~\eqref{eqn:R1R2R3_ineq}, the bound $b\le1-a$ gives $(1/2-a)(a+2\theta-1)>0$. Since $a\le1/2$, we obtain $\max\{0,1-2\theta\}<a<1/2$.

Hence we can choose $\gamma$ with $0<\gamma\le\varepsilon/4$ such that $\max\{\gamma,1-2\theta+\gamma\}<a<1/2-\gamma$.
Let $\nu_*>0$ be sufficiently small for Lemma~\ref{lem:interior} with $c$, $\gamma$ and $\tau$. For all large $i$, the hypotheses of Lemma~\ref{lem:interior} hold for $G_i$ and $(S_i,T_i)$, and so $F_i$ is a robust $(\nu_*,\tau)$-expander. As $1/i\le\nu_*$ for all large $i$, we deduce that $F_i$ is also a robust $(1/i,\tau)$-expander, a contradiction.
\endproof

Together with Lemma~\ref{lem:odd_reduction}, Theorem~\ref{thm:large_degree} for $r={\rm reg}(G)$ yields a short proof of Theorem~\ref{thm:packing_ham} for graphs $G$ with $\delta(G)\ge(1+\varepsilon)n/2$. Lemma~\ref{lem:odd_reduction} applies, since ${\rm reg}(G)>n/4-1\ge n/5$ for large $n$, as noted at the start of Section~\ref{sec:small-factor}. Similarly, every factor of $G$ of the largest even degree $k$ has a Hamilton decomposition, since $G$ has no $(k+2)$-factor and $k\ge(n-2)/4\ge n/5$, as $G$ has at least $(n-2)/8$ pairwise edge-disjoint Hamilton cycles~\cite{cklot2016}.

The example in Section~\ref{subsec:replacement} has $\delta(G)=n/2$ and a disconnected ${\rm reg}(G)$-factor, so Theorem~\ref{thm:large_degree} does not hold for $\varepsilon=0$.

\bigskip
\noindent {\bf Use of AI tools.} The authors made substantial use of ChatGPT (OpenAI) and Claude (Anthropic) in developing the arguments and preparing the text and figures of this paper. More specifically, the authors had a proof sketch for graphs with minimum degree at least $(1/2+\varepsilon)n$, and discussions with these tools were very helpful for developing it into the current proof for all Dirac graphs. The authors have verified all results and take full responsibility for the content of the paper.

\bibliographystyle{plain}
\providecommand{\url}[1]{\texttt{#1}}\providecommand{\eatone}[1]{}

\appendix

\section{Prescribed degrees in dense bipartite graphs}\label{app:bipartite_degrees}

\lateproof{Lemma~\ref{lem:bipartite}}
For $X \subseteq A \cup B$, let $g(X):=\sum_{v \in X}g_v$.
By a criterion of Ore (see~\cite[Theorem~2.2]{tutte1981}), which also follows from the max-flow min-cut theorem~\cite{fordfulkerson1956}, it suffices to show that
\begin{align}\label{eqn:cut_condition}
    g(X)-g(Y)\le e_R(X,B\setminus Y) \quad\text{for all } X\subseteq A \text{ and } Y\subseteq B.
\end{align}
Let $\xi:=|X|/|A|$ and $\psi:=|Y|/|B|$. We may assume that $\xi+\psi\le1$. Indeed, the hypotheses are symmetric in $A$ and $B$. Interchanging the parts and replacing $(X,Y)$ by $(B\setminus Y,A\setminus X)$ changes $\xi+\psi$ to $2-\xi-\psi$, and it leaves both sides of~\eqref{eqn:cut_condition} unchanged as $g(A)=g(B)$. Each vertex of $X$ has at least $7|B|/10-|Y|$ neighbors in $B\setminus Y$. Hence, by the bounds on $g$, we have
\begin{align*}
    e_R(X,B\setminus Y)-g(X)+g(Y)\ge\Big[\xi\Big(\frac{7}{10}-\psi\Big)-\frac{3\xi}{10}+\frac{\psi}{5}\Big]|A||B|=\Big[\xi\Big(\frac{2}{5}-\psi\Big)+\frac{\psi}{5}\Big]|A||B|.
\end{align*}
If $\psi\le2/5$, the expression in brackets is nonnegative. Otherwise, since $2/5-\psi<0$ and $\xi\le1-\psi$, we have
\begin{align*}
    \xi\Big(\frac{2}{5}-\psi\Big)+\frac{\psi}{5}\ge(1-\psi)\Big(\frac{2}{5}-\psi\Big)+\frac{\psi}{5}=\Big(\psi-\frac{3}{5}\Big)^2+\frac{1}{25}>0.
\end{align*}
Hence~\eqref{eqn:cut_condition} holds. This completes the proof.
\endproof

\section{Proof of Lemma~\ref{lem:fh-cleaning}}\label{app:cleaning}

We first construct $s/2$ Hamilton exceptional systems, each consisting of a matching of $L[A_0]\cup L[B_0]$, exactly two crossing edges and edges between $V_0$ and the cores. We then extend each of them to a Hamilton cycle by adding only edges inside $A$ and $B$.
The two crossing edges of a system must lie in distinct paths. Moreover, with one exception explained below, we choose them at $w_1$ and $w_2$ when these vertices have large crossing degree, which gives~\ref{eq:fh-clean-caps}.

\lateproof{Lemma~\ref{lem:fh-cleaning}}
We partition the edges of $L[A_0]\cup L[B_0]$ into exactly $s/2$ matchings $M_1,\ldots,M_{s/2}$, some possibly empty. Indeed, a greedy edge coloring uses at most $2|V_0|+1\le s/2$ colors, as $|V_0|\le\varepsilon_0n$ and $s\ge5\varepsilon_0n$.
By reindexing if necessary, we may assume that $w_1w_2\in M_1$ if $w_1w_2$ is an edge of $L[A_0]\cup L[B_0]$.

Let $H := L[A',B']$. Recall that $w_1$ and $w_2$ are vertices of largest and second-largest degree in $H$.
We construct pairwise edge-disjoint HES $J_1,\ldots,J_{s/2}$ such that $M_j \subseteq J_j$ and $e_{J_j} (A',B') = 2$ for each $j \in [s/2]$.

To construct $J_j$, we begin with $M_j$, including every vertex of $V_0$ not covered by $M_j$ as an isolated vertex.
We then choose two crossing edges $f_j,f'_j$, and complete the degrees of the exceptional vertices to two using edges of $L[A_0,A]\cup L[B_0,B]$.

\emph{Choosing the crossing edges.} 
To obtain~\ref{eq:fh-clean-caps}, we include a crossing edge at $w_i$ in every $J_j$ whenever $d_H(w_i)\ge s$.
The one at $w_1$ will be $f_j$, and the one at $w_2$ will be $f'_j$.
The only exception is $J_1$ when $w_1w_2\in M_1$: crossing edges at both $w_1$ and $w_2$ would then lie in the same path, and $J_1$ would not have the required two $AB$-paths. In this case we do not require a crossing edge at $w_2$ in $J_1$, and we use the bound $d_H(w_2)\le D/2-1$ of~\eqref{eqn:w1w2_bound} instead.
Every vertex $w_i$ with $d_H(w_i)\ge s$ belongs to $V_0$, since every core vertex has crossing degree less than $\varepsilon_0n<s$.

Suppose that we have already constructed $J_1,\ldots,J_{j-1}$, and let $H_j$ be the spanning subgraph of $H$ consisting of unused crossing edges. Then
\begin{equation}\label{eq:fh-clean-remaining}
    e(H_j)=e(H)-2(j-1)\geq D-s.
\end{equation}
Let $Z_j$ consist of $w_1$ and its partner in $M_j$, if it has one. Then $|Z_j| \leq 2$. We first choose $f'_j$ in $H_j-Z_j$, at $w_2$ if $w_2\notin Z_j$ and $d_H(w_2)\ge s$, so that we can then choose $f_j$ in another component, at $w_1$ if $d_H(w_1)\ge s$. We show in three cases that $f'_j$ can be chosen.
If $w_2\in Z_j$, then $w_1w_2\in M_j$, and so $j=1$ by the choice of $M_1$. Then $H_j-Z_j=H-\{w_1,w_2\}$. As $w_1,w_2$ lie in the same part, we have $e(H-\{w_1,w_2\})=e(H)-d_H(w_1)-d_H(w_2)\ge1$, where we used $e(H)\ge D$, $d_H(w_1)\le D/2$ and~\eqref{eqn:w1w2_bound}.
If $w_2\notin Z_j$ and $d_H(w_2)\ge s$, then $d_{H_j}(w_2)\ge s-(j-1)>4$, since each previously constructed system uses at most one crossing edge at $w_2$. As $|Z_j|\le2$, we can choose $f'_j$ at $w_2$.
If $w_2\notin Z_j$ and $d_H(w_2)<s$, then every vertex of $Z_j$ other than $w_1$ has degree in $H$ at most $d_H(w_2)<s$. Hence, by~\eqref{eq:fh-clean-remaining} and $\Delta(H) \leq D/2$, we have $e(H_j-Z_j)\ge D-s-D/2-s>0$.
In each case, the component $U_j$ of $M_j+f'_j$ containing $f'_j$ consists of $f'_j$ and the edges of $M_j$ at its ends. Thus $U_j$ has at most four vertices and avoids $Z_j$, and hence it avoids $w_1$.

We choose $f_j$ in $H_j-V(U_j)$, so that the two crossing edges lie in distinct components of $M_j+f_j+f'_j$.
If $d_H(w_1)\ge s$, then $d_{H_j}(w_1)\ge s-(j-1) > 4$, so we can choose $f_j$ at $w_1$.
If $d_H(w_1) < s$, then $\Delta(H)<s$, and by~\eqref{eq:fh-clean-remaining} we deduce $e(H_j-V(U_j))\ge D-5s>0$.

\emph{Completing the systems.} For every $j \in [s/2]$, the graph $M_j+f_j+f'_j$ is a path system.
Every exceptional vertex has degree at most two, and every core vertex has degree at most one.
We complete the degree of each exceptional vertex to two by adding edges to distinct unused vertices of its own core.

To see that these edges can be chosen, note that every $v \in A_0$ satisfies $d_L(v,A)\ge D/2-|V_0|$, since $d_L(v)=D$, $d^\times_L(v)\le D/2$ and $v$ has at most $|V_0|$ neighbors in $A_0$. The analogous inequality holds for the vertices in $B_0$.
At most $2(j-1) \leq s$ edges incident with $v$ can be used in previously constructed systems, and at most $2|V_0|+4$ core vertices are used in the current system, at most four of them by the crossing edges. Thus, every required edge can be chosen since
\begin{equation*}
    D/2-|V_0|-s-(2|V_0|+4)>0.
\end{equation*}
Since each added edge is incident with a distinct previously unused core vertex, $J_j$ remains a path system.
Every vertex of $V_0$ has degree two, and every core vertex has degree at most one.
Moreover, $e_{J_j}(A)=e_{J_j}(B)=0$, and the two crossing edges lie in distinct components.
As each of these two components contains exactly one crossing edge and the vertices of $V_0$ have degree two, they are paths with one endpoint in $A$ and the other in $B$. Each remaining component lies within $A'$ or within $B'$.
So $J_j$ has exactly two $AB$-paths and is an HES with $e_{J_j}(A',B')=2$.

\emph{Extending to Hamilton cycles.} Let $L_0$ be the graph $L[A]\cup L[B]$ with the vertices of $V_0$ added as isolated vertices. Then $(L_0,A,A_0,B,B_0)$ is an $(\varepsilon_0,1)$-framework with no crossing edges. As no $J_j$ contains an edge of $L[A] \cup L[B]$, the graph $L_0$ is edge-disjoint from $J_1\cup\dots\cup J_{s/2}$.
Moreover, since $(L,A,A_0,B,B_0)$ is an $(\varepsilon_0,1)$-framework, we have
\begin{align*}
    \delta(L[A]),\delta(L[B]) \geq D-2\varepsilon_0 n > 2n/5 \geq 4|A|/5.
\end{align*}

Thus, applying Lemma~\ref{lem:fh-hamilton-extension} to $(L_0,A,A_0,B,B_0)$ with $\lambda=s/(2n)$, we extend $J_1,\ldots,J_{s/2}$ to pairwise edge-disjoint Hamilton cycles $C_1,\ldots,C_{s/2}$ by adding only edges of $L[A]\cup L[B]$.
Let $R_0 := \bigcup_{j=1}^{s/2} C_j$.
Since the matchings $M_1,\ldots,M_{s/2}$ cover $L[A_0]\cup L[B_0]$ and each $J_j$ contains exactly two crossing edges, we obtain~\ref{eq:fh-clean-internal} and~\ref{eq:fh-clean-cut}.

\emph{The crossing degrees of $w_1$ and $w_2$.} It remains to verify~\ref{eq:fh-clean-caps}.
Let $i \in \{1,2 \}$.
Suppose first that $d_H(w_i)\ge s$.
Unless $i=2$ and $w_1w_2\in M_1$, each $J_j$ contains a crossing edge at $w_i$ by construction, so the crossing degree of $w_i$ in $L - R_0$ is at most $d_H(w_i)-s/2\le (D-s)/2$.
Otherwise, $i=2$ and $w_1w_2\in M_1$, and every $J_j$ with $j\ge2$ contains a crossing edge at $w_2$. As $d_H(w_2)\le D/2-1$ by~\eqref{eqn:w1w2_bound}, the crossing degree of $w_2$ in $L-R_0$ is at most
\begin{align*}
    d_H(w_2) - (s/2-1) \leq (D/2-1)-(s/2-1) = (D-s)/2.
\end{align*}
Finally, if $d_H(w_i)<s$, the crossing degree of $w_i$ in $L - R_0$ is less than $s \leq (D-s)/2$. This proves~\ref{eq:fh-clean-caps} and completes the proof.
\endproof

\section{The critical case of Lemma~\ref{lem:nearhalf-allocation}}\label{sec:critical-allocation}

In this appendix we prove Lemma~\ref{lem:nearhalf-allocation} when $G$ is critical with respect to $A',B',D$.
We adapt the four-step proof of~\cite[Lemma~2.7.4]{cklot2016} to the weaker degree assumption $D\ge n/3$.
In Step~1, we find a set $W'$ of at most three vertices whose crossing degrees are large and exceed every crossing degree outside $W'$ by at least $D/240$.
In Steps~2--4, we distribute the crossing edges among the $K^2$ pairs of clusters, decompose the crossing edges of each pair into path systems called candidates, and extend the candidates to HES with the same crossing edges, by Lemmas~\ref{lem:fh-crossing-distribution}, \ref{lem:fh-critical-candidates} and~\ref{lem:fh-candidate-completion}, respectively.

The proof of~\cite[Lemma~2.7.4]{cklot2016} uses the stronger bound $D\ge n-2\lfloor n/4\rfloor-1$ through~\cite[Lemma~3.1.1(ii)]{cklot2016} to bound $\alpha=(D-s)/(2K^2n)$ and the number of crossing edges.
We obtain the bounds needed for Lemma~\ref{lem:fh-crossing-distribution} in Step~2 and the estimates for Lemma~\ref{lem:fh-critical-candidates} in Step~3 from $D\ge n/3$ instead.
Step~1 repeats the proofs of~\cite[Lemma~3.1.1(i), (iv) and (v)]{cklot2016} and of the first inequality in~\cite[Lemma~3.1.1(iii)]{cklot2016}, which do not use the stronger bound. The remaining argument follows~\cite{cklot2016}.

We recall the relevant definitions from~\cite[Sections~2.3 and~3.2.3]{cklot2016}.

\begin{definition}[Hamilton exceptional system candidates]\label{def:fh-hesc}
Let $A,A_0,B,B_0$ partition a set $V$ of $n$ vertices, with $|A|=|B|$.
A~\emph{Hamilton exceptional system candidate with parameter $\varepsilon_0$}, or simply a~\emph{candidate}, is a path system $F$ with $V_0\subseteq V(F) \subseteq V$ such that
\begin{equation*}
    d_F(v)\le2\quad(v\in V_0),\qquad
    d_F(v)=1\quad(v\in V(F)\setminus V_0),
\end{equation*}
$e_F(A)=e_F(B)=0$, and $e_F(A',B')\le\sqrt{\varepsilon_0}n/2$.
We also require the number of maximal paths with one endpoint in
$A'$ and the other in $B'$ to be positive and even.
A candidate $F$ is~\emph{$(i,j)$-localized} with respect to a $(K,m,\varepsilon_0)$-partition $\mathcal P$ if $V(F)\subseteq V_0\cup A_i\cup B_j$.
\end{definition}

We use the following lemma to distribute the crossing edges and divide the edges from $A_0$ to $A$ and from $B_0$ to $B$ among the pairs of clusters.

\begin{lemma}[Csaba, K\"uhn, Lo, Osthus and Treglown~{\cite[part of Lemma~3.3.1]{cklot2016}}]\label{lem:fh-crossing-distribution}
Let $0<1/n\ll\varepsilon_0\ll\varepsilon\ll1/K\ll1$, where $n,K,m\in\mathbb N$.
Let $(G,\mathcal P)$ be a
$(K,m,\varepsilon_0,\varepsilon)$-exceptional scheme with $|V(G)|=n$ and $e_G(A_0)=e_G(B_0)=0$. Write $H=G[A',B']$.

Suppose that $e(H)\le 2n$ is even and that $W_0\subseteq V_0$ satisfies $|W_0|\le 2$ and $K^2\le d_H(w)\le e(H)/2$ for all $w \in W_0$.
Then $G$ has a decomposition into spanning subgraphs $P_{ij}$ and $H_{ij}$, for $1\le i,j\le K$, with the following properties for each pair $(i,j)$.
\begin{enumerate}[label=\textup{(X\arabic*)}]
 \item\label{fh:distribution-support}\label{fh:distribution-localization}
 Every edge of $P_{ij}$ belongs to $G[A_0,A_i]\cup G[B_0,B_j]$. Moreover, $H_{ij}\subseteq H$, and all but at most $20\varepsilon n/K^2$ edges of $H_{ij}$ lie in $H[A_0\cup A_i,B_0\cup B_j]$.

 \item\label{fh:distribution-size}
 The number of edges of $H_{ij}$ satisfies $e(H_{ij})\in \{2\lfloor e(H) / (2K^2)\rfloor,\ 2\lceil e(H) / (2K^2)\rceil \}$.

 \item\label{fh:distribution-crossing-degrees}\label{fh:distribution-total-degrees}
 For every $v\in V_0$, we have
 $d_{H_{ij}}(v) = (d_H(v)\pm25\varepsilon n)/K^2$ and $d_{P_{ij} \cup H_{ij}}(v) = (d_G(v)\pm25\varepsilon n)/K^2$.

 \item\label{fh:distribution-prescribed-degrees}
 Every $w\in W_0$ satisfies $d_{H_{ij}}(w)\le\lceil d_H(w) / K^2 \rceil$.
\end{enumerate}
\end{lemma}

To decompose each graph $H_{ij}$ of Lemma~\ref{lem:fh-crossing-distribution} into candidates, we use the following lemma. We state it for $|A|=|B|$, with the condition~\ref{fh:candidates-size} on $e(H)$ in an equivalent form.

\begin{lemma}[Csaba, K\"uhn, Lo, Osthus and Treglown~{\cite[Lemma~3.3.3]{cklot2016}}]
\label{lem:fh-critical-candidates}
Let $0<1/n\ll\varepsilon_0\ll\alpha<1$, where $n,\alpha n/200\in\mathbb N$.

Let $H$ be a bipartite graph on $n$ vertices with parts
$A\dot\cup A_0$ and $B\dot\cup B_0$, where $|A|=|B|$ and $|A_0|+|B_0|\le\varepsilon_0n$, such that $d_H(v)\le\varepsilon_0n$ for every $v\in A\cup B$.
Suppose that there are sets $W_0\subseteq W'\subseteq V(H)$ satisfying the following conditions.
\begin{enumerate}[label=\textup{(Y\arabic*)}]
 \item\label{fh:candidates-size}
 The number $e(H)$ is even and $2\alpha n\le e(H)<399\alpha n/100$.
 \item\label{fh:candidates-large-vertices}
 We have $1\le|W'|\le3$,
 $e(H-W')\le199\alpha n/100$, and
 $d_H(w)\ge13\alpha n/25$ for every $w\in W'$.
 \item\label{fh:candidates-upper-degrees}
 We have $|W_0|=\min\{2,|W'|\}$, $d_H(w)\le\alpha n$ for all $w \in W_0$, and $d_H(u)\le41\alpha n/40$ for all $u\in W'\setminus W_0$.
 \item\label{fh:candidates-separation}
 For every $w\in W'$ and $v\in V(H)\setminus W'$, we have
 $d_H(w)-d_H(v)\ge\alpha n/150$.
\end{enumerate}

Then $H$ has a decomposition into $\alpha n$ candidates with parameter
$\varepsilon_0$, each containing two or four edges. At least $\alpha n/200$ of these candidates $F$ satisfy $e(F) = 2$ and $d_F(w)=1$ for all $w \in W_0$.
\end{lemma}

The following lemma extends the candidates to HES using edges between $A_0$ and $A$ and between $B_0$ and $B$.

\begin{lemma}[Csaba, K\"uhn, Lo, Osthus and Treglown~{\cite[Lemma~3.2.6]{cklot2016}}]\label{lem:fh-candidate-completion}
Let $0<1/n\ll\varepsilon_0\ll\varepsilon\ll\varepsilon' \ll\lambda,1/K\ll 1$, and let $1/(7K^2) \le \alpha < 1/K^2$,
where $n,K,m,\alpha n,\lambda n/K^2\in\mathbb N$.
Define $q:=\lambda n/K^2$.

Let $(G^*,\mathcal P)$ be a $(K,m,\varepsilon_0,\varepsilon)$-exceptional scheme with $|V(G^*)|=n$.
For each $1\le i,j\le K$, let $P_{ij}$ be a subgraph of $G^*[A_0,A_i]\cup G^*[B_0,B_j]$, let $\mathcal F_{ij}$ be a family of $\alpha n-q$ $(i,j)$-localized candidates in $G^*$ with parameter $\varepsilon_0$, and let $\mathcal F'_{ij}$ be a family of $q$ candidates in $G^*$ with parameter $\varepsilon_0$.
Let $G^*_{ij}$ be the union of $P_{ij}$ and all members of $\mathcal F_{ij}$ and $\mathcal F'_{ij}$.
Suppose that the following conditions hold.
\begin{enumerate}[label=\textup{(Z\arabic*)}]
    \item\label{fh:completion-decomposition}
    The graphs $P_{ij}$ and the members of $\mathcal F_{ij}$ and $\mathcal F'_{ij}$, taken over all $1\le i,j\le K$, are pairwise edge-disjoint and together cover $E(G^*)$.

    \item\label{fh:completion-remainder}
    For each pair $(i,j)$, all but at most $\varepsilon'n$ members of $\mathcal F'_{ij}$ have exactly two edges.

    \item\label{fh:completion-total-degrees}\label{fh:completion-pair-degrees}
    Every $v\in V_0$ satisfies $d_{G^*}(v)=2K^2\alpha n$ and $d_{G^*_{ij}}(v)=(2\alpha\pm\varepsilon')n$ for each pair $(i,j)$.
\end{enumerate}
Then the candidates in all these families can be extended to $K^2\alpha n$ HES with parameter $\varepsilon_0$ that decompose $G^*$. Each extension has exactly the crossing edges of its candidate, and for each $(i,j)\in[K]^2$ the extensions of the members of $\mathcal F_{ij}$ are $(i,j)$-localized.
\end{lemma}

\lateproof{Lemma~\ref{lem:nearhalf-allocation} in the critical case}
Let $H:=G[A',B']$ and $H^\diamond:=H-G_0=G^\diamond[A',B']$, where $G_0$ and $G^\diamond=G-G[A]-G[B]-G_0$ are as in Lemma~\ref{lem:nearhalf-allocation}.
We write $w_3,\ldots,w_n$ for the other vertices of $G$, so that $d_H(w_1)\ge d_H(w_2)\ge\dots\ge d_H(w_n)$.

\smallskip\noindent
\textbf{Step 1: The set $W'$.} Let $W:=\{v:d_H(v)\ge11D/40\}$, and let $k := |W|$.
For~\ref{fh:candidates-large-vertices} and~\ref{fh:candidates-separation} in Step~3, we show that there exists a set $W'$ satisfying the following.
\begin{equation}\label{eq:nearhalf-critical-gap}
    W\subseteq W',\quad |W'|\le3,\quad d_H(w)\ge21D/80,\quad d_H(w)-d_H(v)\ge D/240 \quad(w\in W',\ v\notin W').
\end{equation}
We first show that $d_H(w_4)<21D/80$.
Suppose to the contrary that $d_H(w_4)\ge21D/80$. Since $d_H(w_i)\ge\lceil21D/80\rceil\ge4$ for each $i\in[4]$, we can choose a subgraph $H^*$ of $H$ consisting of all edges of $H[\{w_1 , \dots , w_4 \}]$ and further edges between $\{ w_1 , \dots , w_4 \}$ and $\{ w_5 , \dots , w_n \}$ so that $w_1 , \dots , w_4$ have degree exactly $\lceil21D/80\rceil$ in $H^*$.
As every vertex outside $\{w_1,\ldots,w_4\}$ has degree at most four in $H^*$, its maximum degree is $\lceil21D/80\rceil\le11D/40$.
Since $H$ is bipartite, the subgraph $H^*$ has $4\lceil21D/80\rceil-e(H[\{w_1,\ldots,w_4\}])\ge4\lceil21D/80\rceil-4>41D/40$ edges, contradicting criticality.
Thus, $d_H(w_4)<21D/80$, and hence $k\le3$. Moreover, $k\ge1$ since $\Delta(H)\ge11D/40$ by criticality.

As $d_H(w_k)\ge11D/40=22D/80$ and $d_H(w_4)<21D/80$, we have $d_H(w_k)-d_H(w_4)>D/80$. Hence at least one of the at most three consecutive differences $d_H(w_i)-d_H(w_{i+1})$, where $k\le i\le3$, is at least $D/240$.
Let $t$ be the least such index, and let $W'=\{w_1,\ldots,w_t\}$.
The differences with $k\le i<t$ are less than $D/240$, and $t-k\le2$.
Hence every $w\in W'$ satisfies $d_H(w)\ge11D/40-2D/240\ge21D/80$.
By the choice of $t$ and the ordering of the vertices, we obtain~\eqref{eq:nearhalf-critical-gap}.

We next use criticality to bound $e(H-W)$ and $e(H)$. Let $H'$ be a spanning subgraph of $H$ containing $H-W$ and $H[W]$, obtained by deleting edges between $W$ and $V(H)\setminus W$ so that $d_{H'}(w) = \lfloor 11D/40 \rfloor$ for all $w \in W$. Such a subgraph exists since $|W|\le3$ and $d_{H[W]}(w)\le2 \le \lfloor 11D/40 \rfloor \le d_H(w)$ for every $w\in W$.
Moreover, $\Delta(H')\le11D/40$ by the definition of $W$, and $e(H')=e(H-W)+k\lfloor 11D/40\rfloor-e(H[W])$.
Note that $e(H[W])\le2$, since $H$ is bipartite and $k\le3$. Thus, by the criticality of $G$,
\begin{equation*}
    e(H-W)+k\left\lfloor\frac{11D}{40}\right\rfloor-2 \le e(H')\le\frac{41D}{40}.
\end{equation*}

As $\Delta(H)\le D/2$, at most $kD/2$ edges are incident with $W$. From the preceding bound and $1\le k\le3$, we obtain
\begin{equation}\label{eq:nearhalf-critical-size}
    e(H-W)\le\frac{(41-11k)D}{40}+5\le\frac{3D}{4}+5, \qquad e(H)\le\frac{17D}{10}+5.
\end{equation}
Since $e_{G_0}(A',B')\le s$, every core vertex $v$ satisfies $d_H(v)\le\varepsilon_0n+s<21D/80$ by (ESch2) for $G^\diamond$, and so $W'\subseteq V_0$. The bound $e_{G_0}(A',B')\le s$ also yields
\begin{equation}\label{eq:nearhalf-critical-diamond}
    e(H^\diamond)\ge e(H)-s,\qquad d_{H^\diamond}(w)\ge d_H(w)-s\quad(w\in W'),\qquad d_{H^\diamond}(v)\le d_H(v)\quad(v\in V(G)).
\end{equation}

\smallskip\noindent
\textbf{Step 2: Distributing the crossing edges among the pairs of clusters.}
Define
\begin{equation*}
 \alpha := \frac{D-s}{2K^2n},\qquad
 q := \frac{\lambda n}{K^2},\qquad W_0:=\{w_1,w_2\}\cap W'.
\end{equation*}
Then $|W_0|=\min\{2,|W'|\}$ as $W'=\{w_1,\ldots,w_t\}$, and $\alpha n/200=(D-s)/(400K^2)\in\mathbb N$ by assumption. Moreover, $1/(7K^2)\le\alpha<1/(2K^2)$ since $n/3\le D<n$ and $s\le\sigma D$. In particular, $\varepsilon_0\ll\alpha$, as $\varepsilon_0\ll1/K$.
For Lemma~\ref{lem:fh-crossing-distribution}, we need the following bounds.
\begin{equation}\label{eq:nearhalf-spread-input}
\begin{aligned}
    &D-s\le e(H^\diamond)\le 9(D-s)/5 <2n,\\
    &K^2 \le 21D/80-s\le d_{H^\diamond}(w) \le (D-s)/2\le e(H^\diamond)/2\quad (w\in W_0).
\end{aligned}
\end{equation}
The lower bound on $e(H^\diamond)$ follows from~\eqref{eq:nearhalf-critical-diamond} and $e(H)\ge D$, and the upper bound from~\eqref{eq:nearhalf-critical-size} and $s\le\sigma D$. The bounds on $d_{H^\diamond}(w)$ follow from~\eqref{eq:nearhalf-critical-gap},~\eqref{eq:nearhalf-critical-diamond} and~\ref{eq:nearhalf-allocation-caps}.
Since $e_{G^\diamond}(A_0)=e_{G^\diamond}(B_0)=0$ and $e(H^\diamond)$ is even, we may apply Lemma~\ref{lem:fh-crossing-distribution} to $G^\diamond$ with this choice of $W_0$, where $H^\diamond$ plays the role of $H$.
We obtain graphs $P_{ij}$ and $H_{ij}$ satisfying~\ref{fh:distribution-support}--\ref{fh:distribution-prescribed-degrees}. For every $v\in V_0$, as $d_{G^\diamond}(v)=D-s$, item~\ref{fh:distribution-crossing-degrees} gives
\begin{equation}\label{eq:nearhalf-spread-degrees}
    d_{H_{ij}}(v)=\frac{d_{H^\diamond}(v)\pm25\varepsilon n}{K^2},\qquad
    d_{P_{ij} \cup H_{ij}}(v)=\frac{D-s\pm25\varepsilon n}{K^2}.
\end{equation}
For $w\in W_0$, item~\ref{fh:distribution-prescribed-degrees} gives $d_{H_{ij}}(w)\le\alpha n$, since $d_{H^\diamond}(w)\le (D-s)/2=K^2\alpha n$ by~\eqref{eq:nearhalf-spread-input} and $\alpha n\in\mathbb N$.

\smallskip\noindent
\textbf{Step 3: Candidates in each pair.} Fix $(i,j)$. Since $\alpha n$ is an integer, the two possible values of $e(H_{ij})$ in~\ref{fh:distribution-size} and~\eqref{eq:nearhalf-spread-input} imply that $e(H_{ij})$ is even and $2\alpha n\le e(H_{ij})\le(18/5)\alpha n+2<399\alpha n/100$, which is~\ref{fh:candidates-size}.

We now verify the remaining conditions of Lemma~\ref{lem:fh-critical-candidates}.
In these estimates, we use $\alpha n=(D-s)/(2K^2)$, $s\le\sigma D$ and $n\le3D$, where $\sigma$ and $\varepsilon$ are sufficiently small and $n$ is sufficiently large in terms of $K$. In two of the comparisons below, in~\ref{fh:candidates-large-vertices} and~\ref{fh:candidates-separation}, the main terms differ by only a small multiple of $D/K^2$. After multiplying by $K^2$, the errors in them are at most $s+50\varepsilon n\le(\sigma+150\varepsilon)D<D/1200$.

For~\ref{fh:candidates-large-vertices}, note that $1\le k\le|W'|\le3$, and $e(H_{ij}[W'])\le2$ as $H_{ij}$ is bipartite.
Combining the identity $e(H_{ij}-W')=e(H_{ij})-\sum_{w\in W'}d_{H_{ij}}(w)+e(H_{ij}[W'])$ with the bound $e(H_{ij})\le e(H^\diamond)/K^2+2$ from~\ref{fh:distribution-size} and with~\eqref{eq:nearhalf-spread-degrees}, we obtain
\begin{align*}
    e(H_{ij}-W') \le \frac{e(H^\diamond-W')+75\varepsilon n}{K^2}+4 \le \frac{3D/4+5+75\varepsilon n}{K^2}+4 < 199\alpha n/100,
\end{align*}
where the second inequality holds by $W\subseteq W'$ and~\eqref{eq:nearhalf-critical-size}.
For every $w\in W'$, we have $d_{H_{ij}}(w)\ge (21D/80-s-25\varepsilon n)/K^2 \ge 13\alpha n/25$, where the second inequality holds as $21/80-13/50=1/400$.

For~\ref{fh:candidates-upper-degrees}, the vertices of $W_0$ already satisfy $d_{H_{ij}}(w)\le\alpha n$.
For each $w\in W'\setminus W_0$, we instead use $\Delta(H)\le D/2$ and get $d_{H_{ij}}(w)\le (D/2+25\varepsilon n)/K^2 \le 41\alpha n/40$.

The degree condition on $A\cup B$ holds, since $H_{ij}\subseteq H^\diamond$ and every $v\in A\cup B$ satisfies $d_{H^\diamond}(v)\le\varepsilon_0n$ by (ESch2) for $G^\diamond$.

For~\ref{fh:candidates-separation}, let $w\in W'$. For $v\in V_0\setminus W'$, we use~\eqref{eq:nearhalf-critical-gap}, \eqref{eq:nearhalf-critical-diamond} and~\eqref{eq:nearhalf-spread-degrees}. For $v\in A\cup B$, we use the lower bound on $d_{H_{ij}}(w)$ and $d_{H_{ij}}(v)\le\varepsilon_0n$. We obtain
\begin{align*}
    d_{H_{ij}}(w)-d_{H_{ij}}(v)&\ge\frac{D/240-s-50\varepsilon n}{K^2}\ge\frac{\alpha n}{150}&&(v\in V_0\setminus W'),\\
    d_{H_{ij}}(w)-d_{H_{ij}}(v)&\ge\frac{13\alpha n}{25}-\varepsilon_0n\ge\frac{\alpha n}{150}&&(v\in A\cup B).
\end{align*}
The second inequality in the first line holds as $1/240-1/300=1/1200$. The second inequality in the second line holds as $\alpha\ge1/(7K^2)$ and $\varepsilon_0\ll1/K$.
Hence condition~\ref{fh:candidates-separation} holds.

By Lemma~\ref{lem:fh-critical-candidates}, $H_{ij}$ has a decomposition into a family $\mathcal C_{ij}$ of $\alpha n$ candidates, each consisting of two or four edges. At least $\alpha n/200$ of them consist of exactly two edges and have degree one at every vertex of $W_0$.
Let $\mathcal B_{ij}\subseteq\mathcal C_{ij}$ consist of the candidates which are not $(i,j)$-localized. Each of them has a vertex outside $V_0\cup A_i\cup B_j$, which has degree one in it, so it contains an edge of $H_{ij}$ outside $H^\diamond[A_0\cup A_i,B_0\cup B_j]$. Hence $|\mathcal B_{ij}|\le20\varepsilon n/K^2$ by~\ref{fh:distribution-localization}.

We now divide the candidates in $\mathcal C_{ij}$ according to their later use.
A family $\mathcal F'_{ij}$ of $q$ candidates, containing all candidates that are not $(i,j)$-localized, will be extended to members of $\mathcal J_0$.
The remaining candidates form $\mathcal F_{ij}$ and will be extended to the members of $\mathcal J_{ij}$.
Among them, a family $\mathcal Q^0_{ij}$ of $q$ candidates with exactly two edges and degree one at every vertex of $W_0$ will give $\mathcal Q_{ij}$.

Choose $\varepsilon'$ such that $\varepsilon\ll\varepsilon'\ll\lambda,1/K$.
We have $q/(\alpha n)\le 7\lambda$, as $q=\lambda n/K^2$ and $\alpha\ge1/(7K^2)$.
As $\lambda\ll1$ and $\varepsilon\ll\varepsilon'\ll\lambda,1/K$, we have
\begin{equation*}
    \frac{25\varepsilon}{K^2}\le\varepsilon',
    \qquad
    \varepsilon'n<q,
    \qquad
    \frac{\alpha n}{200}-\varepsilon'n\ge2q.
\end{equation*}

Then $|\mathcal B_{ij}| \le 20\varepsilon n / K^2 \le \varepsilon'n<q$.
Since $\alpha n/200-\varepsilon'n\ge2q$, there are at least $2q$ members of $\mathcal C_{ij}\setminus\mathcal B_{ij}$ which consist of exactly two edges and have degree one at every vertex of $W_0$.
Choose $q$ of these candidates for $\mathcal Q^0_{ij}$. To form $\mathcal F'_{ij}$, take all of $\mathcal B_{ij}$ and $q-|\mathcal B_{ij}|$ further such candidates.
Let $\mathcal F_{ij}:=\mathcal C_{ij}\setminus\mathcal F'_{ij}$.
Then all but at most $\varepsilon'n$ members of $\mathcal F'_{ij}$ have exactly two edges.
Moreover, $|\mathcal F_{ij}|=\alpha n-q$, every member of $\mathcal F_{ij}$ is $(i,j)$-localized, and $\mathcal Q^0_{ij}\subseteq\mathcal F_{ij}$.

\smallskip\noindent
\textbf{Step 4: Extending the candidates.} We apply Lemma~\ref{lem:fh-candidate-completion} with $G^*=G^\diamond$ and the parameters $\alpha,\lambda,\varepsilon'$.
We now verify the hypotheses of Lemma~\ref{lem:fh-candidate-completion}.
First, $(G^\diamond,\mathcal P)$ is an exceptional scheme by assumption.
The condition~\ref{fh:completion-decomposition} follows since the graphs $P_{ij}$ and $H_{ij}$ decompose $G^\diamond$, and the candidates in $\mathcal F_{ij}\cup\mathcal F'_{ij}$ decompose $H_{ij}$ for each $(i,j)$.
Every edge of $P_{ij}$ lies in $G^\diamond[A_0,A_i]\cup G^\diamond[B_0,B_j]$ by~\ref{fh:distribution-support}.
The families $\mathcal F_{ij}$ and $\mathcal F'_{ij}$ consist of candidates of the required kinds, and~\ref{fh:completion-remainder} holds, by their choices.
For~\ref{fh:completion-total-degrees}, we have $d_{G^\diamond}(v)=d_G(v)-d_{G_0}(v)=D-s=2K^2\alpha n$ for every $v\in V_0$. Moreover, we have $G^*_{ij}=P_{ij} \cup H_{ij}$, and~\eqref{eq:nearhalf-spread-degrees} and $25\varepsilon/K^2\le\varepsilon'$ give $|d_{P_{ij}\cup H_{ij}}(v)-2\alpha n|\le25\varepsilon n/K^2\le\varepsilon'n$ for every $v\in V_0$.

By Lemma~\ref{lem:fh-candidate-completion}, the candidates in $\mathcal F_{ij}\cup\mathcal F'_{ij}$ for all $i,j\in[K]$ extend to pairwise edge-disjoint HES which together decompose $G^\diamond$.
Let $\mathcal J_{ij}$ consist of the extensions of the candidates in $\mathcal F_{ij}$, and let $\mathcal J_0$ consist of the extensions of all candidates in $\bigcup_{i,j\in[K]}\mathcal F'_{ij}$.
Then every member of $\mathcal J_{ij}$ is $(i,j)$-localized, and
\begin{equation*}
    |\mathcal J_0|=K^2q=\lambda n, \qquad |\mathcal J_{ij}|=\alpha n-q =\frac{D-s-2\lambda n}{2K^2}.
\end{equation*}

For each $(i,j)\in[K]^2$, let $\mathcal Q_{ij}$ be the family of HES obtained by extending the candidates in $\mathcal Q^0_{ij}$.
Since $\mathcal Q^0_{ij}\subseteq\mathcal F_{ij}$, we have $\mathcal Q_{ij}\subseteq\mathcal J_{ij}$ and $|\mathcal Q_{ij}|=q=\lambda n/K^2$.
The extensions add no edge between $A'$ and $B'$, so by the choice of $\mathcal Q^0_{ij}$ each $J\in\mathcal Q_{ij}$ satisfies $e_J(A',B')=2$, and $d^\times_J(w)=1$ for all $w \in W_0$.
As $\{w_1,w_2\}\cap W\subseteq W_0$, this gives $d^\times_J(w)=1$ for each $w\in\{w_1,w_2\}$ with $d^\times_G(w)\ge11D/40$, which is the last conclusion of the lemma. This completes the proof.
\endproof

\section{Proof of Lemma~\ref{lem:fh-reservoir-from-pool}}\label{sec:reservoir-proof}

To prove Lemma~\ref{lem:fh-reservoir-from-pool}, we construct a single graph $R$ such that $R\cup H_A\cup H_B$ has a decomposition into $b/2$ Hamilton cycles for all $H_A$ and $H_B$ as in~(ii).
We select two disjoint families of the given systems and orient $U$ by Proposition~\ref{prop:fh-orientation}.
We extend the first family to exceptional factors by Lemma~\ref{lem:fh-exceptional-factors} and choose a regular subgraph $C$ of $U$ by Corollary~\ref{cor:fh-robust-decomposition}.
We delete the edges inside the cores used so far, extend the second family to exceptional factors, and use the property of $C$ in Corollary~\ref{cor:fh-robust-decomposition} to obtain a further regular subgraph $C'$ of $U$.
The graph $R$ is the union of $C$, $C'$ and these exceptional factors.
We first recall the definitions from~\cite[Sections~1.4.1, 2.8.2 and~2.8.3]{cklot2016} needed for their application, specialized to Hamilton exceptional systems.

\begin{definition}[Superregular pairs]
Let $0<\varepsilon<1$.
For an oriented graph $U$ and disjoint nonempty subsets $X,Y \subseteq V(U)$, let $U[X,Y]$ denote the bipartite graph formed by the edges directed from $X$ to $Y$.
Let $N_U^+(v)$ and $N_U^-(v)$ be the out- and in-neighborhoods of a vertex $v$.
Write $d_U(X,Y):=e(U[X,Y])/(|X||Y|)$.
The pair $U[X,Y]$ is~\emph{$[\varepsilon,1/2]$-superregular} if $|d_U(X',Y')-d_U(X,Y)|<\varepsilon$ for all $X'\subseteq X$ and $Y'\subseteq Y$ with $|X'|\ge\varepsilon|X|$ and $|Y'|\ge\varepsilon|Y|$, and
\begin{equation*}
    |N_U^+(x)\cap Y|=(1/2\pm\varepsilon)|Y|\quad(x\in X),\qquad |N_U^-(y)\cap X|=(1/2\pm\varepsilon)|X|\quad(y\in Y).
\end{equation*}
\end{definition}

\begin{definition}[Directed schemes]\label{def:fh-directed-scheme}
Let $\mathcal P'$ be an $\ell$-refinement of a $(K,m,\varepsilon_0)$-partition $\mathcal P$, with clusters $A_{i,h},B_{i,h}$, and let $U$ be an oriented graph on $A\cup B$.
We call $(U,\mathcal P,\mathcal P')$ a~\emph{directed $[K,\ell,m,\varepsilon_0,\varepsilon]$-scheme} if the following hold for both $Z\in\{A,B\}$.
\begin{enumerate}[label=\textup{(DS\arabic*)}]
    \item $U$ has no edges between $A$ and $B$.

    \item For all distinct $(i,h),(j,h')\in[K]\times[\ell]$, the pair $U[Z_{i,h},Z_{j,h'}]$ is $[\varepsilon,1/2]$-superregular, and so is $U[Z_i,Z_j]$ whenever $i\ne j$.

    \item For every $(i,h)\in[K]\times[\ell]$ and all distinct $x,y\in Z$, we have $|N_U^+(x)\cap N_U^-(y)\cap Z_{i,h}| \ge(1/5-\varepsilon)m/\ell$.\footnote{In~\textup{(DS3)}, the vertices $x$ and $y$ are required to be distinct; this necessary restriction is implicit in the uses of the corresponding condition in the cited proof.}
\end{enumerate}
When $\ell=1$, we identify $\mathcal P'$ with $\mathcal P$.
\end{definition}

Let $J$ be an HES with exactly two crossing edges.
Then $J$ has exactly two $AB$-paths, as each $AB$-path contains a crossing edge and their number is positive and even by~(H3). Say they are $P_1$ and $P_2$, where $P_i$ has endpoints $a_i\in A$ and $b_i\in B$ for $i\in[2]$.
Let $J^*$ be the matching consisting of the edges $a_1a_2$ and $b_1b_2$ and, for each maximal path of $J$ with endpoints in the same core and with at least one edge, an edge joining its endpoints.
We regard the edges of $J^*$ as formal edges associated with $J$: they are distinct from the edges of the original graph and from the edges of $J'^*$ for every other HES $J'$, even when they have the same endpoints.
If a Hamilton cycle contains $J$ and all its other edges lie inside $A$ or inside $B$, then replacing the edges of $J$ by the edges of $J^*$ and deleting $V_0$ yields one cycle inside $A$ and one inside $B$, counting a pair of parallel edges as a cycle of length two. For the system $J$ of Figure~\ref{fig:fh-framework}, the edges of $J^*$ are $a_1a_2$, $b_1b_2$, $a_3a_4$ and $b_3b_4$, and they form these two cycles with the dashed paths of that figure.

We call an orientation $\vec J$ of $J$~\emph{good} if each maximal path of $J$ is directed consistently and the two $AB$-paths are directed in opposite directions.
A good orientation $\vec J$ induces an orientation $\vec J^*$ of $J^*$ as follows.
Each edge of $J^*$ corresponding to a maximal path with both endpoints in the same core is oriented from the initial to the terminal vertex of that path.
Since the two $AB$-paths are directed in opposite directions, each of the edges $a_1a_2$ and $b_1b_2$ of $J^*$ has exactly one endpoint that is the initial vertex of $P_1$ or of $P_2$. We orient it away from this endpoint.

Informally, a Hamilton exceptional path system for $U$ on an interval $I=\{j,\ldots,j'\}$ with index $h$ consists of vertex-disjoint paths, each with one endpoint in $A_{j,h}\cup B_{j,h}$ and the other in $A_{j',h}\cup B_{j',h}$. Together they cover $V_0$ and the clusters $A_{i,h},B_{i,h}$ with $i\in I$.
Two paths $P_0$ and $P_0'$ among these paths contain every edge of an HES $J$ with exactly two crossing edges.

\begin{definition}[Hamilton exceptional path systems]\label{def:fh-exceptional-path-system}
Let $\mathcal P'$ be an $\ell$-refinement of a $(K,m,\varepsilon_0)$-partition $\mathcal P$, and let $U$ be an oriented graph on $A\cup B$ with no edges between $A$ and $B$. Fix $h\in[\ell]$ and a cyclic interval $I$ with specified distinct first and last indices $j,j'$, traversed from $j$ to $j'$ by increasing indices modulo $K$, and write $V_i:=A_{i,h}\cup B_{i,h}$ for $i\in I$.

A~\emph{Hamilton exceptional path system for $U$ on $I$ with index $h$} is the union $\Pi$ of $2m/\ell$ vertex-disjoint undirected paths with
\[
    V(\Pi)=V_0\cup\bigcup_{i\in I}V_i,
\]
two of which are distinguished as $P_0$ and $P_0'$, satisfying the following conditions.
\begin{enumerate}[label=\textup{(EP\arabic*)}]
    \item Each of $P_0,P_0'$ joins $V_j$ to $V_{j'}$. For each $Z\in\{A,B\}$, exactly $m/\ell-1$ of the other paths lie in $Z$ and join $Z_{j,h}$ to $Z_{j',h}$.

    \item $J:=\Pi-\Pi[A]-\Pi[B]$ is an HES with parameter $\varepsilon_0$ and exactly two crossing edges, and all edges of $J$ lie in $P_0\cup P_0'$ and avoid $V_j\cup V_{j'}$.

    \item If all paths are oriented towards $V_{j'}$, then the orientation $\vec J$ of $J$ is good and every edge of $\Pi-J$ is an edge of $U$. Moreover, replacing $\vec J$ by $\vec J^*$ in $\vec P_0\cup\vec P_0'$ and deleting $V_0$ leaves two directed paths, one from $Z_{j,h}$ to $Z_{j',h}$ within $Z$ for each $Z\in\{A,B\}$.
\end{enumerate}
\end{definition}

For positive integers $f,K$ with $2 \le f\mid K$, let $\mathcal I(f,K)=(I_1,\ldots,I_f)$ be the indexed family of cyclic intervals, where $I_i=\{(i-1)K/f+1,\ldots,iK/f+1\}$ for $i \in [f]$, with indices taken modulo $K$.
For each $i\in[f]$, the last index $iK/f+1$ of $I_i$ is also the first index of $I_{i+1}$, where $I_{f+1}:=I_1$.
For $I\in\mathcal I(f,K)$, the~\emph{interior} $I^\circ$ of $I$ is obtained from $I$ by deleting its two end indices, so that $I_i^\circ=\{(i-1)K/f+2,\ldots,iK/f\}$. These interiors are pairwise disjoint.

\begin{definition}[Exceptional factors]\label{def:fh-exceptional-factor}
With $U,\mathcal P,\mathcal P'$ as in Definition~\ref{def:fh-exceptional-path-system},
let $f$ be a positive integer with $2 \le f \mid K$, and write $(I_1,\ldots,I_f)=\mathcal I(f,K)$.
An~\emph{exceptional factor with parameters $(\ell,f)$ for $U$} is a graph $\Phi=\bigcup_{(i,h)\in[f]\times[\ell]} \Pi_{i,h}$, 
where the $\Pi_{i,h}$ are pairwise edge-disjoint and each $\Pi_{i,h}$ is a Hamilton exceptional path system for $U$ on $I_i$ with index $h$.
\end{definition}

In~\cite[Section~2.8.2]{cklot2016}, the condition $f\ge2$ is not stated. It is needed, since for $f=1$ the unique interval has the same first and last index.

Let $\Phi$ be an exceptional factor with parameters $(\ell,f)$. By~\textup{(EP1)}, the endpoints of the $2m/\ell$ vertex-disjoint paths of $\Pi_{i,h}$ lie in $A_{j,h}\cup B_{j,h}\cup A_{j',h}\cup B_{j',h}$, where $j$ and $j'$ are the end indices of $I_i$. So they are exactly the $4m/\ell$ vertices of these clusters. As each end index of $I_i$ is also an end index of exactly one other interval, each core vertex lies in exactly one $\Pi_{i,h}$, as an inner vertex of a path, or in exactly two, as an endpoint of a path in each. Each vertex of $V_0$ has degree two in every $\Pi_{i,h}$ by~\textup{(EP2)}. Hence the following holds.
\begin{equation}\label{eq:fh-exceptional-factor-degrees}
    d_\Phi(v)=2\quad(v\in A\cup B),\qquad
    d_\Phi(v)=2\ell f\quad(v\in V_0).
\end{equation}
Moreover, by~\textup{(EP2)}, the edges of $\Phi$ outside the cores are exactly the edges of $\Pi_{i,h}-\Pi_{i,h}[A]-\Pi_{i,h}[B]$, taken over all $(i,h)\in[f]\times[\ell]$.

To construct exceptional factors, we first orient $U$ by the following proposition.

\begin{proposition}[Csaba, K\"uhn, Lo, Osthus and Treglown~{\cite[Proposition~2.10.1]{cklot2016}}]
\label{prop:fh-orientation}
Let $K,\ell,m/\ell\in\mathbb N$ and suppose that $0<1/m\ll\varepsilon_0,\varepsilon\ll\varepsilon'\ll1/K,1/\ell\ll1$.
Let $\mathcal P$ be a $(K,m,\varepsilon_0)$-partition, and let $\mathcal P'$ be an $\ell$-refinement of $\mathcal P$.
If $(U,\mathcal P')$ is a $(K\ell,m/\ell,\varepsilon_0,\varepsilon)$-scheme, then $U$ has an orientation $\vec U$ such that $(\vec U,\mathcal P,\mathcal P')$ is a directed $[K,\ell,m,\varepsilon_0,\varepsilon']$-scheme.
\end{proposition}

We extend HES to exceptional factors by the following lemma.
As $\Pi-\Pi[A]-\Pi[B]$ in~\textup{(EP2)} may contain isolated core vertices, the lemma below requires the edges of $\Pi_J$ outside the cores to be exactly the edges of $J$.

\begin{lemma}[Csaba, K\"uhn, Lo, Osthus and Treglown~{\cite[Lemma~2.8.3 and its proof]{cklot2016}}]
\label{lem:fh-exceptional-factors}
Suppose that $0<1/n\ll\varepsilon_0,\varepsilon\ll1$ and $\varepsilon_0\ll1/K,1/\ell$, where $K,\ell,f,q,m,n$ are positive integers such that
\[
    2\le f\mid K,\qquad \ell\mid m,\qquad K/f\ge3\qquad\text{and}\qquad \ell q\le\varepsilon m.
\]
Suppose also that the following hold.
\begin{enumerate}[label=\textup{(EF\arabic*)}]
    \item $(\vec U,\mathcal P,\mathcal P')$ is a directed $[K,\ell,m,\varepsilon_0,\varepsilon]$-scheme with $|V(\vec U)\cup V_0|=n$.
    \item $\mathcal J$ is a family of $\ell fq$ pairwise edge-disjoint HES with parameter $\varepsilon_0$, each containing exactly two crossing edges.
    \item For each $(i,h)\in[f]\times[\ell]$, exactly $q$ systems $J\in\mathcal J$ satisfy $V(J)\subseteq V_0\cup A_{u,h}\cup B_{v,h}$ for some $u,v\in I_i^\circ$.
\end{enumerate}
Then there exist $q$ pairwise edge-disjoint exceptional factors with parameters $(\ell,f)$ for $\vec U$ with respect to $(\mathcal P,\mathcal P')$ such that, for every $J\in\mathcal J$, there is a distinct Hamilton exceptional path system $\Pi_J$ of one of these factors satisfying
\[
    J\subseteq \Pi_J\qquad\text{and}\qquad E(J)=E(\Pi_J)\setminus \bigl(E(\Pi_J[A])\cup E(\Pi_J[B])\bigr).
\]
\end{lemma}

These $q$ factors consist of $\ell fq=|\mathcal J|$ Hamilton exceptional path systems, so every one of them is $\Pi_J$ for exactly one $J\in\mathcal J$. Hence, as noted after~\eqref{eq:fh-exceptional-factor-degrees}, the edges of these factors outside the cores are exactly the edges of the systems in $\mathcal J$.

We use the following special case of a corollary of~\cite{cklot2016}, with $g$ and $a$ in place of its parameters $\ell'$ and $r$, and with $\beta m\le r_1\le2\beta m$.

\begin{corollary}[Csaba, K\"uhn, Lo, Osthus and Treglown~{\cite[Corollary~2.9.5]{cklot2016}}]\label{cor:fh-robust-decomposition}
Let
$0<1/m\ll\varepsilon_0,1/K\ll\varepsilon \ll1/\ell\ll1/f\ll\beta\ll1/g\ll1$.
Let $K,\ell,f,g,m,a,r_1$ be positive integers with $f,g\ge2$, $aK^2\le m$ and $\beta m\le r_1\le2\beta m$. Define
\begin{equation*}
    r_2=96g^3Ka,\qquad r_3=aK/\ell,\qquad
    r^\diamond=r_1+r_2+a-(\ell f-1)r_3, \qquad 
    t=afK+7r^\diamond.
\end{equation*}
Suppose that $r_3,r^\diamond\in\mathbb N$, that $K/14,\ K/f,\ K/g,\ m/(4g),\ m/\ell,\ 2fK/(3g(g-1))\in\mathbb N$, and that the following hold.
\begin{enumerate}[label=\textup{(RD\arabic*)}]
    \item $(\vec U,\mathcal P,\mathcal P')$ is a directed $[K,\ell,m,\varepsilon_0,\varepsilon]$-scheme, and $U$ is the underlying undirected graph of $\vec U$.
    \item $F$ is the union of $r_3$ pairwise edge-disjoint exceptional factors with parameters $(\ell,f)$ for $\vec U$ with respect to $(\mathcal P,\mathcal P')$.
\end{enumerate}
Then there is a $2(r_1+r_2)$-regular spanning subgraph $C$ of $U$, edge-disjoint from $F$, with the following property.
For every union $F'$ of $r^\diamond$ pairwise edge-disjoint exceptional factors with parameters $(1,7)$ for $\vec U$ with respect to $(\mathcal P,\mathcal P)$ that is edge-disjoint from $C\cup F$, there is a $10r^\diamond$-regular spanning subgraph $C'$ of $U$, edge-disjoint from $C\cup F\cup F'$, such that, for any $2a$-regular graphs $H_A$ on $A$ and $H_B$ on $B$ whose union is edge-disjoint from $C\cup C'\cup F\cup F'$, the graph $C\cup C'\cup F\cup F'\cup H_A\cup H_B$ has a decomposition into $t$ Hamilton cycles.
\end{corollary}

\lateproof{Lemma~\ref{lem:fh-reservoir-from-pool}}
\textbf{Step 1: Choosing parameters.} Choose an integer $f \geq 2$ with $1/\ell\ll1/f\ll\beta$. Since $f\le\ell$ and $\ell!\mid K$, both $f$ and $\ell$ divide $K$. We also have $4g\mid m$, $\ell\mid m$ and $42g(g-1)\mid K$, which implies $K/14,\ K/g,\ 2fK/(3g(g-1))\in\mathbb N$. So the divisibility conditions of Corollary~\ref{cor:fh-robust-decomposition} hold.

Choose $\varepsilon_*$ such that $1/K \ll \varepsilon_* \ll 1/\ell$, and choose $r_1\in a\mathbb N$ with $\beta m\le r_1\le2\beta m$, which is possible as $a\le\gamma m\le\beta m$.

Let $r_2,r_3,r^\diamond,t$ have the values specified in Corollary~\ref{cor:fh-robust-decomposition}, and let $b:=2t$.
We will construct $r_3$ exceptional factors with parameters $(\ell,f)$ and $r^\diamond$ exceptional factors with parameters $(1,7)$.
Since $\ell\mid K$ and $a\mid r_1$, we see from these values that $a$ divides $r_2$, $r_3$, $r^\diamond$, $t$ and $b$.
We have $a/r_1\le\gamma/\beta$, as $a\le\gamma m$ and $r_1\ge\beta m$.
The ratio $(r_2+a+(\ell f+1)r_3)/a$ depends only on $K,\ell,f,g$. Thus, the hierarchy implies
\begin{equation}\label{eq:fh-reservoir-parameter-bounds}
    aK^2\le m,\qquad r_2+a+(\ell f+1)r_3\le r_1/2,\qquad r_1/2 \le r^\diamond\le 2r_1.
\end{equation}
In particular, $r^\diamond>0$ and $r_2+r_3\le r_1$. Since $t=afK+7r^\diamond=\ell fr_3+7r^\diamond$, we have $b\le 40r_1\le80\beta m$ by~\eqref{eq:fh-reservoir-parameter-bounds}.

\smallskip\noindent
\textbf{Step 2: Selecting $\mathcal S_1$ and $\mathcal S_2$.} Let $k_1:=K/f-1$ and $k_2:=K/7-1$ be the sizes of the interiors of the intervals in $\mathcal I(f,K)$ and $\mathcal I(7,K)$.
For each interval $I\in\mathcal I(f,K)$ and each $h\in[\ell]$, we choose $r_3$ systems from the $k_1^2$ families $\mathcal Q_{(u,h),(v,h)}$ with $u,v\in I^\circ$, so that the numbers chosen from any two of these families differ by at most one.
At most $\lceil r_3/k_1^2\rceil$ systems are chosen from each family, and we let $\mathcal S_1$ be the set of all chosen systems.

For the second extension, the clusters are those of $\mathcal P$, so here $h$ and $h'$ may differ.
For each interval $I\in\mathcal I(7,K)$, we choose a further $r^\diamond$ systems from the $(k_2\ell)^2$ families $\mathcal Q_{(u,h),(v,h')}$ with $u,v\in I^\circ$ and $h,h'\in[\ell]$, again with the numbers chosen from any two families differing by at most one.
As the interiors of the intervals of $\mathcal I(f,K)$ are pairwise disjoint, and so are those of $\mathcal I(7,K)$, we choose systems from each family for at most one interval of $\mathcal I(f,K)$ and for at most one interval of $\mathcal I(7,K)$. Each system has vertices in both cores by~(H3), so it lies in $V_0\cup A_{u,h}\cup B_{v,h'}$ for only one choice of $(u,h)$ and $(v,h')$.
We check that the given families are large enough for both selections. We have $K/f,K/7\ge3$ by the hierarchy.
By $K\ell^2p\ge2\beta m\ge r_1$ and~\eqref{eq:fh-reservoir-parameter-bounds}, we obtain
\begin{equation*}
    \frac{r_3}{p k_1^2} \le\frac{\gamma}{\beta}\frac{K^2\ell}{k_1^2} \le 1/4,
    \qquad
    \frac{r^\diamond}{p(k_2\ell)^2} \le\frac{2K}{k_2^2}\le 1/4,
\end{equation*}
where both bounds by $1/4$ hold by the hierarchy. Also $p\ge\beta m/(K\ell^2)\ge 4$, and so
\begin{equation}\label{eq:fh-reservoir-selection}
    \left\lceil\frac{r_3}{k_1^2}\right\rceil+ \left\lceil\frac{r^\diamond}{(k_2\ell)^2}\right\rceil \le p/2+2\le p.
\end{equation}
Thus, by~\eqref{eq:fh-reservoir-selection}, we can choose the $r^\diamond$ systems associated with each interval in $\mathcal I(7,K)$ outside $\mathcal S_1$.
Let $\mathcal S_2$ be the set of all systems chosen in this second selection.
Then $\mathcal S_1$ and $\mathcal S_2$ are disjoint, and $\mathcal S:=\mathcal S_1\cup\mathcal S_2$ satisfies
\begin{equation*}
    |\mathcal S_1|=\ell f r_3,\qquad |\mathcal S_2|=7r^\diamond,\qquad |\mathcal S|=b/2.
\end{equation*}

\smallskip\noindent
\textbf{Step 3: Construction of $F$ and $C$.}
By Proposition~\ref{prop:fh-orientation}, with $\gamma$ playing the role of $\varepsilon'$, the graph $U$ has an orientation $\vec U$ such that $(\vec U,\mathcal P,\mathcal P')$ is a directed $[K,\ell,m,\varepsilon_0,\gamma]$-scheme.
Since $\gamma\ll\varepsilon_*$, the triple $(\vec U,\mathcal P,\mathcal P')$ is also a directed $[K,\ell,m,\varepsilon_0,\varepsilon_*]$-scheme.

For each interval $I$ of $\mathcal I(f,K)$ and each $h\in[\ell]$, there are exactly $r_3$ systems $J\in\mathcal S_1$ for which one can choose $u,v\in I^\circ$ with $V(J)\subseteq V_0\cup A_{u,h}\cup B_{v,h}$. Moreover, $\ell r_3=aK\le m/K\le\varepsilon_*m$.
Thus, applying Lemma~\ref{lem:fh-exceptional-factors} with
$(q,\varepsilon)=(r_3,\varepsilon_*)$, we extend $\mathcal S_1$ to $r_3$ pairwise edge-disjoint exceptional factors with parameters $(\ell,f)$. Let $F$ be their union.
Corollary~\ref{cor:fh-robust-decomposition}, applied with $\varepsilon_*$ in place of $\varepsilon$, gives a $2(r_1+r_2)$-regular spanning subgraph $C$ of $U$ that is edge-disjoint from $F$.

\smallskip\noindent
\textbf{Step 4: Construction of $F'$ and $C'$.} Let $\vec U_0$ be obtained from $\vec U$ by deleting the edges of $C\cup F$ lying within $A$ or $B$, and let $U_0$ be its underlying undirected graph.
By~\eqref{eq:fh-exceptional-factor-degrees} and $r_2+r_3\le r_1$, we have $\Delta(U-U_0) \le2(r_1+r_2)+2r_3\le4r_1\le8\beta m$.
Each pair $\vec U[A_i,A_j]$ and $\vec U[B_i,B_j]$ with $i\ne j$ is $[\gamma,1/2]$-superregular by (DS2).
As $\vec U_0$ is obtained from $\vec U$ by deleting at most $8\beta m$ edges at each vertex and $\gamma\le8\beta\ll1$, these pairs are $[6\sqrt\beta,1/2]$-superregular in $\vec U_0$ by~\cite[Proposition~1.4.1]{cklot2016}.
Summing (DS3) for $\vec U$ over the clusters of $\mathcal P'$ contained in a cluster $X$ of $\mathcal P$, we obtain $|N_{\vec U}^+(x)\cap N_{\vec U}^-(y)\cap X|\ge (1/5-\gamma)m$ for all distinct $x,y$ in the same core as $X$. As $\Delta(U-U_0)\le4r_1$, at most $8r_1\le16\beta m$ vertices of this intersection are lost in $\vec U_0$. Hence $(\vec U_0,\mathcal P,\mathcal P)$ is a directed $[K,1,m,\varepsilon_0,6\sqrt\beta]$-scheme.

For each interval $I$ of $\mathcal I(7,K)$, there are exactly $r^\diamond$ systems $J\in\mathcal S_2$ for which one can choose $u,v\in I^\circ$ with $V(J)\subseteq V_0\cup A_u\cup B_v$. We also have $r^\diamond\le2r_1\le4\beta m\le6\sqrt\beta\,m$. We apply Lemma~\ref{lem:fh-exceptional-factors} to $\vec U_0$ with $(\ell,f,q,\varepsilon)=(1,7,r^\diamond,6\sqrt\beta)$ and extend $\mathcal S_2$ to $r^\diamond$ pairwise edge-disjoint exceptional factors. Let $F'$ be their union.
By (EP3), the edges of $F'$ inside the cores lie in $U_0$, so they avoid $C\cup F$. As noted after Lemma~\ref{lem:fh-exceptional-factors}, the edges of $F$ and of $F'$ outside the cores are precisely those of the systems in $\mathcal S_1$ and in $\mathcal S_2$, respectively, and $C$ has none. As the systems in $\mathcal S_1$ and $\mathcal S_2$ are edge-disjoint, $F'$ is edge-disjoint from $C\cup F$.
Note that the exceptional factors forming $F'$ are also exceptional factors for $\vec U$, as $\vec U_0\subseteq\vec U$.

It follows from the property of $C$ in Corollary~\ref{cor:fh-robust-decomposition} that there is a $10r^\diamond$-regular spanning subgraph $C'$ of $U$, edge-disjoint from $C\cup F\cup F'$, such that $R:=C\cup C'\cup F\cup F'$ satisfies~(ii), as $t=b/2$.

\smallskip\noindent
\textbf{Step 5: The degrees of $R$.}
By Step~4, the edges of $F$ and $F'$ outside the cores are those of the systems in $\mathcal S$.
As $C$ and $C'$ are subgraphs of $U$, whose edges lie within $A$ or within $B$ by~(DS1), we obtain
\begin{equation*}
    E(R)\setminus\bigl(E(R[A])\cup E(R[B])\bigr) =\bigcup_{J\in\mathcal S}E(J).
\end{equation*}
As $C$ and $C'$ have no edges at $V_0$, \eqref{eq:fh-exceptional-factor-degrees} yields $d_R(v)=2\ell fr_3+14r^\diamond=b$ for all $v \in V_0$.
By~\eqref{eq:fh-exceptional-factor-degrees} and the regularity of $C$ and $C'$, we have $d_R(u)=2(r_1+r_2)+2r_3+12r^\diamond=b-2a$ for all $u \in A \cup B$, 
where the last equality follows from the definition of $r^\diamond$.
Each system in $\mathcal S$ has exactly two crossing edges, so $e_R(A',B')=2|\mathcal S|=b$.
Finally, if $d^\times_J(v)=1$ for each given system $J$, then
\begin{equation*}
    d^\times_R(v) = \sum_{J\in\mathcal S}d^\times_J(v) =|\mathcal S|=b/2.
\end{equation*}
This completes the proof.
\endproof

\par\medskip
{\footnotesize\noindent
Department of Mathematical Sciences, KAIST, Daejeon, South Korea\par
\noindent Jigang Choi \quad \texttt{jigang.choi@kaist.ac.kr}\par
\noindent Dong Yeap Kang \quad \texttt{bfsdfs@gmail.com}\par
\noindent Jaehoon Kim \quad \texttt{jaehoon.kim@kaist.ac.kr}\par}

\end{document}